\documentclass[11pt, twoside]{article}

\usepackage[english]{babel}

\usepackage{bbm}
\usepackage{amssymb}
\usepackage{amsfonts}
\usepackage{amsmath}
\usepackage{amsthm}
\usepackage{color}
\usepackage{mathrsfs}
\usepackage{txfonts}
\usepackage{bbm}
\usepackage{enumerate}
\usepackage{anysize}
\usepackage{indentfirst}

\usepackage{enumitem}
\usepackage{tikz}
\usepackage{array,tabularx}
\usepackage{graphicx}
\usepackage{float}

\newlist{Dlist}{enumerate}{1}
\setlist[Dlist]{
  label=\textup{(D\arabic*)},
  ref=\textup{(D\arabic*)},
  leftmargin=*,
  labelsep=0.5em,
  start=0
}

\newlist{Romanlist}{enumerate}{1}
\setlist[Romanlist]{
  label=\textup{(\Roman*)},
  ref=\textup{(\Roman*)},
  leftmargin=*,
  labelsep=0.5em
}

\usepackage[T1]{fontenc}
\usepackage[utf8]{inputenc}

\usepackage{latexsym}

\usepackage[colorlinks=true,
  linkcolor=blue,
  citecolor=red,
  urlcolor=magenta,
  backref=page
  ]{hyperref}

\allowdisplaybreaks

\newtheorem{theorem}{Theorem}[section]
\newtheorem{lemma}[theorem]{Lemma}
\newtheorem{corollary}[theorem]{Corollary}
\newtheorem{proposition}[theorem]{Proposition}
\newtheorem{example}[theorem]{Example}
\theoremstyle{definition}
\newtheorem{remark}[theorem]{Remark}
\newtheorem{definition}[theorem]{Definition}
\newtheorem{thmAlph}{Theorem}

\newcounter{assum}

\renewcommand{\appendix}{\par
\setcounter{section}{0}%
\setcounter{subsection}{0}%
\setcounter{subsubsection}{0}%
\gdef\thesection{\@Alph\c@section}%
\gdef\thesubsection{\@Alph\c@section.\@arabic\c@subsection}%
\gdef\theHsection{\@Alph\c@section.}%
\gdef\theHsubsection{\@Alph\c@section.\@arabic\c@subsection}%
\csname appendixmore\endcsname
}

\numberwithin{equation}{section}

\begin{document}

\arraycolsep=1pt

\title{\bf\Large New Median Characterization of Parabolic BMO with Time Lag and Its 
Application to Characterizing Parabolic Muckenhoupt Distance Functions via 
Parabolic Median Porosity
\footnotetext{\hspace{-0.35cm} 2020
\emph{Mathematics Subject Classification}.
Primary 28A75; Secondary 28A80, 42B35, 42B37.
\endgraf \emph{Key words and phrases}.
parabolic median porosity,
parabolic weak porosity,
parabolic Muckenhoupt weight,
distance function.
\endgraf
This project is partially supported by the National Natural
Science Foundation of China (Grant Nos. 12431006 and 12371093), the Beijing
Natural Science Foundation (Grant No. 1262011),
and the Fundamental Research Funds for the Central Universities
(Grant No. 2233300008).}}
\author{Juha Kinnunen, Weiyi Kong,
Dachun Yang and Wen Yuan}
\maketitle

\vspace{-0.8cm}

\begin{center}
\begin{minipage}{13cm}
{\small {\bf Abstract}\quad
This work characterizes parabolic Muckenhoupt weights with time lag, parabolic bounded 
mean oscillation and parabolic bounded lower oscillation in terms of the corresponding 
median conditions. Furthermore, by employing a time-strip-extended parabolic dyadic 
lattice, we introduce the notion of parabolic median porosity 
and apply the above characterizations to obtain a complete characterization of parabolic
Muckenhoupt distance weights. Connections to forward-in-time parabolic median porous 
sets and the parabolic Muckenhoupt exponent are also discussed. }
\end{minipage}
\end{center}

\vspace{0.2cm}

\tableofcontents

\vspace{0.2cm}

\section{Introduction}

The space of functions of bounded mean oscillation (BMO) and Muckenhoupt weights play 
fundamental roles in harmonic analysis and partial differential equations. Parabolic BMO 
spaces and parabolic Muckenhoupt weights with time lag arise naturally in the study of 
the regularity of solutions to the doubly nonlinear parabolic equation
\begin{align*}
\partial_t\left(|u|^{p-2}u\right)-\mathrm{div}\left(|\nabla u|^{p-2}\nabla u\right)=0,
\end{align*}
where $p\in(1,\infty)$ (see, for instance, \cite{a(tams-1988), fg(pams-1985), 
kk(ma-2007), ks(na-2016), ks(apde-2016), m(cpam-1964), m(cpam-1964)2, t(cpam-1968)}). 
For further developments on parabolic BMO spaces with time lag, we refer to 
\cite{kmy(ma-2023), kyy(arXiv:2608.13307), kyy(2602.09741), kyyz(cvpde-2025), 
mos(2509.24486), my(mz-2024), s(rmi-2016), s(ampa-2018)}, and for more research on 
parabolic Muckenhoupt weights with time lag, we refer to \cite{ckyyz(jga-2026), 
ckyyz(2611), cm(rmc-2026), km(am-2024), km(jam-2025), kmyz(pa-2023), kyyz(cjm-2025), 
mhy(fm-2023)}.

In this article, we establish new median characterizations of parabolic BMO and BLO 
spaces and the parabolic Muckenhoupt class $A_\infty^+(\gamma)$ with time lag. A key 
ingredient in establishing the median characterizations of parabolic BMO and BLO spaces 
is a parabolic median John–Nirenberg inequality, which we obtain via a chaining argument 
and a stopping time argument on a time-strip-extended parabolic dyadic lattice. 
Furthermore, we introduce the notion of parabolic median porosity and apply the 
aforementioned characterizations to give a complete geometric characterization of 
parabolic Muckenhoupt distance weights. We also investigate the relationship between 
one-sided and two-sided parabolic porosity and introduce parabolic Muckenhoupt exponents 
to determine the sharp ranges of powers of parabolic distance functions belonging to the 
corresponding parabolic Muckenhoupt classes. 

To state our main results, we first introduce some notation. Throughout this 
article, we work in $\mathbb R^{n+1}$ and, unless otherwise specified, we take 
$\mathbb R^{n+1}$ as the default underlying space. In what follows, $p\in(1,\infty)$ is 
always fixed. Let $(x,t)=(x_1,\dots,x_n,t)\in\mathbb{R}^{n+1}$ and 
$L\in(0,\infty)$. A \emph{parabolic rectangle} $R(x,t,L)$ centered at $(x,t)$ with edge 
length $l(R)=L$ is defined by setting
\begin{align*}
R=R(x,t,L)=Q(x,L)\times\left[t-L^p,t+L^p\right),
\end{align*}
where 
\begin{align*}
Q(x,L)=\{y=(y_1,\dots,y_n)\in\mathbb{R}^n:x_i-L\leq y_i<x_i+L,\,i\in\mathbb{N}\cap[1,n]\}
\end{align*}
is the \emph{cube} in $\mathbb{R}^n$ centered at $x$ with edge length $2L$. In
addition, for any given $\gamma\in[0,1)$, define $R^-(\gamma)$ and
$R^+(\gamma)$, respectively, by setting
\begin{align*}
R^-(\gamma)=Q(x,L)\times\left[t-L^p,t-\gamma L^p\right)
\quad\text{and}\quad
R^+(\gamma)=Q(x,L)\times\left[t+\gamma L^p,t+L^p\right),
\end{align*}
where $\gamma$ is called the \emph{time lag}. Denote by $\mathcal{R}$ the
set of all parabolic rectangles in $\mathbb{R}^{n+1}$. In what follows, by a 
\emph{weight} $w$, we mean a nonnegative locally integrable
function on $\mathbb{R}^{n+1}$ which is positive almost everywhere.
Moreover, when no confusion can arise, we omit the differential $dx\,dt$
from integrals. Denote by $L_\mathrm{loc}^1$ the set of all locally
integrable functions on $\mathbb{R}^{n+1}$ and, for any $f\in
L_\mathrm{loc}^1$ and any bounded measurable subset $A\subset\mathbb{R}^{n+1}$
with $|A|\in(0,\infty)$, let
\begin{align*}
f_A=\fint_Af=\frac{1}{|A|}\int_Af.
\end{align*}
Let $q\in[1,\infty]$ and $\gamma\in[0,1)$. The \emph{parabolic Muckenhoupt
class $A_q^+(\gamma)$ with time lag $\gamma$} is defined to be the set of
all weights $w$ on $\mathbb{R}^{n+1}$ such that
\begin{align*}
[w]_{A_q^+(\gamma)}=
\begin{cases}
\displaystyle
\sup_{R\in\mathcal{R}}\fint_{R^-(\gamma)}w
\left[\mathop\mathrm{ess\,inf}_{R^+(\gamma)}w\right]^{-1}<\infty,
&\mathrm{if}\ q=1,\\
\displaystyle
\sup_{R\in\mathcal{R}}\fint_{R^-(\gamma)}w
\left[\fint_{R^+(\gamma)}w^\frac{1}{1-q}\right]^{q-1}<\infty,
&\mathrm{if}\ q\in(1,\infty),\\
\displaystyle
\sup_{R\in\mathcal{R}}\fint_{R^-(\gamma)}w
\exp\left\{\fint_{R^+(\gamma)}\ln\frac1w\right\}<\infty,
&\mathrm{if}\ q=\infty.
\end{cases}
\end{align*}
If the condition above holds with the time axis reversed, then $w\in
A_q^-(\gamma)$ (the other \emph{parabolic Muckenhoupt class with time lag}).
It was shown in \cite[Theorem 1.2 (ii)]{kyy(arXiv:2608.13307)} by the last three 
authors of this article that, for any given time lag $\gamma\in(0,1)$, we have
\begin{align*}
A_\infty^+(\gamma)=\bigcup_{q\in[1,\infty)}A_q^+(\gamma).
\end{align*}

Kinnunen and Saari \cite{ks(na-2016)} introduced the \emph{parabolic
$\mathrm{BMO}$ spaces $\mathrm{BMO}^+(\gamma)$} and
\emph{$\mathrm{BMO}^-(\gamma)$ with time lag $\gamma\in[0,1)$}, which are
defined, respectively, to be the sets of all $f\in L_\mathrm{loc}^1$ such that
\begin{align*}
\|f\|_{\mathrm{BMO}^+(\gamma)}=\sup_{R\in\mathcal{R}}\fint_{R^-(\gamma)}
\bigl[f-f_{R^+(\gamma)}\bigr]_+<\infty
\end{align*}
and
\begin{align*}
\|f\|_{\mathrm{BMO}^-(\gamma)}=\sup_{R\in\mathcal{R}}\fint_{R^+(\gamma)}
\bigl[f-f_{R^-(\gamma)}\bigr]_+<\infty.
\end{align*}
Inspired by the above definitions, we define the \emph{parabolic $\mathrm{BLO}$
spaces $\mathrm{BLO}^+(\gamma)$} and \emph{$\mathrm{BLO}^-(\gamma)$ with time lag
$\gamma\in[0,1)$} to be, respectively, the sets of all
$f\in L_\mathrm{loc}^1$ such that
\begin{align*}
\|f\|_{\mathrm{BLO}^+(\gamma)}=\sup_{R\in\mathcal{R}}\fint_{R^-(\gamma)}
\bigl[f-\mathop\mathrm{ess\,inf}_{R^+(\gamma)}f\bigr]_+<\infty
\end{align*}
and
\begin{align*}
\|f\|_{\mathrm{BLO}^-(\gamma)}=\sup_{R\in\mathcal{R}}\fint_{R^+(\gamma)}
\bigl[f-\mathop\mathrm{ess\,inf}_{R^-(\gamma)}f\bigr]_+<\infty.
\end{align*}
Here, and thereafter, we \emph{always suppress} the variables
$(x,t)$ in the notation and, for any function $f$ on $\mathbb{R}^{n+1}$,
let $f_+=\max\{f,\,0\}$ and $f_-=-\min\{f,\,0\}$.

Let $\theta\in[0,1)$ and $A\subset\mathbb{R}^{n+1}$ be
measurable with $|A|\in(0,\infty)$. For any measurable function $f$ on $A$, define the
\emph{$\theta$-maximal median $M_\theta(f,A)$ of $f$ over $A$} by setting
\begin{align*}
M_\theta(f,A)=\sup\bigl\{\lambda\in\mathbb{R}:
|A\cap\{f<\lambda\}|\leq\theta|A|\bigr\}
\end{align*}
with the convention that $\sup\emptyset=-\infty$.

With the above preparation, we are ready to state our main results. We begin with a 
characterization of the parabolic Muckenhoupt  $A_\infty^+(\gamma)$ class with time lag 
in terms of maximal medians, which plays an important role in establishing the median 
characterizations of parabolic BMO and BLO spaces below. This result is a 
parabolic analogue of the one-dimensional one-sided result established by Goksan and 
Uriarte-Tuero \cite[Theorem 1.5]{gu(arXiv:2607.01167)}.

\begin{theorem}\label{median Aq+}
Let $\gamma,\theta\in(0,1)$ and $w$ be a nonnegative measurable function on 
$\mathbb{R}^{n+1}$ which is almost everywhere positive. 
Then the following statements are equivalent.
\begin{enumerate}
\item[$\mathrm{(i)}$] $w\in A_\infty^+(\gamma)$.

\item[$\mathrm{(ii)}$] There exists a positive constant
$C$ such that, for any $R\in\mathcal{R}$,
\begin{align}\label{20261021.2215}
\fint_{R^-(\gamma)}w\leq C M_\theta\bigl(w,R^+(\gamma)\bigr).
\end{align}
\end{enumerate}
Moreover, $[w]_{A_\infty^+(\gamma)}$ and the least admissible constant $C$ in 
\eqref{20261021.2215} control each other, with the corresponding bounds depending only 
on $n,p,\gamma$, and $\theta$.
\end{theorem}

The second main result of this article is a median characterization of
$\mathrm{BMO}^+(\gamma)$. Note that this characterization indeed provides an equivalent 
norm of $\mathrm{BMO}^+(\gamma)$ and one advantage of this equivalent norm is that we do
not need to assume the local integrability of the function a priori.

\begin{theorem}\label{median BMO+}
Let $\gamma\in(0,1)$, $0<\theta<\Theta<1$, and $f$ be a measurable
function on $\mathbb{R}^{n+1}$. Then the following assertions hold.
\begin{enumerate}
\item[$\mathrm{(i)}$] $f\in\mathrm{BMO}^+(\gamma)$ if and only if
\begin{align}\label{20261015.0852}
\sup_{R\in\mathcal{R}}\bigl[M_\Theta\bigl(f,R^-(\gamma)\bigr)
-M_\theta\bigl(f,R^+(\gamma)\bigr)\bigr]<\infty.
\end{align}
Moreover,
\begin{align*}
\|f\|_{\mathrm{BMO}^+(\gamma)}\sim\sup_{R\in\mathcal{R}}
\bigl[M_\Theta\bigl(f,R^-(\gamma)\bigr)-M_\theta\bigl(f,R^+(\gamma)\bigr)\bigr],
\end{align*}
where the positive equivalence constants are independent of $f$.
\item[$\mathrm{(ii)}$] $f\in\mathrm{BLO}^+(\gamma)$ if and only if
\begin{align}\label{20261015.2004}
\sup_{R\in\mathcal{R}}\bigl[M_\Theta\bigl(f,R^-(\gamma)\bigr)
-\mathop\mathrm{ess\,inf}_{R^+(\gamma)}f\bigr]<\infty.
\end{align}
Moreover,
\begin{align*}
\|f\|_{\mathrm{BLO}^+(\gamma)}\sim\sup_{R\in\mathcal{R}}
\bigl[M_\Theta\bigl(f,R^-(\gamma)\bigr)
-\mathop\mathrm{ess\,inf}_{R^+(\gamma)}f\bigr],
\end{align*}
where the positive equivalence constants are independent of $f$.
\end{enumerate}
\end{theorem}

Theorem \ref{median BMO+}(i) is a parabolic analogue of the characterization of 
one-sided BMO established by Goksan and Uriarte-Tuero \cite[Theorem 
1.6]{gu(arXiv:2607.01167)}. The corresponding Euclidean results were obtained by 
Pasquariello and Uriarte-Tuero \cite[Theorem 1.2]{pu(2507.21020)}. Our approach relies 
on a parabolic median John–Nirenberg inequality and the characterization of 
$A_\infty^+(\gamma)$ established in Theorem \ref{median Aq+}. Upon completing this 
article, we learned that Lahdelma and V\"ah\"akangas \cite[Theorems 1.3 and 1.4]{lv2026} 
had independently obtained results equivalent to Theorem \ref{median BMO+}. Their 
approach is based on parabolic reverse median inequalities, the parabolic Muckenhoupt 
classes $A_q^+(\gamma)$, and Coifman--Rochberg type characterizations. We also establish 
median characterizations of $\mathrm{BMO}^+(\gamma)$ and $\mathrm{BLO}^+(\gamma)$ using p
parabolic rectangles with zero time lag (see Lemma \ref{median BMO+ 2}).

Recall that the \emph{parabolic distance $d_p$} on $\mathbb{R}^{n+1}\times
\mathbb{R}^{n+1}$ is defined by setting, for any $(x,t)=(x_1,\dots,x_n,t),
(y,s)=(y_1,\dots,y_n,s)\in\mathbb{R}^{n+1}$,
\begin{align*}
d_p((x,t),(y,s))=\max\bigl\{\|x-y\|_\infty,\,|t-s|^\frac1p\bigr\},
\end{align*}
where $\|x-y\|_\infty=\max\{|x_1-y_1|,\dots,|x_n-y_n|\}$. For any nonempty
subset $E\subset\mathbb{R}^{n+1}$, the \emph{parabolic distance from $(x,t)$ to $E$}
is defined by setting 
\begin{align*}
d_p((x,t),E)=\inf_{(y,s)\in E}d_p((x,t),(y,s)).
\end{align*}
The relationship between porosity and Muckenhoupt distance weights has attracted 
considerable attention in recent years. In particular, Vasin \cite{v(jms-2005)} on the 
unit circle and Anderson, Lehrb\"ack, Mudarra and V\"ah\"akangas \cite{almv(jfa-2024)} 
in the Euclidean setting characterized those sets for which some negative power of the 
distance function belongs to the Muckenhoupt $A_1$ class in terms of weak porosity. For 
further developments on weak porosity and its characterizations, we refer to 
\cite{agg(2406.14369), m(arXiv:2607.23686), m(2306.11419), v(jam-2025)}. More recently, 
G\'omez Vargas \cite{g(2507.18805)} and Pasquariello and Uriarte-Tuero 
\cite{pu(2507.21020)} obtained geometric characterizations of Muckenhoupt $A_q$ distance 
weights for $q\in(1,\infty]$. For applications of distance weights to fractional 
integrals and Hardy–Sobolev inequalities, see, for instance, \cite{diltv(pa-2019), 
ms(arXiv:2607.03769)}. In the parabolic setting, the last three authors of the present 
article \cite[Definition 5.21]{kyy(2602.09741)} introduced the notion of parabolic weak 
porosity (see Section \ref{section3}) and they showed that, for any nonempty subset
$E\subset\mathbb{R}^{n+1}$, if there exists $\alpha\in(0,\infty)$ such that
$d_p(\cdot,E)^{-\alpha}\in A_1^+(\gamma)$, then $E$ must be parabolic weakly porous (see 
\cite[Lemma 5.24]{kyy(2602.09741)}). Lahdelma, Myyryl\"ainen and V\"ah\"akangas 
\cite{lmv(2604.12561)} proved the converse result, thereby providing the following 
complete characterization of parabolic Muckenhoupt distance functions 
in terms of parabolic weak porosity.

\begin{thmAlph}\label{A1+ and weakly porous}
Let $\gamma\in(0,1)$ and let $E\subset\mathbb{R}^{n+1}$ be a nonempty set.
Then the following statements are mutually equivalent.
\begin{enumerate}
\item[$\mathrm{(i)}$] $-\ln d_p(\cdot,E)\in\mathrm{BLO}^+(\gamma)$.

\item[$\mathrm{(ii)}$] There exists $\alpha\in(0,\infty)$ such that 
$d_p(\cdot,E)^{-\alpha}\in A_1^+(\gamma)$.

\item[$\mathrm{(iii)}$] $E$ is $\gamma$-forward-in-time parabolic weakly porous.
\end{enumerate}
\end{thmAlph}

In this article, we employ the time-strip-extended parabolic dyadic lattice to
introduce parabolic median porosity (see Definition
\ref{parbolic median porosity}), and, applying this concept and Theorem
\ref{median BMO+}, we give the following complete characterization of the parabolic
Muckenhoupt $A_q^+(\gamma)$ distance weights for $q\in(1,\infty]$. This is the third
main result of this article. Using Theorem \ref{median BMO+}, we also provide an
alternative proof of Theorem \ref{A1+ and weakly porous}.

\begin{theorem}\label{Aq+ and median porous}
Let $q\in(1,\infty]$, $\gamma\in(0,1)$ and let $E\subset\mathbb{R}^{n+1}$ be a nonempty 
set. Then the following assertions are mutually equivalent.
\begin{enumerate}
\item[$\mathrm{(i)}$] $\ln d_p(\cdot,E)\in\mathrm{BMO}^-(\gamma)$.

\item[$\mathrm{(ii)}$] $-\ln d_p(\cdot,E)\in\mathrm{BMO}^+(\gamma)$.

\item[$\mathrm{(iii)}$] There exists $\alpha\in(0,\infty)$ such that 
$d_p(\cdot,E)^{-\alpha}\in A_q^+(\gamma)$.

\item[$\mathrm{(iv)}$] $E$ is $\gamma$-forward-in-time parabolic median porous.
\end{enumerate}
\end{theorem}

Theorem \ref{Aq+ and median porous} [resp. Theorem \ref{A1+ and weakly porous}]
merely indicates that if a non-empty proper subset $E\subset\mathbb{R}^{n+1}$ is
parabolic median porous [resp. parabolic weakly porous], then, for any given
$q\in(1,\infty]$, there \emph{exists} $\alpha\in(0,\infty)$ such that 
$d_p(\cdot,E)^{-\alpha}\in A_q^+(\gamma)$ [resp. $\in A_1^+(\gamma)$]. A closely related 
and natural question is that, for any given nonempty subset $E\subset\mathbb{R}^{n+1}$ 
(without a priori assuming it to be parabolic median porous) and any given 
$q\in[1,\infty]$, what is the precise range of powers $\alpha$ for which 
$d_p(\cdot,E)^{-\alpha}$ belongs to $A_q^+(\gamma)$. Regarding this problem, in the 
Euclidean setting, Anderson, Lehrb\"ack, Mudarra, and V\"ah\"akangas \cite[Definition 
6.1]{almv(jfa-2024)} ingeniously introduced the notion of Muckenhoupt exponent of a set 
and utilized this concept to give the sharp range of indices for powers of distance 
functions belonging to classical Muckenhoupt $A_1$ classes (see \cite[Theorem 
1.3]{almv(jfa-2024)}). Roughly speaking, the Muckenhoupt exponent can be viewed as a 
refinement of the Assouad dimension. Subsequently, Pasquariello and Uriarte-Tuero
\cite[Definition 8.6]{pu(2507.21020)} generalized the notion of the Muckenhoupt
exponent, and thereby provided the sharp range of indices for powers of distance
functions belonging to classical Muckenhoupt $A_q$ weight classes for any given
$q\in(1,\infty]$ (see \cite[Theorem 1.12]{pu(2507.21020)}). In the one-dimensional
one-sided setting, Goksan and Uriarte-Tuero
\cite[Definition 6.2]{gu(arXiv:2607.01167)} introduced the concept of the one-sided
Muckenhoupt exponent and accordingly gave the sharp ranges of indices for powers of
distance functions belonging to, respectively, the one-dimensional one-sided
Muckenhoupt $A_1$ and $A_\infty$ classes (see
\cite[Theorems 1.9 and 1.10]{gu(arXiv:2607.01167)}).

Inspired by the aforementioned works, in this article, for any given nonempty
subset $E\subset\mathbb{R}^{n+1}$, we introduce the parabolic Muckenhoupt 
exponent with time lag of $E$ (see Definition \ref{parabolic M exponent}) and, based 
on this, for any given $q\in[1,\infty]$, we provide the sharp range of $\alpha$ for 
which $d_p(\cdot,E)^{-\alpha}\in A_q^+(\gamma)$, as presented in the result below.
This is also the fourth main result of this article.

\begin{theorem}\label{A_q sharp parabolic M exponent}
Let $\gamma\in(0,1)$, $q\in(1,\infty)$, $\alpha\in\mathbb{R}$, and 
$E\subset\mathbb{R}^{n+1}$ be nonempty. Then the following statements hold.
\begin{enumerate}
\item[$\mathrm{(i)}$] $d_p(\cdot,E)^{-\alpha}\in A_1^+(\gamma)$ if and only if
$\alpha\in(0,\mathrm{Mu}_1^{\gamma+}(E))\cup\{0\}$.

\item[$\mathrm{(ii)}$] $d_p(\cdot,E)^{-\alpha}\in A_q^+(\gamma)$ if and only if
$\alpha\in(-(q-1)\mathrm{Mu}_{q'}^{\gamma-}(E),\mathrm{Mu}_q^{\gamma+}(E))
\cup\{0\}$.

\item[$\mathrm{(iii)}$] $d_p(\cdot,E)^{-\alpha}\in A_\infty^+(\gamma)$ if and only if
$\alpha\in(-\sup_{r\in(1,\infty)}(r-1)\mathrm{Mu}_{r'}^{\gamma-}(E),
\mathrm{Mu}_\infty^{\gamma+}(E))\cup\{0\}$.
\end{enumerate}
\end{theorem}

The organization of the remainder of this article is as follows. In Section 
\ref{section2}, we first prove Theorem \ref{median Aq+}. We then establish a chaining 
estimate for maximal medians and a parabolic median John–Nirenberg inequality (see 
Lemmas \ref{lem:20261026.2257} and \ref{lem:20261112.1107}). Applying these results and 
identifying the two formulations of parabolic BLO (see Lemma \ref{lem:20261110.2043}), 
we prove Theorem \ref{median BMO+}. In Section \ref{section3}, we introduce the 
parabolic median porosity, prove Theorem \ref{Aq+ and median porous} and give an  
alternative proof of Theorem \ref{A1+ and weakly porous}. We also obtain zero time lag 
median characterizations of $\mathrm{BMO}^+(\gamma)$ and $\mathrm{BLO}^+(\gamma)$ and 
prove that the two notions of parabolic porosity are independent of the time lag (see 
Lemma \ref{median BMO+ 2} and 
Corollary \ref{parabolic median porous time lag independent}). We then relate one-sided 
and two-sided parabolic porosity, using in particular the characterization of two-sided 
parabolic BMO in Lemma \ref{median PBMO}, and give three examples illustrating the 
distinctions among these notions (see Examples 
\ref{porous example 1}--\ref{porous example 3}). In Section \ref{section4}, we introduce 
the parabolic Muckenhoupt exponents and identify them with the critical powers of the 
distance function (see Lemma \ref{lem:20261213.1626}). Finally, combining this 
characterization with the self-improving property of parabolic Muckenhoupt weights and 
duality, we prove Theorem \ref{A_q sharp parabolic M exponent}.

We end this introduction by making some notational conventions. Throughout
this article, let $\mathbb{N}=\{1,\,2,\,\dots\}$ and
$\mathbb{Z}_+=\mathbb{N}\cup\{0\}$. Let $\mathbf{0}$ denote the origin of
$\mathbb{R}^n$. For any $s\in\mathbb{R}$, the \emph{notation}
$\lceil s\rceil$ denotes the smallest integer not less than $s$ and the
\emph{notation} $\lfloor s\rfloor$ denotes the largest integer not greater than
$s$. For any given $q\in[1,\infty]$, we denote by $q'$ its \emph{conjugate
exponent}, i.e., $\frac1q+\frac{1}{q'}=1$. 
The \emph{notation} $f\lesssim g$ means that there exists a positive constant $C$
such that $f\leq Cg$. If $f\lesssim g$ and $g\lesssim f$, then we write $f\sim
g$. If $f\leq Cg$ and $g=h$ or $g\leq h$, we then write $f\lesssim g=h$ or
$f\lesssim g\leq h$. For any measurable set $A\subset\mathbb{R}^{n+1}$, we
denote by $|A|$ its Lebesgue measure. For any rectangle
$R=Q(x,L)\times[t,T)\subset\mathbb{R}^{n+1}$ with
$x\in\mathbb{R}^n$, $L\in(0,\infty)$, and $-\infty<t<T<\infty$, let
$l_x(R)=L$ and $l_t(R)=T-t$. For any $A\subset\mathbb{R}^{n+1}$, denote by
the \emph{notation} $\mathrm{pr}_x(A)$ the projection of $A$ to $\mathbb{R}^n$
and by the \emph{notation} $\mathrm{pr}_t(A)$ the projection of $A$ to the time axis.
For any $A\subset\mathbb{R}^{n+1}$ and $(x,t)\in\mathbb{R}^{n+1}$, let 
$A+(x,t):=\{(y+x,s+t)\in\mathbb{R}^{n+1}:(y,s)\in A\}$.
When taking suprema over subsets of $[0,\infty)$, we adopt the convention that 
the $\sup\emptyset=0$, and when taking suprema over subsets of $\mathbb{R}$, we 
adopt the convention that $\sup\emptyset=-\infty$. Each time the convention is
stated explicitly. Finally, in all proofs, we consistently retain the notation 
introduced in the original theorem (or related statement).

\section{Proofs of Theorem \ref{median Aq+} and Theorem \ref{median BMO+}}
\label{section2}

In this section, we prove Theorems \ref{median Aq+} and \ref{median BMO+}.
To begin with, we recall some basic properties of maximal medians.
The proof of Lemma \ref{median basic property}(i) can be found in
\cite[p.\,229]{pt(sm-2012)}. In addition, Lemma \ref{median basic property}(ii) is
exactly \cite[Lemma 2.12(a)]{gu(arXiv:2607.01167)}, Lemma
\ref{median basic property}(iii) is precisely \cite[Lemma
2.12(e)]{gu(arXiv:2607.01167)}, Lemma \ref{median basic property}(iv) follows directly 
from \cite[Lemma 6.2(vi)]{kmy(ma-2023)}, Lemma \ref{median basic property}(v) is 
exactly \cite[Lemma 6.2(iv)]{kmy(ma-2023)}, and Lemma \ref{median basic property}(vi) is 
precisely \cite[Proposition 1.1(i)]{pt(sm-2012)}.

\begin{lemma}\label{median basic property}
Let $0\leq\theta<\Theta<1$, $A\subset\mathbb{R}^{n+1}$ be a bounded measurable
subset with $|A|\in(0,\infty)$, and $f$ be a measurable function on $A$. 
Then the following statements hold.
\begin{enumerate}
\item[$\mathrm{(i)}$] $|A\cap\{f<M_\theta(f,A)\}|\leq\theta|A|$ and
$|A\cap\{f>M_\theta(f,A)\}|\leq(1-\theta)|A|$.

\item[$\mathrm{(ii)}$] If $\theta>0$, then $M_\theta(f,A)\in\mathbb{R}$.

\item[$\mathrm{(iii)}$] If  $\theta>0$ and there exists a constant $c\in\mathbb{R}$ such 
that $f>c$ almost everywhere on $A$, then $M_\theta(f,A)>c$.

\item[$\mathrm{(iv)}$] If $\theta>0$, then, for any $c\in(0,\infty)$,
$M_\theta(cf,A)=cM_\theta(f,A)$.

\item[$\mathrm{(v)}$] If $\theta>0$, then, for any continuous and increasing 
function $g$ on an interval containing the range of $f$ and $M_\theta(f,A)$, we have
$g(M_\theta(f,A))=M_\theta(g\circ f,A)$.

\item[$\mathrm{(vi)}$] $M_\theta(f,A)\leq M_\Theta(f,A)$.
\end{enumerate}
\end{lemma}

Then we are ready to prove Theorem \ref{median Aq+}.

\begin{proof}[Proof of Theorem \ref{median Aq+}]
We first prove the implication (i)$\implies$(ii). Let $w\in A_\infty^+(\gamma)$. 
Using \cite[Theorem 1.2(ii)]{kyy(arXiv:2608.13307)} and its proof, we find that there 
exists $q\in(1,\infty)$ such that $w\in A_q^+(\gamma)$, where both $q$ and 
$[w]_{A_q^+(\gamma)}$ can be controlled in terms of $n,p,\gamma$, and 
$[w]_{A_\infty^+(\gamma)}$. By (i)--(iii) of Lemma \ref{median basic property}(i), we 
obtain, for any $R\in\mathcal{R}$, $M_\theta(w,R^+(\gamma))\in(0,\infty)$ and
\begin{align*}
|R^+(\gamma)\cap\{w\leq M_\theta\bigl(w,R^+(\gamma)\bigr)\}|
\geq\theta|R^+(\gamma)|,
\end{align*}
which further implies that
\begin{align*}
\fint_{R^+(\gamma)}w^\frac{1}{1-q}&\geq\frac{1}{|R^+(\gamma)|}
\int_{R^+(\gamma)\cap\{w\leq M_\theta(w,R^+(\gamma))\}}w^\frac{1}{1-q}\\
&\geq\frac{|R^+(\gamma)\cap\{w\leq M_\theta(w,R^+(\gamma))\}|}{|R^+(\gamma)|}
\left[M_\theta\bigl(w,R^+(\gamma)\bigr)\right]^\frac{1}{1-q}\\
&\geq\theta\left[M_\theta\bigl(w,R^+(\gamma)\bigr)\right]^\frac{1}{1-q}.
\end{align*}
Therefore, for any $R\in\mathcal{R}$,
\begin{align*}
\fint_{R^-(\gamma)}w\leq[w]_{A_q^+(\gamma)}
\left[\fint_{R^+(\gamma)}w^\frac{1}{1-q}\right]^{1-q}
\leq\theta^{1-q}[w]_{A_q^+(\gamma)}M_\theta\left(w,R^+(\gamma)\right),
\end{align*}
and hence (ii) holds with $C=\theta^{1-q}[w]_{A_q^+(\gamma)}$.

Next, we show the implication (ii)$\implies$(i). From Lemma
\ref{median basic property}(ii) and \eqref{20261021.2215}, we deduce that
$w\in L_\mathrm{loc}^1$, and hence is a weight. Let
$\beta\in(0,\min\{\frac12,\,\frac{1}{C}\})$ and $\alpha\in(\theta,1)$.
Then, for any $R\in\mathcal{R}$, $\beta w_{R^-(\gamma)}<M_\theta(w,R^+(\gamma))$.
This, together with Lemma \ref{median basic property}(i), further implies that
\begin{align*}
|R^+(\gamma)\cap\{w<\beta w_{R^-(\gamma)}\}|
&\leq|R^+(\gamma)\cap\{w<M_\theta\bigl(w,R^+(\gamma)\bigr)\}|\\
&\leq\theta|R^+(\gamma)|<\alpha|R^+(\gamma)|.
\end{align*}
From this and an equivalent characterization of $A_\infty^+(\gamma)$ established
in \cite[Theorem 4.1(v)]{km(am-2024)}, we deduce that $w\in A_\infty^+(\gamma)$
with $[w]_{A_\infty^+(\gamma)}$ depending only on $n,p,\gamma,\theta$, and $C$.
Thus, (i) holds. This completes the proof of the implication (ii)$\implies$(i)
and hence Theorem \ref{median Aq+}.
\end{proof}

We turn to show Theorem \ref{median BMO+}. To do this, we first apply a chaining
argument to prove the following median control between comparable
past-future rectangle pairs.

\begin{lemma}\label{lem:20261026.2257}
Let $\gamma\in(0,1)$, $0<\theta<\sigma\leq\tau<\Theta<1$, $\Lambda\in[1,\infty)$,
and $f$ be a measurable function on $\mathbb{R}^{n+1}$ satisfying
\begin{align}\label{20261019.1642}
\mathfrak{M}_{\gamma,\theta,\Theta}(f)
=\sup_{R\in\mathcal{R}}\left[M_\Theta\left(f,R^-(\gamma)\right)
-M_\theta\bigl(f,R^+(\gamma)\bigr)\right]<\infty.
\end{align}
Then there exists a positive constant
$C(n,p,\gamma,\theta,\sigma,\tau,\Theta,\Lambda)$ such that, for any pair of rectangles
\begin{align*}
R=Q\left(x_R,L_{R,x}\right)\times\left[t_R,t_R+L_{R,t}\right),\,
P=Q\left(x_P,L_{P,x}\right)\times\left[t_P,t_P+L_{P,t}\right)
\end{align*}
with $(x_R,t_R),(x_P,t_P)\in\mathbb{R}^{n+1}$ and $L_{R,x},L_{R,t},L_{P,x},L_{P,t}\in
(0,\infty)$, we have
\begin{align*}
M_\tau(f,R)\leq M_\sigma(f,P)+C(n,p,\gamma,\theta,\sigma,\tau,\Theta,\Lambda)
\mathfrak{M}_{\gamma,\theta,\Theta}(f)
\end{align*}
if the following conditions hold:
\begin{enumerate}
\item[$\mathrm{(i)}$] $L_{R,x}\in\{L_{P,x},\,\frac{L_{P,x}}{2}\}$,

\item[$\mathrm{(ii)}$] $\frac{L_{R,x}^p}{\Lambda}\leq L_{R,t}\leq\Lambda L_{R,x}^p$ 
and $\frac{L_{P,x}^p}{\Lambda}\leq L_{P,t}\leq\Lambda L_{P,x}^p$,

\item[$\mathrm{(iii)}$] $\|x_R-x_P\|_\infty\leq\Lambda L_{P,x}$,

\item[$\mathrm{(iv)}$] $\inf\mathrm{pr}_t(P)-\sup\mathrm{pr}_t(R)
\geq\frac{L_{P,x}^p}{\Lambda}$ and
$\sup\mathrm{pr}_t(P)-\inf\mathrm{pr}_t(R)\leq\Lambda L_{P,x}^p$.
\end{enumerate}
\end{lemma}

\begin{proof}
Let 
\begin{align*}
R=Q\left(x_R,L_{R,x}\right)\times\left[t_R,t_R+L_{R,t}\right)
\quad\text{and}\quad
P=Q\left(x_P,L_{P,x}\right)\times\left[t_P,t_P+L_{P,t}\right)
\end{align*}
be two rectangles satisfying (i)--(iv). Moreover, let 
$\eta=\frac12\min\{\sigma-\theta,\,\Theta-\tau\}$,
$\nu=\frac{\Theta-\theta}{2(n+1)}$, and
$N=N(n,p,\gamma,\theta,\sigma,\tau,\Theta,\Lambda)\in\mathbb{N}$ be such that
\begin{align}\label{20261027.2128}
\frac{1-\gamma}{2^{Np}}\leq\frac{\eta}{\Lambda2^p}
\quad\text{and}\quad
\frac{1+\gamma}{2^{Np}}\leq\min\left\{\frac{1}{4\Lambda},\,
\sqrt{\frac{\nu(1-\gamma)}{\Lambda2^{Np}}},\,
\frac{\nu}{\Lambda(\Lambda+2)2^{N+1}}\right\}.
\end{align}
Divide each edge of $Q(x_R,L_{R,x})$ into $2^NL_{R,x}/L_{P,x}$ equally long
half-open intervals with length $2l$, where $\ell=L_{P,x}/2^N$, and
partition each edge of $Q(x_P,L_{P,x})$ into $2^N$ equally long half-open intervals
with length $2\ell$. Divide $[t_R,t_R+L_{R,t})$ as
\begin{align*}
\left[t_R,t_R+L_{R,t}\right)&=\bigcup_{k\in\mathbb{Z}_+\cap[0,k_R]}
\left[t_R+k(1-\gamma)\ell^p,t_R+(k+1)(1-\gamma)\ell^p\right)\\
&\quad\cup\left[t_R+(k_R+1)(1-\gamma)\ell^p,t_R+L_{R,t}\right)
\end{align*}
and partition $[t_P,t_P+L_{P,t})$ as
\begin{align*}
\left[t_P,t_P+L_{P,t}\right)&=\bigcup_{k\in\mathbb{Z}_+\cap[0,k_P]}
\left[t_P+k(1-\gamma)\ell^p,t_P+(k+1)(1-\gamma)\ell^p\right)\\
&\quad\cup\left[t_P+(k_P+1)(1-\gamma)\ell^p,t_P+L_{P,t}\right),
\end{align*}
where $k_R,k_P\in\mathbb{Z}_+$ satisfy
\begin{align*}
(k_R+1)(1-\gamma)\ell^p\leq L_{R,t}<(k_R+2)(1-\gamma)\ell^p
\end{align*}
and
\begin{align*}
(k_P+1)(1-\gamma)\ell^p\leq L_{P,t}<(k_P+2)(1-\gamma)\ell^p.
\end{align*}
Note that such $k_R,k_P$ exist because of (ii) and the first inequality in
\eqref{20261027.2128}. Dropping the temporal interval closest to the future,
we then obtain a sequence
\begin{align*}
\left\{R_i:i\in\mathbb{N}\cap
\left[1,\left(2^N\frac{L_{R,x}}{L_{P,x}}\right)^n(k_R+1)\right]\right\}
\end{align*}
of pairwise disjoint subrectangles of $R$ and a sequence
$\{P_j:j\in\mathbb{N}\cap[1,2^{Nn}(k_P+1)]\}$ of pairwise disjoint subrectangles
of $P$. In addition, from (i), (ii), and the first inequality in
\eqref{20261027.2128}, we infer that
\begin{align}\label{20261027.2223}
\left|R\setminus\bigcup_{i\in\mathbb{N}\cap
[1,(2^N\frac{L_{R,x}}{L_{P,x}})^n(k_R+1)]}R_i\right|\leq\eta|R|
\mbox{\ \ and\ \ }
\left|P\setminus\bigcup_{j\in\mathbb{N}\cap[1,2^{Nn}(k_P+1)]}P_j\right|
\leq\eta|P|.
\end{align}

We claim that there exist
$i_0\in\mathbb{N}\cap[1,(2^N\frac{L_{R,x}}{L_{P,x}})^n(k_R+1)]$ and
$j_0\in\mathbb{N}\cap[1,2^{Nn}(k_P+1)]$ such that
\begin{align*}
M_\Theta(f,R_{i_0})\geq M_\tau(f,R)
\mbox{\ \ and\ \ }M_\theta\left(f,P_{j_0}\right)\leq M_\sigma(f,P).
\end{align*}
Indeed, if, for any
$i\in\mathbb{N}\cap[1,(2^N\frac{L_{R,x}}{L_{P,x}})^n(k_R+1)]$,
$M_\Theta(f,R_i)<M_\tau(f,R)$, then
\begin{align*}
|R_i\cap\{f\geq M_\tau(f,R)\}|\leq(1-\Theta)|R_i|,
\end{align*}
which can be deduced directly from the definition of $M_\Theta(f,R_i)$. 
This, together with the first inequality in \eqref{20261027.2223}, further implies that
\begin{align*}
\left|R\cap\left\{f\geq M_\tau(f,R)\right\}\right|
&\leq\sum_{i\in\mathbb{N}\cap[1,(2^N\frac{L_{R,x}}{L_{P,x}})^n(k_R+1)]}
|R_i\cap\{f\geq M_\tau(f,R)\}|\\
&\quad+\Biggl|R\setminus\bigcup_{i\in\mathbb{N}\cap
[1,(2^N\frac{L_{R,x}}{L_{P,x}})^n(k_R+1)]}R_i\Biggr|\\
&\leq(1-\Theta)\sum_{i\in\mathbb{N}
\cap[1,(2^N\frac{L_{R,x}}{L_{P,x}})^n(k_R+1)]}|R_i|+\eta|R|\\
&\leq(1-\Theta+\eta)|R|<(1-\tau)|R|,
\end{align*}
which is in contradiction with Lemma \ref{median basic property}(i). Similarly,
if, for any $j\in\mathbb{N}\cap[1,2^{Nn}(k_P+1)]$,
$M_\theta(f,P_j)>M_\sigma(f,P)$, then 
\begin{align*}
\left|P_j\cap\{f\leq M_\sigma(f,P)\}\right|
\leq\left|P_j\cap\left\{f<M_\theta\left(f,P_j\right)\right\}\right|
\leq\theta\left|P_j\right|,
\end{align*}
which can be deduced from Lemma \ref{median basic property}(i). Combining this and the 
second inequality in \eqref{20261027.2223}, we obtain
\begin{align*}
|P\cap\{f\leq M_\sigma(f,P)\}|
&\leq\sum_{j\in\mathbb{N}\cap[1,2^{Nn}(k_P+1)]}
\left|P_j\cap\{f\leq M_\sigma(f,P)\}\right|\\
&\quad+\Biggl|P\setminus\bigcup_{j\in\mathbb{N}\cap[1,2^{Nn}(k_P+1)]}P_j\Biggr|\\
&\leq\theta\sum_{j\in\mathbb{N}\cap[1,2^{Nn}(k_P+1)]}\left|P_j\right|+\eta|P|
\leq(\theta+\eta)|P|<\sigma|P|,
\end{align*}
which is in contradiction with Lemma \ref{median basic property}(i). Therefore,
the above claim holds.

Next, we connect $R_{i_0}$ and $P_{j_0}$ by a chain of parabolic rectangle pairs with
time lag $\gamma$. Let
\begin{align*}
R_{i_0}=Q\left(x_{R_{i_0}},\ell\right)
\times\left[t_{R_{i_0}},t_{R_{i_0}}+(1-\gamma)\ell^p\right)
\end{align*}
and
\begin{align*}
P_{j_0}=Q\left(x_{P_{j_0}},\ell\right)\times\left[t_{P_{j_0}},
t_{P_{i_0}}+(1-\gamma)\ell^p\right)
\end{align*}
with $(x_{R_{i_0}},t_{R_{i_0}}),(x_{P_{j_0}},t_{j_{i_0}})\in\mathbb{R}^{n+1}$. From (i),
(iii), and (iv), it follow that
\begin{align}\label{20261028.2121}
\frac{L_{P,x}^p}{\Lambda}&\leq\inf\mathrm{pr}_t(P)-\sup\mathrm{pr}_t(R)
\leq t_{P_{j_0}}-t_{R_{i_0}}\notag\\
&\leq\sup\mathrm{pr}_t(P)-\inf\mathrm{pr}_t(R)\leq\Lambda L_{P,x}^p
\end{align}
and 
\begin{align*}
\left\|x_{P_{j_0}}-x_{R_{i_0}}\right\|_\infty\leq\|x_R-x_P\|+L_{R,x}+L_{P,x}
\leq(\Lambda+2)L_{P,x}.
\end{align*}
Let $M$ be the integer closest to
$\frac{t_{P_{j_0}}-t_{R_{i_0}}}{(1+\gamma)\ell^p}$. Then
\begin{align}\label{20261029.2111}
|(t_{P_{j_0}}-t_{R_{i_0}})-M(1+\gamma)\ell^p|
\leq\frac{(1+\gamma)\ell^p}{2}.
\end{align}
Furthermore, by \eqref{20261028.2121} and the second inequality in
\eqref{20261027.2128}, we find that
\begin{align}\label{20261029.2051}
M\geq\frac{t_{P_{j_0}}-t_{R_{i_0}}}{(1+\gamma)\ell^p}-1
\geq\frac{2^{Np}}{\Lambda(1+\gamma)}-1\geq2.
\end{align}
We construct the chain as follows. Let $U_0=R_{i_0}$ and
$V_0=U_0+(\mathbf{0},(1+\gamma)\ell^p)$. For any $j\in\mathbb{N}\cap[1,M-1]$, let
\[
U_j=V_{j-1}+\left(\frac{x_{P_{j_0}}-x_{R_{i_0}}}{M-1},
\frac{(t_{P_{j_0}}-t_{R_{i_0}})-M(1+\gamma)\ell^p}{M-1}\right)
\] 
and
$V_j=U_j+(\mathbf{0},(1+\gamma)\ell^p)$ (see Figure \ref{fig:20261102.2158}).
Then $V_{M-1}=P_{j_0}$ and, for any $j\in\mathbb{Z}_+\cap[0,M-1]$, there exists a
parabolic rectangle such that its $\gamma$-lower part is exactly $U_j$ and its
$\gamma$-upper part is precisely $V_j$. By the proven conclusion that
$\|x_{P_{j_0}}-x_{R_{i_0}}\|_\infty\leq(\Lambda+2)L_{P,x}$, the second inequality
in \eqref{20261027.2128}, \eqref{20261029.2051}, and \eqref{20261029.2111},
we conclude that 
\[
M-1\geq\frac{2^{Np}}{\Lambda(1+\gamma)}-2
\geq\frac{2^{Np}}{2\Lambda(1+\gamma)},
\] 
and hence
\begin{align*}
\left\|\frac{x_{P_{j_0}}-x_{R_{i_0}}}{M-1}\right\|_\infty
\leq\frac{2\Lambda(\Lambda+2)(1+\gamma)L_{P,x}}{2^{Np}}\leq\nu\ell
\end{align*}
and
\begin{align*}
\left|\frac{(t_{P_{j_0}}-t_{R_{i_0}})-M(1+\gamma)\ell^p}{M-1}\right|
\leq\Lambda\left(\frac{1+\gamma}{2^{Np}}\right)^2L_{P,x}^p
\leq\nu(1-\gamma)\ell^p.
\end{align*}
These, together with Bernoulli's inequality, which states that, for any
$s\in[-1,\infty)$, $(1+s)^{n+1}\geq1+(n+1)s$, further imply that,
for any $j\in\mathbb{N}\cap[1,M-1]$,
\begin{align}\label{20261029.2119}
\frac{|V_{j-1}\cap U_j|}{|V_{j-1}|}\geq(1-\nu)^{n+1}
=\left(1-\frac{\Theta-\theta}{2(n+1)}\right)^{n+1}
\geq1-\frac{\Theta-\theta}{2}>1-(\Theta-\theta).
\end{align}
On the other hand, observe that, for any measurable set $E,F\subset\mathbb{R}^{n+1}$
with $|E|=|F|\in(0,\infty)$, if $|E\setminus F|<(\Theta-\theta)|E|$, then
$M_\theta(f,F)\leq M_\Theta(f,E)$. Otherwise, choose
$\lambda\in(M_\Theta(f,E),M_\theta(f,F))$, then 
\begin{align*}
\Theta|E|&<|\{f<\lambda\}\cap E|
\leq|\{f<\lambda\}\cap F|+|E\setminus F|\\
&<\theta|F|+(\Theta-\theta)|E|=\Theta|F|,
\end{align*}
which contradicts $|E|>0$. From this, \eqref{20261029.2119}, and the assumption
\eqref{20261019.1642}, we infer that
\begin{align*}
M_\Theta\left(f,R_{i_0}\right)&=M_\Theta(f,U_0)\leq M_\theta(f,V_0)
+\mathfrak{M}_{\gamma,\theta,\Theta}(f)
\leq M_\Theta(f,U_1)+\mathfrak{M}_{\gamma,\theta,\Theta}(f)\\
&\leq M_\theta(f,V_1)+2\mathfrak{M}_{\gamma,\theta,\Theta}(f)\leq\cdots
\leq M_\theta(f,V_{M-1})+M\mathfrak{M}_{\gamma,\theta,\Theta}(f)\\
&=M_\theta(f,P_{j_0})+M\mathfrak{M}_{\gamma,\theta,\Theta}(f).
\end{align*}
This, together with the above claims that
$M_\Theta(f,R_{i_0})\geq M_\tau(f,R)$ and $M_\theta(f,P_{j_0})\leq M_\sigma(f,P)$,
and the fact that 
\[
M\leq\frac{t_{P_{j_0}}-t_{R_{i_0}}}{(1+\gamma)\ell^p}+1
\leq\frac{\Lambda2^{Np}}{1+\gamma}+1,
\] 
which can be deduced direct from the
definition of $M$ and \eqref{20261028.2121}, further implies that
\begin{align*}
M_\tau(f,R)&\leq M_\Theta(f,R_{i_0})
\leq M_\theta(f,P_{j_0})+M\mathfrak{M}_{\gamma,\theta,\Theta}(f)\\
&\leq M_\sigma(f,P)+\left(\frac{\Lambda2^{Np}}{1+\gamma}+1\right)
\mathfrak{M}_{\gamma,\theta,\Theta}(f).
\end{align*}
This completes the proof of Lemma \ref{lem:20261026.2257}.

\begin{figure}[H]
\centering
\begin{tikzpicture}[x=0.90cm,y=0.90cm,>=stealth, font=\small,line cap=round,
line join=round]
\draw[->] (-2,0)--(7,0) node[right] {$x$};
\draw[->] (-2,0)--(-2,9) node[above] {$t$};


\draw[blue,thick] (1,0.5) rectangle (4,1.5); 
\node[blue] at (2.5,1) {$U_0=R_{i_0}$};
\draw[red,thick] (1,2) rectangle (4,3); 


\draw[blue,thick] (1.5,2.25) rectangle (4.5,3.25); 
\node[red,anchor=east] at (1,2.5) {$V_0$};
\node[blue,anchor=west] at (4.5,5.5/2) {$U_1$};
\node at (5.5/2,5.25/2) {$V_0\cap U_1$};


\draw[red,thick,] (1.5,2.25+1.5) rectangle (4.5,3.25+1.5); 
\draw[blue,thick] (2,2.25+1.5+0.25) rectangle (5,3.25+1.5+0.25); 
\node[red,anchor=east] at (1.5,8.5/2) {$V_1$};
\node[blue,anchor=west] at (5,4.5) {$U_2$};
\node at (6.5/2,8.75/2) {$V_1\cap U_2$};
\node at (3.5,5.5) {$\vdots$};

\draw[blue,thick] (2.5,6) rectangle (5.5,7); 
\node[blue] at (4,6.5) {$U_{M-1}$};
\draw[red,thick] (2.5,7.5) rectangle (5.5,8.5); 
\node[red] at (4,8) {$V_{M-1}=P_{j_0}$};

\draw[densely dotted] (1,0.5)--(0.5,0.5);
\draw[densely dotted] (1,1.5)--(0.5,1.5);
\draw[<->] (0.75,0.5)--(0.75,1.5) node[midway,left] {$(1-\gamma)\ell^p$};
\draw[densely dotted] (4,2)--(4.5,2);
\draw[densely dotted] (4,0.5)--(4.5,0.5);
\draw[<->] (4.25,0.5)--(4.25,2) node[midway,right] {$(1+\gamma)\ell^p$};

\draw[densely dotted] (1.5,4.75)--(1.5,5.5);
\draw[densely dotted] (2,5)--(2,5.5);
\draw[<->] (1.5,5.25)--(2,5.25) node[midway,above]
{$\frac{x_{P_{j_0}}-x_{R_{i_0}}}{M-1}$};

\draw[densely dotted] (0.5,3)--(1,3);
\draw[densely dotted] (0.5,3.25)--(1.5,3.25);
\draw[<->] (0.75,3)--(0.75,3.25) node[midway,left]
{$\frac{(t_{P_{j_0}}-t_{R_{i_0}})-M(1+\gamma)\ell^p}{M-1}$};
\end{tikzpicture}
\caption{Schematic diagram of the chain from $R_{i_0}$ to $P_{j_0}$}
\label{fig:20261102.2158}
\end{figure}
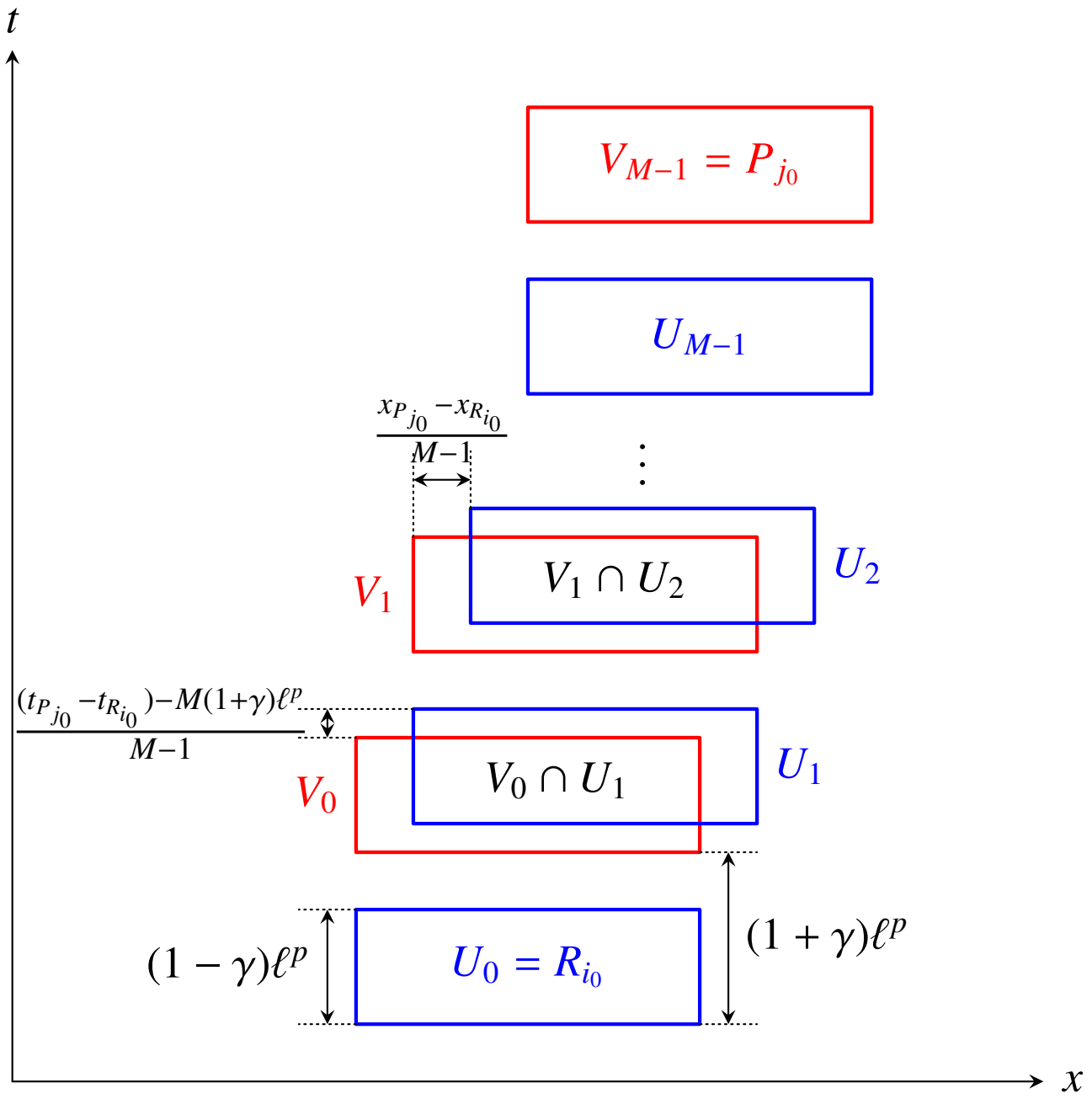
\end{proof}

Applying Lemma \ref{lem:20261026.2257}, we then establish the following parabolic
median John--Nirenberg inequality for functions.

\begin{lemma}\label{lem:20261112.1107}
Let $0<\gamma<\alpha<1$, $0<\theta<\sigma<\Theta<1$, and let $f$ be a measurable function
on $\mathbb{R}^{n+1}$ satisfying \eqref{20261019.1642}. Then there exist positive
constants $B=B(n,p,\gamma,\alpha,\theta,\sigma,\Theta)$ and
$\varepsilon=\varepsilon(n,p,\gamma,\alpha,\theta,\sigma,\Theta)$ such that, for any
$R\in\mathcal{R}$ and $\lambda\in(0,\infty)$, we have
\begin{align}\label{20261021.2220}
|R^-(\alpha)\cap\left\{f-M_\sigma\bigl(f,R^+(\alpha)\bigr)>\lambda\right\}
|\leq Be^{-\varepsilon\lambda/\mathfrak{M}_{\gamma,\theta,\Theta}(f)}
|R^-(\alpha)|.
\end{align}
\end{lemma}

\begin{figure}[H]
\centering
\begin{tikzpicture}[x=0.9cm,y=0.9cm,>=stealth,font=\small,scale=1]
\draw[->] (-1,-1.5)--(7,-1.5) node[right] {$x$};
\draw[->] (-1,-1.5)--(-1,8) node[above] {$t$};
\draw[dashed,gray] (0,6)--(0,7);
\draw[dashed,gray] (3,6)--(3,7);
\draw[dashed,gray] (6,6)--(6,7);
\draw[dashed,gray] (0,0)--(0,-1);
\draw[dashed,gray] (3,0)--(3,-1);
\draw[dashed,gray] (6,0)--(6,-1);

\draw[red,thick] (0,3) rectangle (6,6);
\draw[red,thick] (0,0) rectangle (3,1); 
\draw[red,thick] (3,0) rectangle (6,1);
\node[red] at (1.5,0.5) {$P$};

\draw[red,thick] (0,1) rectangle (3,2); 
\node[red] at (1.5,1.5) {$P+(\mathbf{0},l_t(P))$};
\draw[red,thick] (3,1) rectangle (6,2);

\draw[red,thick] (0,2) rectangle (3,3);
\node[red] at (1.5,2.5) {$P+(\mathbf{0},2l_t(P))$}; 
\draw[red,thick] (3,2) rectangle (6,3);

\draw[red,thick] (0,3) rectangle (3,4);
\draw[red,thick] (3,3) rectangle (6,4);

\draw[red,thick] (0,4) rectangle (3,5);
\draw[red,thick] (3,4) rectangle (6,5);

\draw[red,thick] (0,5) rectangle (3,6);
\draw[red,thick] (3,5) rectangle (6,6);

\draw[blue,thick] (0,0) rectangle (6,3); 
\node[blue] at (6.5,1.5) {$R$};

\node at (1.5,6.5) {$\vdots$};
\node at (4.5,6.5) {$\vdots$};
\node at (1.5,-0.5) {$\vdots$};
\node at (4.5,-0.5) {$\vdots$};
\end{tikzpicture}
\caption{Schematic diagram of the time-strip-extended parabolic dyadic lattice}
\label{fig:20261102.2203}
\end{figure}
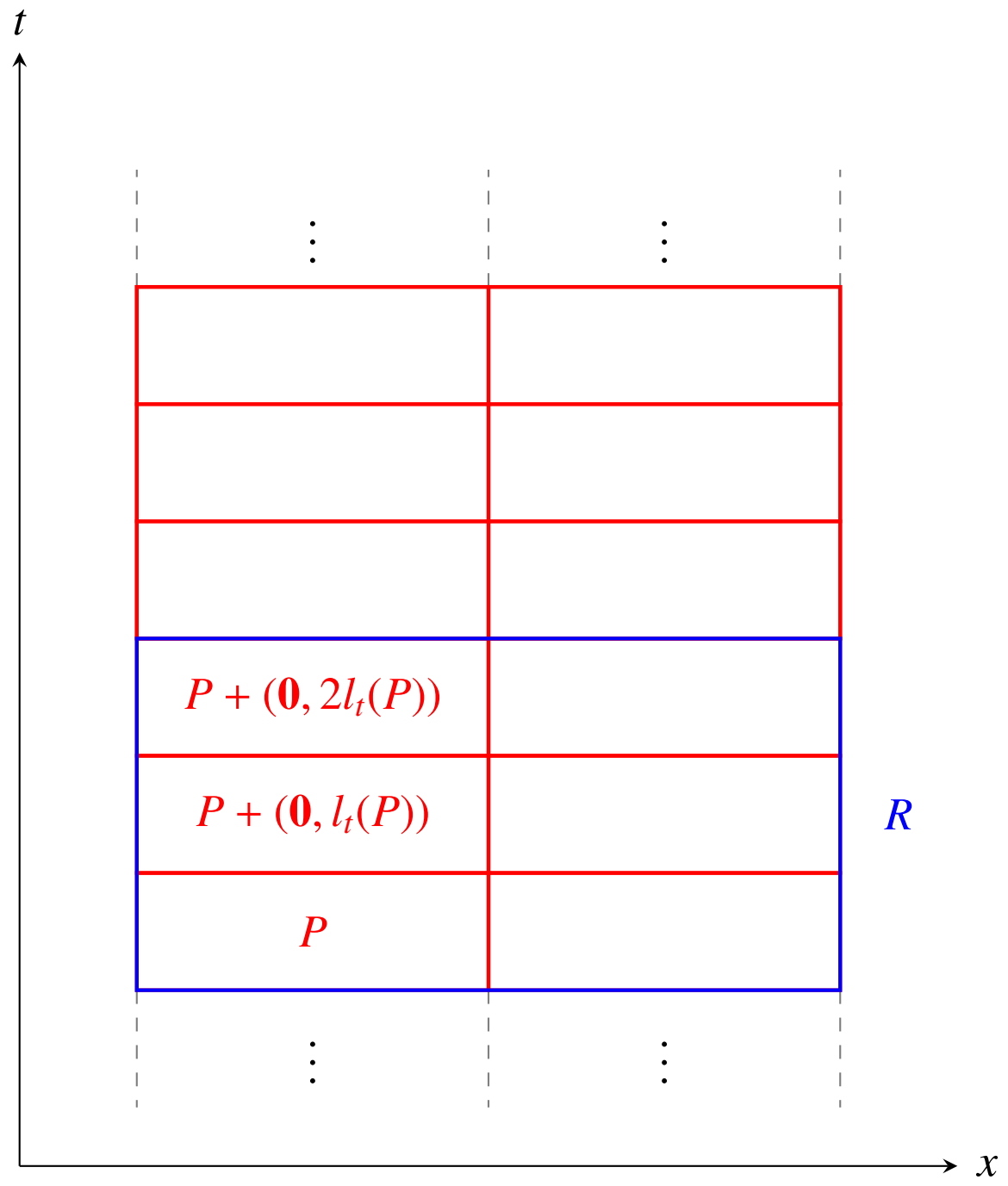

To show Lemma \ref{lem:20261112.1107}, we first construct the time-strip-extended
parabolic dyadic lattice by borrowing some ideas from \cite{lmv(2604.12561)}.
we shall also use this time-strip-extended parabolic dyadic lattice in both the proof
of Theorem \ref{median BMO+} and the concepts of parabolic weak porosity and
parabolic median porosity in Section \ref{section3}. Let
$R=Q(x,L)\times[t,t+L_0)\subset\mathbb{R}^{n+1}$ be a rectangle
with $(x,t)\in\mathbb{R}^{n+1}$ and $L,L_0\in(0,\infty)$. Let $k_0=0$,
$\mathcal{D}_0(R)=\{R\}$, and
\begin{align*}
\mathcal{D}_0^\mathrm{ext}(R)=\{Q(x,L)\times[t+kL_0,t+(k+1)L_0):k\in\mathbb{Z}\}.
\end{align*}
For any given $j\in\mathbb{N}$, the \emph{time-strip-extended parabolic dyadic
lattice $\mathcal{D}_j(R)$} is defined as follows. Divide each spatial edge of
$Q(x,L)$ into $2^j$ equally long half-open intervals. Then we obtain $2^{jn}$
pairwise disjoint subcubes $\{Q_{j,i}\}_{i\in\mathbb{N}\cap[1,2^{jn}]}$ of
$Q(x,L)$. Moreover, let
\begin{align*}
k_j=\begin{cases}
\left\lfloor2^p\right\rfloor,&\mathrm{if}\  \frac{L_{j-1}}{\lfloor2^p\rfloor}
<\frac{L_0}{2^{pj}},\\
\left\lceil2^p\right\rceil, &\mathrm{if}\ \frac{L_{j-1}}{\lfloor2^p\rfloor}
\geq\frac{L_0}{2^{pj}},
\end{cases}
\end{align*}
and $L_j=\frac{L_{j-1}}{k_j}$. Let
\begin{align*}
\mathcal{D}_j(R)=\bigl\{Q_{j,i}\times[t+kL_j,t+(k+1)L_j):
i\in\mathbb{N}\cap[1,2^{jn}],\,
k\in\mathbb{Z}_+\cap[0,k_1\cdots k_j-1]\bigr\}
\end{align*}
and
\begin{align*}
\mathcal{D}_j^\mathrm{ext}(R)=\bigl\{Q_{j,i}\times[t+kL_j,t+(k+1)L_j):
i\in\mathbb{N}\cap[1,2^{jn}],\,k\in\mathbb{Z}\bigr\}.
\end{align*}
Finally, let 
\[
\mathcal{D}(R)=\bigcup_{j\in\mathbb{Z}_+}\mathcal{D}_j(R)
\quad\text{and}\quad
\mathcal{D}^\mathrm{ext}(R)=\bigcup_{j\in\mathbb{Z}_+}
\mathcal{D}_j^\mathrm{ext}(R)
\] 
(see Figure \ref{fig:20261102.2203}).
Parabolic dyadic lattice exhibits properties similar to those of Euclidean dyadic
cube grids. Specifically, the following fundamental properties hold.
\begin{Dlist}
\item\label{D0} For any $j\in\mathbb{Z}_+$, $R=\bigcup_{P\in\mathcal{D}_j(R)}P$
and $Q(x,L)\times\mathbb{R}=\bigcup_{P\in\mathcal{D}_j^\mathrm{ext}(R)}P$.

\item\label{D1} For any $j\in\mathbb{N}$ and $P\in\mathcal{D}_j^\mathrm{ext}(R)$,
there exists a unique $\pi P\in\mathcal{D}_{j-1}^\mathrm{ext}(R)$ such that
$P\subset\pi P$. $\pi P$ is called the \emph{parabolic dyadic parent} of $P$,
while $P$ is called the \emph{parabolic dyadic child} of $\pi P$.

\item\label{D2} For any $P\in\mathcal{D}^\mathrm{ext}(R)$, the number of the
parabolic dyadic children of $P$ is either $2^n\lfloor2^p\rfloor$ or
$2^n\lceil2^p\rceil$.

\item\label{D3} For any $P_1,P_2\in\mathcal{D}^\mathrm{ext}(R)$,
$P_1\cap P_2\in\{P_1,\,P_2,\,\emptyset\}$.

\item\label{D4} For any $j\in\mathbb{Z}_+$ and $P\in\mathcal{D}_j^\mathrm{ext}(R)$,
$l_x(P)=\frac{L}{2^j}$ and
$l_t(P)\in\Bigl[\frac12\frac{L_0}{2^{jp}},\frac{L_0}{2^{jp}}\Bigr]$.

\item\label{D5} For any $(y,s)\in Q(x,L)\times\mathbb{R}$ and any
$j\in\mathbb{Z}_+$, there exists a unique $P_j\in\mathcal{D}_j^\mathrm{ext}(R)$
such that $(y,s)\in P_j$. Moreover, for any measurable subset
$E\subset\mathbb{R}^{n+1}$ and almost every $(y,s)\in Q(x,L)\times\mathbb{R}$,
\[
\lim_{j\to\infty}\frac{|E\cap P_j|}{|P_j|}=\boldsymbol{1}_E(y,s).
\]
\end{Dlist}

Then we are ready to prove Lemma \ref{lem:20261112.1107}.

\begin{proof}[Proof of Lemma \ref{lem:20261112.1107}]
Let $R=R(x,t,L)\in\mathcal{R}$ with $(x,t)\in\mathbb{R}^{n+1}$ and $L\in(0,\infty)$.
We first assume that $\mathfrak{M}_{\gamma,\theta,\Theta}(f)=1$. Let
\[
\tau=\frac{\sigma+\Theta}{2},\quad
J=\max\left\{1,\,\left\lceil\frac{5(1-\alpha)}{\alpha}\right\rceil\right\},\quad
M=1+\left\lceil\frac{4(1-\tau)}{\tau-\sigma}\right\rceil\quad
\quad\text{and}\quad
\delta=\frac{1-\alpha}{J}.
\] 
Then $J,M\in\mathbb{N}$,
$0<\theta<\sigma<\tau<\Theta<1$, and
$\delta\in(0,\frac{\alpha}{5}]$. For any $\nu\in\mathbb{Z}_+\cap[0,J]$, let
\begin{align*}
S_\nu=Q(x,L)\times\left[t-L^p+\nu\delta L^p,t-L^p+(\nu+1)\delta L^p\right).
\end{align*}
Then 
\[
R^-(\alpha)=\bigcup_{\nu=0}^{J-1}S_\nu
\quad\text{and}\quad
R^-(\alpha-\delta)=\bigcup_{\nu=0}^JS_\nu. 
\]
We first show that there exists a
constant $B_1=B_1(n,p,\gamma,\alpha,\theta,\sigma,\Theta)\in[1,\infty)$ such that,
for any $j\in\mathbb{Z}_+$ and $P\in\mathcal{D}_j^\mathrm{ext}(S_0)$ with
$P\subset R^-(\alpha-\delta)$,
\begin{align}\label{20261026.2233}
M_\tau(f,P)\leq M_\sigma\left(f,R^+(\alpha)\right)+(j+1)B_1.
\end{align}
Moreover, if $j\geq1$, then, for any $m\in\mathbb{N}\cap[2,M+1]$,
\begin{align}\label{20261026.2234}
M_\tau(f,P)\leq M_\sigma(f,\pi P+(\mathbf{0},ml_t(\pi P)))+B_1.
\end{align}
Indeed, fix $j\in\mathbb{Z}_+$ and $P\in\mathcal{D}_j^\mathrm{ext}(S_0)$ with
$P\subset R^-(\alpha-\delta)$. Let $U_0=P_0=P$.  If $j\geq1$, then, for any
$i\in\mathbb{N}\cap[1,j]$, let $P_i=\pi^i P$ (the $i$-th dyadic  ancestor of $P$)
and 
\[
U_i=P_i+\Bigl(\mathbf{0},2\sum_{k=1}^il_t(P_k)\Bigr).
\] 
By \ref{D4}, we
obtain, for any given $i\in\mathbb{N}\cap[1,j]$, $l_x(U_{i-1})=\frac12l_x(U_i)$,
\begin{align*}
\frac{\delta}{2}l_x(U_{i-1})^p\leq l_t(U_{i-1})\leq\delta l_x(U_{i-1})^p
\quad\text{and}\quad
\frac{\delta}{2}l_x(U_i)^p\leq l_t(U_i)\leq\delta l_x(U_i)^p.
\end{align*}
Moreover, we have $\|x_{U_{i-1}}-x_{U_i}\|_\infty\leq2l_x(U_i)$, where $x_{U_{i-1}}$ and $x_{U_i}$
denote, respectively, the spatial centers of $U_{i-1}$ and $U_i$,
\begin{align*}
\inf\mathrm{pr}_t(U_i)-\sup\mathrm{pr}_t(U_{i-1})
&=\inf\mathrm{pr}_t(P_i)-\sup\mathrm{pr}_t(P_{i-1})+2l_t(P_i)\\
&\geq l_t(P_i)=l_t(U_i)\geq\frac{\delta}{2}l_x(U_i)^p,
\end{align*}
and
\begin{align*}
\sup\mathrm{pr}_t(U_i)-\inf\mathrm{pr}_t(U_{i-1})
&=\sup\mathrm{pr}_t(P_i)-\inf\mathrm{pr}_t(P_{i-1})+2l_t(P_i)\\
&\leq3l_t(P_i)
\leq3\delta l_x(U_i)^p.
\end{align*}
Therefore, for any given $i\in\mathbb{N}\cap[1,j]$, the rectangle pair $(U_{i-1},U_i)$
satisfies the assumptions (i)--(iv) in Lemma \ref{lem:20261026.2257} with
$\Lambda=\max\{\frac{2}{\delta},\,\frac{1}{\alpha},\,M+2\}$ therein. In addition,
note that $l_x(U_j)=l_x(R^+(\alpha))$,
\[
l_t(U_j)=l_t(S_0)=\delta l_x(U_j)^p=\delta l_x(R^+(\alpha))^p,
\]
$x_{U_j}=x_{R^+(\alpha)}$, where $x_{U_j}$ and $x_{R^+(\alpha)}$ denote, respectively,
the spatial centers of $U_j$ and $R^+(\alpha)$,
\begin{align*}
\inf\mathrm{pr}_t\left(R^+(\alpha)\right)-\sup\mathrm{pr}_t(U_j)
&\geq\inf\mathrm{pr}_t\left(R^+(\alpha)\right)
-\sup\mathrm{pr}_t\left(R^-(\alpha-\delta)\right)
-2\sum_{k=1}^jl_t(P_k)\\
&\geq(2\alpha-\delta)l_x\left(R^+(\alpha)\right)^p-2\delta\sum_{k=0}^{j-1}
\frac{l_x(R^+(\alpha))^p}{2^{pk}}\\
&\geq(2\alpha-5\delta)l_x\left(R^+(\alpha)\right)^p
\geq\alpha l_x\left(R^+(\alpha)\right)^p,
\end{align*}
and
\begin{align*}
\sup\mathrm{pr}_t\left(R^+(\alpha)\right)-\inf\mathrm{pr}_t(U_j)
&\leq\sup\mathrm{pr}_t\left(R^+(\alpha)\right)
-\inf\mathrm{pr}_t\left(R^-(\alpha)\right)-2\sum_{k=1}^jl_t(P_k)\\
&\leq2l_x\left(R^+(\alpha)\right)^p-\delta\sum_{k=0}^{j-1}
\frac{l_x(R^+(\alpha))^p}{2^{pk}}\leq2l_x\left(R^+(\alpha)\right)^p.
\end{align*}
Thus, the rectangle pair $(U_j,R^+(\alpha))$ also satisfies the assumptions
(i)--(iv) in Lemma \ref{lem:20261026.2257} with
$\Lambda=\max\{\frac{2}{\delta},\,\frac{1}{\alpha},\,M+2\}$ therein. These,
together with Lemma \ref{lem:20261026.2257} with
$\Lambda=\max\bigl\{\frac{2}{\delta},\,\frac{1}{\alpha},\,M+2\bigr\}$ therein, the assumption
that $\mathfrak{M}_{\gamma,\theta,\Theta}(f)=1$, and Lemma
\ref{median basic property}(vi), further imply that there exists a constant
$B_1=B_1(n,p,\gamma,\alpha,\theta,\sigma,\Theta)\in[1,\infty)$ such that
\begin{align*}
M_\tau(f,P)&=M_\tau(f,U_0)\leq M_\sigma(f,U_1)+B_1\leq M_\tau(f,U_1)+B_1\\
&\leq\cdots\leq M_\sigma(f,U_j)+jB_1\leq M_\tau(f,U_j)+jB_1
\leq  M_\sigma\left(f,R^+(\alpha)\right)+(j+1)B_1,
\end{align*}
and hence \eqref{20261026.2233} holds. Furthermore, suppose additionally that
$j\geq1$, fix $m\in\mathbb{N}\cap[2,M+1]$, and let
$V_m=\pi P+(\mathbf{0},ml_t(\pi P))$. From \ref{D4}, we deduce that
$l_x(P)=\frac12l_x(V_m)$,  
\[
\frac{\delta}{2}l_x(P)^p \leq l_t(P)\leq\delta l_x(P)^p
\quad\text{and}\quad
\frac{\delta}{2}l_x(V_m)^p
\leq l_t(V_m)
\leq\delta l_x(V_m)^p.
\] 
Moreover, we have $\|x_P-x_{V_m}\|_\infty\leq2l_x(V_m)$,
where $x_P$ and $x_{V_m}$ denote, respectively, the spatial centers
of $P$ and $V_m$,
\begin{align*}
\inf\mathrm{pr}_t(V_m)-\sup\mathrm{pr}_t(P)\geq(m-1)l_t(V_m)\geq l_t(V_m),
\end{align*}
and
\begin{align*}
\sup\mathrm{pr}_t(V_m)-\inf\mathrm{pr}_t(P)\leq(m+1)l_t(V_m)\leq(M+2)l_t(V_m).
\end{align*}
These, together with Lemma \ref{lem:20261026.2257} with
$\Lambda=\max\{\frac{2}{\delta},\,\frac{1}{\alpha},\,M+2\}$,
further imply that \eqref{20261026.2234} holds.

Fix $N=N(n,p,\gamma,\alpha,\theta,\sigma,\Theta)\in\mathbb{N}$ such that
\[
\frac{2^p(M+2)}{2^p-1}\frac{1}{2^{pN}}\leq1.
\] 
For any $k\in\mathbb{Z}_+$, let
\[
\eta_k=\frac{2^p(M+2)}{2^p-1}\frac{1}{2^{p(N+k)}},\quad
\lambda_k=M_\sigma(f,R^+(\alpha))+B_1(N+k+5),
\]
\[
\Omega_k=Q(x,L)\times[t-L^p,t-L^p+(J+\eta_k)\delta L^p),
\]
and
$E_k=\Omega_k\cap\{f>\lambda_k\}$. Then, for any $k\in\mathbb{Z}_+$,
$R^-(\alpha)\subset\Omega_{k+1}\subset\Omega_k\subset R^-(\alpha-\delta)$,
$\lambda_k\leq\lambda_{k+1}$, and $E_{k+1}\subset E_k$. We then claim that,
for any $k\in\mathbb{Z}_+$,
\begin{align}\label{20261102.2248}
|E_{k+1}|\leq\frac{1-\tau}{1-\sigma}\left(1+\frac{2}{M}\right)|E_k|.
\end{align}
Indeed, fix $k\in\mathbb{Z}_+$. Using \eqref{20261026.2233}, we find that, for any
$j\in\mathbb{Z}_+\cap[0,J]$,
\begin{align*}
M_\tau(f,S_j)\leq M_\sigma\left(f,R^+(\alpha)\right)+B_1<\lambda_{k+1}.
\end{align*}
This, together with Lemma \ref{median basic property}(i), further implies that,
for any $j\in\mathbb{Z}_+\cap[0,J]$,
\begin{align}\label{20261104.1734}
|E_{k+1}\cap S_j|
\leq|S_j\cap\{f>M_\tau(f,S_j)\}|\leq(1-\tau)|S_j|.
\end{align}
Let $\widetilde{\mathcal{P}}_k$ be the collection of all
$P\in\mathcal{D}^\mathrm{ext}(S_0)$ satisfying
$P\subset R^-(\alpha-\delta)$ and $|E_{k+1}\cap P|>(1-\tau)|P|$. Moreover, let
$\mathcal{P}_k$ be the collection of all maximal rectangles in
$\widetilde{\mathcal{P}}_k$, and denote by $\pi\mathcal{P}_k$ the collection of
all maximal rectangles in $\{\pi P:P\in\mathcal{P}_k\}$.
We prove that the following statements hold.
\begin{enumerate}
\item[$\mathrm{(i)}$] The rectangles in $\mathcal{P}_k$ are pairwise disjoint and the
rectangles in $\pi\mathcal{P}_k$ are also pairwise disjoint.

\item[$\mathrm{(ii)}$] For any $P\in\mathcal{P}_k$, $|E_{k+1}
\cap\pi P|\leq(1-\tau)|\pi P|$.

\item[$\mathrm{(iii)}$] $E_{k+1}\subset\bigcup_{P\in\mathcal{P}_k}P
\subset\bigcup_{U\in\pi\mathcal{P}_k}U$.

\item[$\mathrm{(iv)}$] For any $P\in\mathcal{P}_k$, $M_\tau(f,P)>\lambda_{k+1}$.

\item[$\mathrm{(v)}$] For any $P\in\mathcal{P}_k$, there exists
$j\in\mathbb{N}\cap[N+k+6,\infty)$ such that
$P\in\mathcal{D}_j^\mathrm{ext}(S_0)$, and hence
$l_t(\pi P)\leq\frac{\delta L^p}{2^{p(N+k)}}$.

\item[$\mathrm{(vi)}$] For any $P\in\mathcal{P}_k$ and $m\in\mathbb{N}\cap[2,M+1]$,
$\pi P+(\mathbf{0},ml_t(\pi P))\subset\Omega_k$.

\end{enumerate}
To this end, by \ref{D3} and maximality, we obtain (i) and (ii). Using \ref{D5}, we
find that (iii) holds. Let $P\in\mathcal{P}_k$. From \eqref{20261104.1734}, it
follows that $P\in\mathcal{D}_j^\mathrm{ext}(S_0)$ for some $j\in\mathbb{N}$.
By the assumption that 
\[
|P\cap\{f>\lambda_{k+1}\}|\geq|E_{k+1}\cap P|>(1-\tau)|P|
\]
and Lemma \ref{median basic property}(i), we obtain $M_\tau(f,P)>\lambda_{k+1}$,
and hence (iv) holds. On the other hand, applying \eqref{20261026.2233}, we find that
$M_\tau(f,P)\leq M_\sigma(f,R^+(\alpha))+B_1(j+1)$. Thus,
\[
M_\sigma(f,R^+(\alpha))+B_1(N+k+6)=\lambda_{k+1}
<M_\sigma(f,R^+(\alpha))+B_1(j+1),
\] 
and hence $j\geq N+k+6$. This, together with
\ref{D4}, further implies that 
\[
l_t(\pi P)\leq\frac{\delta L^p}{2^{(j-1)p}}
\leq\frac{\delta L^p}{2^{p(N+k)}}.
\] 
Therefore, (v) holds. Let
$m\in\mathbb{N}\cap[2,M+1]$. Since $\pi P\cap E_{k+1}\neq\emptyset$, it follows that
\begin{align*}
\inf\mathrm{pr}_t(\pi P)<\sup\mathrm{pr}_t(\Omega_{k+1})=
t-L^p+(J+\eta_{k+1})\delta L^p
\end{align*}
This, together with (v) and the easy calculation that $\eta_k-\eta_{k+1}
=\frac{M+2}{2^{p(N+k)}}$, further implies that
\begin{align*}
\sup\mathrm{pr}_t(\pi P+(\mathbf{0},ml_t(\pi P)))
&=\inf\mathrm{pr}_t(\pi P)+(m+1)l_t(\pi P)\\
&<t-L^p+(J+\eta_{k+1})\delta L^p+(M+2)\frac{\delta L^p}{2^{p(N+k)}}\\
&=t-L^p+(J+\eta_k)\delta L^p=\sup\mathrm{pr}_t(\Omega_k).
\end{align*}
Combining this, and the facts that $\mathrm{pr}_x(\pi P+(\mathbf{0},ml_t(\pi P)))
\subset Q(x,L)=\mathrm{pr}_x(\Omega_k)$ and
\begin{align*}
\inf\mathrm{pr}_t(\pi P+(\mathbf{0},ml_t(\pi P)))
\geq t-L^p=\inf\mathrm{pr}_t(\Omega_k),
\end{align*}
we conclude that (vi) holds.

Next, applying (i)--(iii), we find that
\begin{equation}\label{20261109.2224}
\begin{split}
|E_{k+1}|&=\Biggl|\bigcup_{U\in\pi\mathcal{P}_k}E_{k+1}\cap U\Biggr|
=\sum_{U\in\pi\mathcal{P}_k}|E_{k+1}\cap U|\\
&\leq(1-\tau)\sum_{U\in\pi\mathcal{P}_k}|U|
=(1-\tau)\Biggl|\bigcup_{U\in\pi\mathcal{P}_k}U\Biggr|.
\end{split}
\end{equation}
To show \eqref{20261102.2248}, it remains to prove that
\begin{align}\label{20261109.2231}
\Biggl|\bigcup_{U\in\pi\mathcal{P}_k}U\Biggr|\leq\left(1+\frac{2}{M}\right)
\Biggl|\bigcup_{U\in\pi\mathcal{P}_k}\bigcup_{m=2}^{M+1}[U+(\mathbf{0},ml_t(U))]\Biggr|
\end{align}
and, for any $U\in\pi\mathcal{P}_k$ and $m\in\mathbb{N}\cap[2,M+1]$,
\begin{align}\label{20261109.2233}
|E_k\cap[U+(\mathbf{0},ml_t(U))]|\geq(1-\sigma)|U+(\mathbf{0},ml_t(U))|.
\end{align}
Indeed, suppose that both \eqref{20261109.2231} and \eqref{20261109.2233} hold.
Let $\mathcal{U}_k$ be the collection of all the maximal rectangles in
\[
\{U+(\mathbf{0},ml_t(U)):U\in\pi\mathcal{P}_k,\,
m\in\mathbb{N}\cap[2,M+1]\}.
\] 
By \ref{D3}, we find that the rectangles in
$\mathcal{U}$ are pairwise disjoint and
\begin{align*}
\bigcup_{U\in\pi\mathcal{P}_k}\bigcup_{m=2}^{M+1}[U+(\mathbf{0},ml_t(U))]
=\bigcup_{U\in\mathcal{U}_k}U.
\end{align*}
These, together with \eqref{20261109.2233}, further imply that
\begin{align*}
|E_k|&\geq\Biggl|\bigcup_{U\in\mathcal{U}_k}E_k\cap U\Biggr|
=\sum_{U\in\mathcal{U}_k}|E_k\cap U|\geq(1-\sigma)\sum_{U\in\mathcal{U}_k}|U|\\
&=(1-\sigma)\Biggl|\bigcup_{U\in\mathcal{U}_k}U\Biggr|
=(1-\sigma)\Biggl|\bigcup_{U\in\pi\mathcal{P}_k}\bigcup_{m=2}^{M+1}
[U+(\mathbf{0},ml_t(U))]\Biggr|.
\end{align*}
Combining this, \eqref{20261109.2224}, and \eqref{20261109.2231}, we conclude that
\begin{align*}
|E_{k+1}|&\leq(1-\tau)\Biggl|\bigcup_{U\in\pi\mathcal{P}_k}U\Biggr|
\leq(1-\tau)\left(1+\frac{2}{M}\right)\Biggl|\bigcup_{U\in\pi\mathcal{P}_k}
\bigcup_{m=2}^{M+1}[U+(\mathbf{0},ml_t(U))]\Biggr|\\
&\leq\frac{1-\tau}{1-\sigma}\left(1+\frac{2}{M}\right)|E_k|,
\end{align*}
and hence complete the proof of \eqref{20261102.2248}.

Next we turn to show \eqref{20261109.2231} and \eqref{20261109.2233}, and we first
prove \eqref{20261109.2233}. To achieve this, let $U\in\pi\mathcal{P}_k$ and
$m\in\mathbb{N}\cap[2,M+1]$. Then there exists $P\in\mathcal{P}_k$ such that $U=\pi
P$. From (v), \eqref{20261026.2234}, and (v), we deduce that
\begin{align*}
M_\sigma(U+(\mathbf{0},ml_t(U)))\geq M_\tau(f,P)-B_1>\lambda_{k+1}-B_1=\lambda_k.
\end{align*}
This, together with Lemma \ref{median basic property}(i), further implies that
\begin{align*}
|\Omega_k\cap[U+(\mathbf{0},ml_t(U))]\cap\{f\leq\lambda_k\}|
&\leq|[U+(\mathbf{0},ml_t(U))]\cap\{f<M_\sigma(f,U+(\mathbf{0},ml_t(U)))\}|\\
&\leq\sigma|U+(\mathbf{0},ml_t(U))|.
\end{align*}
By this and (vi), we obtain
\begin{align*}
|E_k\cap[U+(\mathbf{0},ml_t(U))]|&=|U+(\mathbf{0},ml_t(U))|
-|\Omega_k\cap[U+(\mathbf{0},ml_t(U))]\cap\{f\leq\lambda_k\}|\\
&\geq(1-\sigma)|U|,
\end{align*}
and hence \eqref{20261109.2233} holds. Then we show \eqref{20261109.2231}.
To do this, for any $U\in\pi\mathcal{P}_k$, suppose that
$\mathrm{pr}_t(U)=[t_U,t_U+l_t(U))$ with $t_U\in\mathbb{R}$. Then,
up to a set of measure zero,
\begin{align*}
\mathrm{pr}_t\Biggl(\bigcup_{U\in\pi\mathcal{P}_k}\bigcup_{m=2}^{M+1}
[U+(\mathbf{0},ml_t(U))]\Biggr)=\bigcup_{U\in\pi\mathcal{P}_k}\bigcup_{m=2}^{M+1}
(t_U+2l_t(U),t_U+(M+2)l_t(U))=I.
\end{align*}
Since $I$ is open, we can decompose $I$ into at most countably many pairwise disjoint
open intervals $\{(u_i,v_i)\}_{i\in\mathbb{N}}$. For any $U\in\pi\mathcal{P}_k$ and
$m\in\mathbb{N}\cap[2,M+1]$, there exists a unique $i\in\mathbb{N}$ such that
\begin{align*}
(t_U+2l_t(U),t_U+(M+2)l_t(U))\subset(u_i,v_i),
\end{align*}
which further implies that $t_U+2l_t(U)\geq u_i$, $t_U+(M+2)l_t(U)\leq v_i$, and
$Ml_t(U)\leq v_i-u_i$. Therefore, 
\[
(t_U,t_U+l_t(U))\subset\left(u_i-\frac{2(v_i-u_i)}{M},v_i\right) 
\]
(see Figure \ref{20261115.1819}).
Summing over all $i\in\mathbb{N}$ and using (i), we obtain
\begin{align*}
\Biggl|\mathrm{pr}_t\Biggl(\bigcup_{U\in\pi\mathcal{P}_k}U\Biggr)\Biggr|
&\leq\sum_{U\in\pi\mathcal{P}_k}|l_t(U)|\leq\sum_{i\in\mathbb{N}}
\left(1+\frac{2}{M}\right)(v_i-u_i)\\
&=\left(1+\frac{2}{M}\right)\Biggl|\mathrm{pr}_t\Biggl(\bigcup_{U\in\pi\mathcal{P}_k}
\bigcup_{m=2}^{M+1}[U+(\mathbf{0},ml_t(U))]\Biggr)\Biggr|,
\end{align*}
and hence \eqref{20261109.2231} holds.

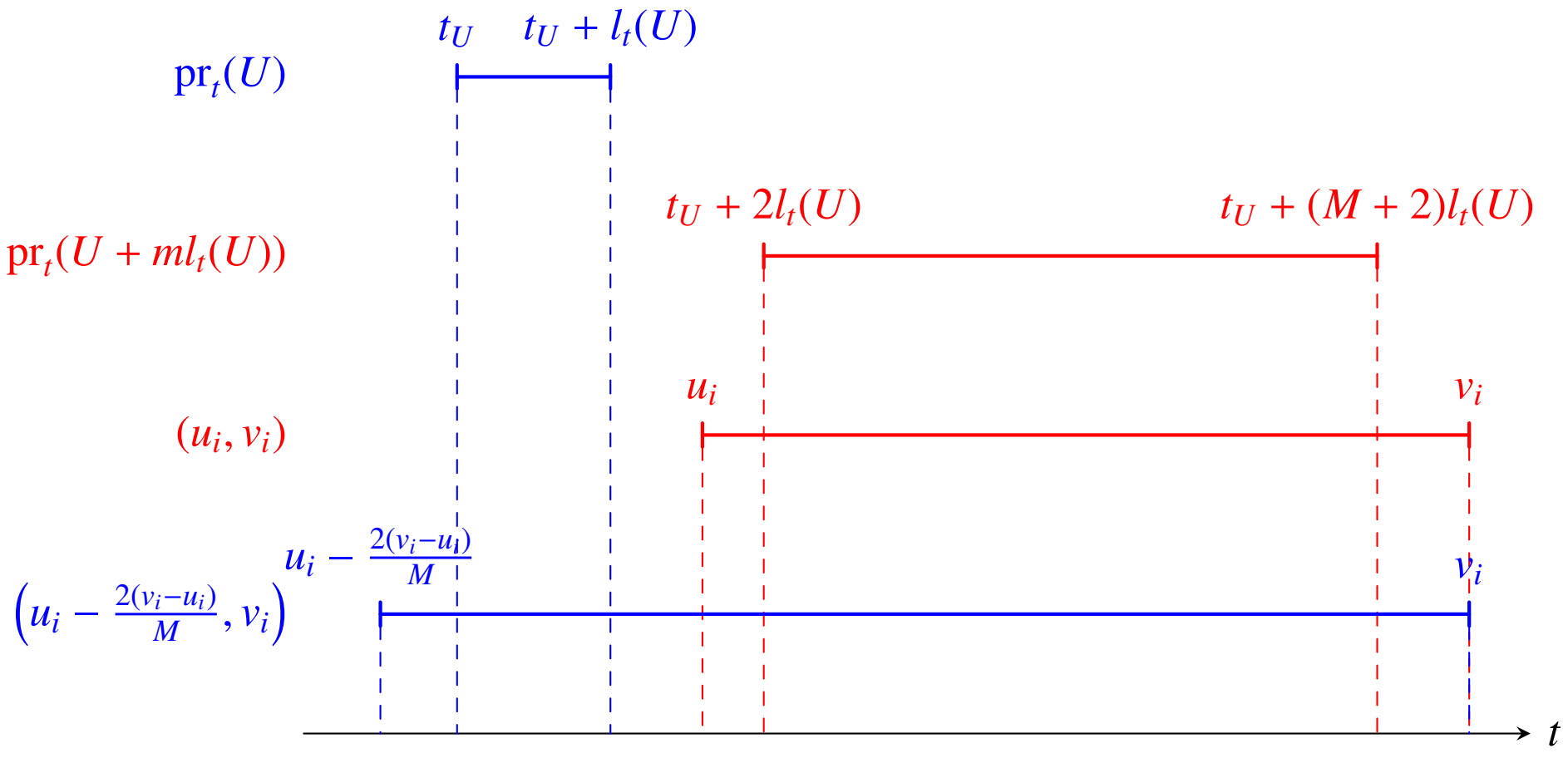
\begin{figure}[H]
\centering
\begin{tikzpicture}[x=1.22cm,y=0.95cm,>=stealth,font=\small,
line cap=round,line join=round]
\draw[->] (0,-1)--(8,-1) node[right] {$t$};

\node[anchor=east,blue] at (0,4.5) {$\mathrm{pr}_t(U)$};
\draw[blue,thick] (1,4.5)--(2,4.5);
\draw[blue,thick] (1,4.4)--(1,4.6) node[above,blue] {$t_U$};
\draw[blue,thick] (2,4.4)--(2,4.6) node[above,blue] {$t_U+l_t(U)$};
\draw[blue,dashed] (1,4.4)--(1,-1) (2,4.4)--(2,-1);

\node[anchor=east,red] at (0,3) {$\mathrm{pr}_t(U+ml_t(U))$};
\draw[red,thick] (3,3)--(7,3);
\draw[red,thick] (3,2.9)--(3,3.1) node[above,red] {$t_U+2l_t(U)$};
\draw[red,thick] (7,2.9)--(7,3.1) node[above,red] {$t_U+(M+2)l_t(U)$};
\draw[red,dashed] (3,2.9)--(3,-1) (7,2.9)--(7,-1);

\node[anchor=east,red] at (0,1.5) {$(u_i,v_i)$};
\draw[red,thick] (2.6,1.5)--(7.6,1.5);
\draw[red,thick] (2.6,1.4)--(2.6,1.6) node[above,red] {$u_i$};
\draw[red,thick] (7.6,1.4)--(7.6,1.6) node[above,red] {$v_i$};
\draw[red,dashed] (2.6,1.4)--(2.6,-1) (7.6,1.4)--(7.6,-1);

\node[anchor=east,blue] at (0,0) {$\left(u_i-\frac{2(v_i-u_i)}{M},v_i\right)$};
\draw[blue,thick] (0.5,0)--(7.6,0);
\draw[blue,thick] (0.5,-0.1)--(0.5,0.1) node[above,blue] {$u_i-\frac{2(v_i-u_i)}{M}$};
\draw[blue,thick] (7.6,-0.1)--(7.6,0.1) node[above,blue] {$v_i$};
\draw[blue,dashed] (0.5,-0.1)--(0.5,-1) (7.6,-0.1)--(7.6,-1);
\end{tikzpicture}
\caption{Schematic diagram of the relationship between $\mathrm{pr}_t(U)$
and $(u_i,v_i)$}
\label{20261115.1819}
\end{figure}

Finally, we use \eqref{20261102.2248} to show \eqref{20261021.2220}. To this end,
note that $|E_0|\leq|\Omega_0|\leq2|R^-(\alpha)|$. This, together with
\eqref{20261102.2248}, further implies that, for any $k\in\mathbb{Z}_+$,
\begin{align*}
&\left|R^-(\alpha)\cap\left\{f-M_\sigma\left(f,R^+(\alpha)\right)>B_1(N+k+5)\right\}
\right|\leq|E_k|\\
&\quad\leq2\left[\frac{1-\tau}{1-\sigma}\left(1+\frac{2}{M}\right)\right]^k
\left|R^-(\alpha)\right|,
\end{align*}
and hence \eqref{20261021.2220} holds with
\[
B=\frac{2(1-\sigma)^{N+6}}{[(1-\tau)(1+\frac{2}{M})]^{N+6}}
\quad\text{and}\quad
\varepsilon=\frac{|\ln(\frac{1-\tau}{1-\sigma}(1+\frac{2}{M}))|}{B_1}
\]
under the assumption that $\mathfrak{M}_{\gamma,\theta,\Theta}(f)=1$. For the general
case $\mathfrak{M}_{\gamma,\theta,\Theta}(f)\in(0,\infty)$, by replacing $f$ with
$f/\mathfrak{M}_{\gamma,\theta,\Theta}(f)$ and Lemma
\ref{median basic property}(iv), we find that \eqref{20261021.2220} holds.
By a standard limit argument, we obtain \eqref{20261021.2220} when
$\mathfrak{M}_{\gamma,\theta,\Theta}(f)=0$. In conclusion, \eqref{20261021.2220}
holds. This completes the proof of Lemma \ref{lem:20261112.1107}.
\end{proof}

Next, applying Theorem \ref{median Aq+} and Lemma \ref{lem:20261112.1107},
we are ready to prove Theorem \ref{median BMO+}(i).

\begin{proof}[Proof of Theorem \ref{median BMO+}(i)]
We first prove the necessity of (i). Let $f\in\mathrm{BMO}^+(\gamma)$. Using
Lemma \ref{median basic property}(i), we find that, for any $R\in\mathcal{R}$
and $c\in\mathbb{R}$,
\begin{align}\label{20261118.2316}
\fint_{R^-(\gamma)}(f-c)_+&\geq\frac{1}{|R^-(\gamma)|}
\int_{R^-(\gamma)\cap\{f\geq M_\Theta(f,R^-(\gamma))\}}(f-c)_+\notag\\
&\geq\frac{|R^-(\gamma)\cap\{f\geq M_\Theta(f,R^-(\gamma))\}|}{|R^-(\gamma)|}
\left[M_\Theta\left(f,R^-(\gamma)\right)-c\right]_+\notag\\
&\geq(1-\Theta)\left[M_\Theta\bigl(f,R^-(\gamma)\bigr)-c\right]_+
\end{align}
and
\begin{align*}
\fint_{R^+(\gamma)}(f-c)_-&\geq\frac{1}{|R^+(\gamma)|}
\int_{R^+(\gamma)\cap\{f\leq M_\theta(f,R^+(\gamma))\}}(f-c)_-\\
&\geq\frac{|R^+(\gamma)\cap\{f\leq M_\theta(f,R^+(\gamma))\}|}{|R^+(\gamma)|}
\left[M_\theta\left(f,R^+(\gamma)\right)-c\right]_-\\
&\geq\theta\left[M_\theta\left(f,R^+(\gamma)\right)-c\right]_-,
\end{align*}
which further implies that
\begin{align*}
&\left[M_\Theta\left(f,R^-(\gamma)\right)
-M_\theta\left(f,R^+(\gamma)\right)\right]_+
\leq\left[M_\Theta\left(f,R^-(\gamma)\right)-c\right]_+
+\left[M_\theta\left(f,R^+(\gamma)\right)-c\right]_-\notag\\
&\quad\leq\max\left\{\frac{1}{1-\Theta},\,\frac{1}{\theta}\right\}
\left[\fint_{R^-(\gamma)}(f-c)_++\fint_{R^+(\gamma)}(f-c)_-\right].
\end{align*}
Taking the infimum over all $c\in\mathbb{R}$, applying the fact that
\begin{align}\label{20261118.2157}
\|f\|_{\mathrm{BMO}^+(\gamma)}\sim\||f\||_{\mathrm{BMO}^+(\gamma)}=
\sup_{R\in\mathcal{R}}\inf_{c\in\mathbb{R}}
\left[\fint_{R^-(\gamma)}(f-c)_++\fint_{R^+(\gamma)}(f-c)_-\right]
\end{align}
(see \cite[Theorem 1.2(i)]{kyy(arXiv:2608.13307)}),
and then taking the supremum over all $R\in\mathcal{R}$, we conclude that
\begin{align*}
\mathfrak{M}_{\gamma,\theta,\Theta}(f)=
\sup_{R\in\mathcal{R}}\left[M_\Theta\left(f,R^-(\gamma)\right)
-M_\theta\left(f,R^+(\gamma)\right)\right]\lesssim\|f\|_{\mathrm{BMO}^+(\gamma)},
\end{align*}
and hence complete the proof of the necessity of (i).

Next we show the sufficiency of (i). We first assume that
$\mathfrak{M}_{\gamma,\theta,\Theta}(f)\in(0,\infty)$. Let $B$ and $\varepsilon$ be
the same as in Lemma \ref{lem:20261112.1107}, and let
\[
\alpha=\frac{1+\gamma}{2},
\quad\sigma=\frac{\theta+\Theta}{2}
\quad\text{and}\quad 
\delta=\frac{\varepsilon}{2\mathfrak{M}_{\gamma,\theta,\Theta}(f)}.
\]
From \eqref{20261021.2220} and Cavalieri's principle, we deduce that,
for any $R\in\mathcal{R}$,
\begin{align*}
\fint_{R^-(\alpha)}e^{\delta[f-M_\sigma(f,R^+(\alpha))]}
&=1+\frac{1}{|R^-(\alpha)|}\int_0^\infty\delta e^{\delta\lambda}
|R^-(\alpha)\cap\left\{f-M_\sigma\left(f,R^+(\alpha)\right)
>\lambda\right\}|\,d\lambda\\
&\leq1+B\delta\int_0^\infty e^{-\delta\lambda}\,d\lambda\leq1+B,
\end{align*}
which, together with Lemma \ref{median basic property}(v), further implies that
\begin{align}\label{20261118.2354}
\fint_{R^-(\alpha)}e^{\delta f}=e^{\delta M_\sigma(f,R^+(\alpha))}
\fint_{R^-(\alpha)}e^{\delta[f-M_\sigma(f,R^+(\alpha))]}
\leq(1+B)M_\sigma\bigl(e^{\delta f},R^+(\alpha)\bigr).
\end{align}
Combining this, Theorem \ref{median Aq+}, and the fact that $A_\infty^+(\gamma)$ is
independent of the choice of the time lag (which can be deduced from \cite[Theorem
3.1]{km(am-2024)} and \cite[Theorem 1.2(ii)]{kyy(arXiv:2608.13307)}), we conclude that
$e^{\delta f}\in A_\infty^+(\gamma)$ and $[e^{\delta f}]_{A_\infty^+(\gamma)}$
is independent of $f$ and $\mathfrak{M}_{\gamma,\theta,\Theta}(f)$. We then claim
that $f\in L_\mathrm{loc}^1$. Indeed, since $e^{\delta f}\in
A_\infty^+(\gamma)$, it follows that $e^{\delta f}\in L_\mathrm{loc}^1$.
This, together with the fact that $(\ln e^{\delta f})_+\leq e^{\delta f}$,
further implies that $f_+=\frac{1}{\delta}(\ln e^{\delta f})_+
\in L_\mathrm{loc}^1$. Moreover, for any $R\in\mathcal{R}$,
\begin{align*}
\fint_{R^-(\gamma)}e^{\delta f}
\exp\left\{\fint_{R^+(\gamma)}\ln\frac{1}{e^{\delta f}}\right\}
=\fint_{R^-(\gamma)}e^{\delta f}\exp\left\{\fint_{R^+(\gamma)}
\bigl(\ln e^{\delta f}\bigr)_--\bigl(\ln e^{\delta f}\bigr)_+\right\}
\leq\left[e^{\delta f}\right]_{A_\infty^+(\gamma)},
\end{align*}
and hence
\begin{align*}
\fint_{R^+(\gamma)}f_-=\fint_{R^+(\gamma)}\frac{1}{\delta}
\left(\ln e^{\delta f}\right)_-\leq\frac{1}{\delta}
\left\{\ln\left[e^{\delta f}\right]_{A_\infty^+(\gamma)}+\delta\fint_{R^+(\gamma)}f_+
-\ln\left[\fint_{R^-(\gamma)}e^{\delta f}\right]\right\}<\infty.
\end{align*}
Thus, $f_-\in L_\mathrm{loc}^1$, and hence $f=f_+-f_-\in L_\mathrm{loc}^1$ and
the above claim holds. By Jensen's inequality, we obtain, for any $R\in\mathcal{R}$,
\begin{align*}
\exp\left(\delta\fint_{R^-(\gamma)}[f-f_{R^+(\gamma)}]_+\right)
&=\exp\left\{\fint_{R^-(\gamma)}\left[\ln e^{\delta f}
-\left(\ln e^{\delta f}\right)_{R^+(\gamma)}\right]_+\right\}\\
&\leq\fint_{R^-(\gamma)}\exp\left(\left[\ln e^{\delta f}-(\ln e^{\delta f})_{R^+(\gamma)}\right]_+\right)\\
&\leq1+\fint_{R^-(\gamma)}\exp\left(\ln e^{\delta f}-(\ln e^{\delta f})_{R^+(\gamma)}\right)\\
&\leq1+\left[e^{\delta f}\right]_{A_\infty^+(\gamma)},
&\end{align*}
which further implies that $f\in\mathrm{BMO}^+(\gamma)$ and
\[
\|f\|_{\mathrm{BMO}^+(\gamma)}\leq
\frac{2\ln(1+[e^{\delta f}]_{A_\infty^+(\gamma)})}{\varepsilon}
\mathfrak{M}_{\gamma,\theta,\Theta}(f).
\] 
Finally, using a
standard limit argument, we obtain, if $\mathfrak{M}_{\gamma,\theta,\Theta}(f)=0$,
then $f\in\mathrm{BMO}^+(\gamma)$ and $\|f\|_{\mathrm{BMO}^+(\gamma)}=0$. This
completes the proof of the sufficiency of (i), and hence the proof of (i).
\end{proof}

Then we turn to prove Theorem \ref{median BMO+}(ii). To this end, we first
show that $\mathrm{BLO}^+(\gamma)$ defined in this article coincides with the
parabolic BLO space with time lag introduced in \cite[Definition 
5.2]{kyy(2602.09741)} by the last three authors. Moreover, their norms are 
equivalent. Let $\gamma\in[0,1)$. Recall that the \emph{parabolic $\mathrm{BLO}$ 
space $\mathrm{PBLO}^-(\gamma)$ with time lag $\gamma$} is defined to be the set of 
all $f\in L_\mathrm{loc}^1$ such that
\begin{align*}
\|f\|_{\mathrm{PBLO}^-(\gamma)}=\sup_{R\in\mathcal{R}}
\fint_{R^-(\gamma)}\bigl[f-\mathop\mathrm{ess\,inf}_{R^+(\gamma)}f\bigr]_+
+\fint_{R^{++}(\gamma)}\bigl[f-\mathop\mathrm{ess\,inf}_{R^+(\gamma)}f\bigr]_-
<\infty.
\end{align*}
Here, and thereafter, for any $R\in\mathcal{R}$, $R^{++}(\gamma)$ is defined by
setting $R^{++}(\gamma)=R^+(\gamma)+(\mathbf{0},(1+\gamma)L^p)$.

\begin{lemma}\label{lem:20261110.2043}
Let $\gamma\in(0,1)$. Then $f\in\mathrm{BLO}^+(\gamma)$ if and only if
$f\in\mathrm{PBLO}^-(\gamma)$. Furthermore, $\|f\|_{\mathrm{BLO}^+(\gamma)}\sim
\|f\|_{\mathrm{PBLO}^-(\gamma)}$, where the positive equivalence constants are
independent of $f$.
\end{lemma}

\begin{proof}
Since, for any $f\in\mathrm{PBLO}^-(\gamma)$, $\|f\|_{\mathrm{BLO}^+(\gamma)}\leq
\|f\|_{\mathrm{PBLO}^-(\gamma)}$, it follows that the sufficiency holds. We only need
to show the necessity. Let $f\in\mathrm{BLO}^+(\gamma)$ and $R\in\mathcal{R}$.
Note that $\mathrm{ess\,inf}_{R^+(\gamma)}f\leq f_{R^+(\gamma)}$, which further
implies that $f\in\mathrm{BMO}^+(\gamma)$ and $\|f\|_{\mathrm{BMO}^+(\gamma)}\leq
\|f\|_{\mathrm{BLO}^+(\gamma)}$. Moreover, observe that, for any $c\in\mathbb{R}$,
\begin{align*}
\fint_{R^{++}(\gamma)}\bigl[f-\mathop\mathrm{ess\,inf}_{R^+(\gamma)}f\bigr]_-
&\leq\fint_{R^{++}(\gamma)}\bigl[\mathop\mathrm{ess\,inf}_{R^+(\gamma)}f-c\bigr]_+
+\fint_{R^{++}(\gamma)}(f-c)_-\\
&\leq\fint_{R^+(\gamma)}(f-c)_++\fint_{R^{++}(\gamma)}(f-c)_-.
\end{align*}
Combining this, \eqref{20261118.2157}, the proven conclusion that
$\|f\|_{\mathrm{BMO}^+(\gamma)}\leq\|f\|_{\mathrm{BLO}^+(\gamma)}$, and the fact that
\[
\fint_{R^-(\gamma)}\bigl[f-\mathrm{ess\,inf}_{R^+(\gamma)}f\bigr]_+\leq
\|f\|_{\mathrm{BLO}^+(\gamma)},
\] 
and then taking the supremum over all
$R\in\mathcal{R}$, we conclude that $f\in\mathrm{PBLO}^-(\gamma)$ and
$\|f\|_{\mathrm{PBLO}^-(\gamma)}\lesssim\|f\|_{\mathrm{BLO}^+(\gamma)}$, where the
implicit positive constant is independent of $f$.
This completes the proof of Lemma \ref{lem:20261110.2043}.
\end{proof}

Using Theorem \ref{median Aq+} and Lemma \ref{lem:20261110.2043}, we present the
proof of Theorem \ref{median BMO+}(ii) as follows.

\begin{proof}[Proof of Theorem \ref{median BMO+}(ii)]
We first prove the necessity of (ii). Let $f\in\mathrm{BLO}^+(\gamma)$ and
$R\in\mathcal{R}$. Note that \eqref{20261118.2316} indeed holds for any integrable
function on $\mathbb{R}^{n+1}$. Thus, by \eqref{20261118.2316} with $c$ therein
replaced by $\mathrm{ess\,inf}_{R^+(\gamma)}f$, we find that
\begin{align*}
\fint_{R^-(\gamma)}\bigl[f-\mathop\mathrm{ess\,inf}_{R^+(\gamma)}f\bigr]_+
\geq(1-\Theta)\bigl[M_\Theta\bigl(f,R^-(\gamma)\bigr)
-\mathop\mathrm{ess\,inf}_{R^+(\gamma)}f\bigr]_+.
\end{align*}
Taking the supremum over all $R\in\mathcal{R}$, we obtain
\begin{align*}
\mathscr{M}_{\gamma,\Theta}(f)=
\sup_{R\in\mathcal{R}}\bigl[M_\Theta\bigl(f,R^-(\gamma)\bigr)
-\mathop\mathrm{ess\,inf}_{R^+(\gamma)}f\bigr]\leq
\frac{1}{1-\Theta}\|f\|_{\mathrm{BLO}^+(\gamma)}.
\end{align*}

We then show the sufficiency of (ii). Suppose that \eqref{20261015.2004} holds.
Note that, for any $R\in\mathcal{R}$, 
\[
M_\frac{\Theta}{2}\bigl(f,R^+(\gamma)\bigr)
\geq\mathrm{ess\,inf}_{R^+(\gamma)}f.
\] 
Therefore,
$\mathfrak{M}_{\gamma,\frac{\Theta}{2},\Theta}(f)\leq
\mathscr{M}_{\gamma,\Theta}(f)<\infty$. From this and Theorem
\ref{median BMO+}(i), we deduce that $f\in\mathrm{BMO}^+(\gamma)$ and
\[
\|f\|_{\mathrm{BMO}^+(\gamma)}\sim\mathfrak{M}_{\gamma,\frac{\Theta}{2},\Theta}(f)
\leq\mathscr{M}_{\gamma,\Theta}(f).
\] 
By this and the characterization of the
null space of $\mathrm{BMO}^+(\gamma)$ (see \cite[Corollary
3.7]{kyy(arXiv:2608.13307)}), we find that, if
$\mathfrak{M}_{\gamma,\frac{\Theta}{2},\Theta}(f)=0$, then $f$ equals
to an non-decreasing function which only depends on the time variable almost
everywhere, and hence $f\in\mathrm{BLO}^+(\gamma)$ with
$\|f\|_{\mathrm{BLO}^+(\gamma)}=0\leq\mathscr{M}_{\gamma,\Theta}(f)$.
Otherwise, $\mathfrak{M}_{\gamma,\frac{\Theta}{2},\Theta}(f)\in(0,\infty)$.
In this case, from the proof of Theorem \ref{median BMO+}(i), especially
\ref{20261118.2354} and the argument following it, we infer that there exist
positive constants $\varepsilon$ and $K_1$, both independent of $f$ and
$\mathfrak{M}_{\gamma,\frac{\Theta}{2},\Theta}(f)$, such that 
\[
\exp\Biggl(\frac{\varepsilon f}{2\mathfrak{M}_{\gamma,\frac{\Theta}{2},\Theta}(f)}\Biggr)
\in A_\infty^+(\gamma)
\quad\text{and}\quad 
\left[\exp\Biggl(\frac{\varepsilon f}{2\mathfrak{M}_{\gamma,\frac{\Theta}{2},\Theta}(f)}\Biggr)\right]_{A_\infty^+(\gamma)}\leq K_1.
\]
This, together with Jensen's inequality and the proven conclusion that
$\mathfrak{M}_{\gamma,\frac{\Theta}{2},\Theta}(f)\leq\mathscr{M}_{\gamma,\Theta}(f)$,
further implies that 
\[
\exp\Biggl(\frac{\varepsilon f}{2\mathscr{M}_{\gamma,\Theta}(f)}\Biggr)
\in A_\infty^+(\gamma)
\] 
and
\begin{align*}
\left[\exp\Biggl(\frac{\varepsilon f}{2\mathscr{M}_{\gamma,\Theta}(f)}\Biggr)\right]
_{A_\infty^+(\gamma)}
\leq\left[\exp\Biggl(\frac{\varepsilon f}{2\mathfrak{M}_{\gamma,\frac{\Theta}{2},\Theta}(f)}\Biggr)\right]_{A_\infty^+(\gamma)}
^{\mathfrak{M}_{\gamma,\frac{\Theta}{2},\Theta}(f)/\mathscr{M}_{\gamma,\Theta}(f)}
\leq\max\{1,\,K_1\}.
\end{align*}
By this and Theorem \ref{median Aq+} and Lemma \ref{median basic property}(v), we 
find that there exists a positive constant $K_2$, independent of $f,
\mathfrak{M}_{\gamma,\frac{\Theta}{2},\Theta}(f)$, and 
$\mathscr{M}_{\gamma,\Theta}(f)$, such that, for any $R\in\mathcal{R}$,
\begin{align*}
\fint_{R^-(\gamma)}\exp\left(\frac{\varepsilon f}{2\mathscr{M}_{\gamma,\Theta}(f)}\right)
&\leq K_2M_\Theta\left(\exp\left(\frac{\varepsilon f}{2\mathscr{M}_{\gamma,\Theta}(f)}\right),
R^+(\gamma)\right)\\
&=K_2\exp\left\{\frac{\varepsilon }{2\mathscr{M}_{\gamma,\Theta}(f)}
M_\Theta\bigl(f,R^+(\gamma)\bigr)\right\}\\
&\leq K_2 e^\frac{\varepsilon}{2}\mathop\mathrm{ess\,inf}_{R^{++}(\gamma)}
\exp\left(\frac{\varepsilon f}{2\mathscr{M}_{\gamma,\Theta}(f)}\right).
\end{align*}
Combining this and the fact that $A_1^+(\gamma)$ is independent of the distance
between the two rectangles (see \cite[Theorem 3.1]{km(am-2024)}), we conclude that
\[
\exp\left(\frac{\varepsilon f}{2\mathscr{M}_{\gamma,\Theta}(f)}\right)\in A_1^+(\gamma)
\quad\text{and}\quad 
\left[\exp\left(\frac{\varepsilon f}{2\mathscr{M}_{\gamma,\Theta}(f)}\right)\right]_{A_1^+(\gamma)}
\]
is independent of $f$ and $\mathscr{M}_{\gamma,\Theta}(f)$. From this and Jensen's
inequality, we deduce that
\begin{align*}
&\exp\left(
\frac{\varepsilon}{2\mathscr{M}_{\gamma,\Theta}(f)}
\fint_{R^-(\gamma)}
[f-\mathrm{ess\,inf}_{R^+(\gamma)}f]_+
\right)\\
&\quad\leq\fint_{R^-(\gamma)}
\exp\left(\frac{\varepsilon}{2\mathscr{M}_{\gamma,\Theta}(f)}
[f-\mathrm{ess\,inf}_{R^+(\gamma)}f]_+\right)\\
&\quad\leq1+\fint_{R^-(\gamma)}\exp\left(\frac{\varepsilon f}{2\mathscr{M}_{\gamma,\Theta}(f)}\right)
\left[\mathop\mathrm{ess\,inf}_{R^+(\gamma)}e^{\frac{\varepsilon f}
{2\mathscr{M}_{\gamma,\Theta}(f)}}\right]^{-1}\\
&\quad\leq1+\left[\exp\left(\frac{\varepsilon f}{2\mathscr{M}_{\gamma,\Theta}(f)}\right)\right]
_{A_1^+(\gamma)}.
\end{align*}
Therefore, $f\in\mathrm{BLO}^+(\gamma)$ and 
\[
\|f\|_{\mathrm{BLO}^+(\gamma)}\leq
\frac{2\ln\left(1+\left[
\exp\left(\frac{\varepsilon f}{2\mathscr{M}_{\gamma,\Theta}(f)}\right)\right]
_{A_1^+(\gamma)}\right)}{\varepsilon}\mathscr{M}_{\gamma,\Theta}(f).
\]
This completes the proof of the sufficiency of (ii), and hence the proof of 
Theorem \ref{median BMO+}(ii).
\end{proof}

\section{Parabolic Median Porosity and Proof of Theorem \ref{Aq+ and median porous}}
\label{section3}

In this section, we first introduce the concept of parabolic median porosity. Then we
apply Theorem \ref{median BMO+}(i) to provide the proof of Theorem
\ref{Aq+ and median porous}. We also use Theorem \ref{median BMO+}(ii) to give an
alternative proof of Theorem \ref{A1+ and weakly porous}. After that, we establish the 
time-lag-independent property of one-sided parabolic porosity and discuss the
relationship between one-sided parabolic parabolic porosity and there two-sided 
counterparts. Finally, we construct some illustrative examples. We begin by recalling 
the notion $\mathcal{L}_\theta(E,R)$ originally introduced by Pasquariello and 
Uriarte-Tuero \cite[Definition 1.5]{pu(2507.21020)} in the Euclidean setting, which 
measures the sparsity of the set $E$ in the rectangle $R$.

\begin{definition}\label{L theta(E,R)}
Let $\theta\in(0,1]$, $E\subset\mathbb{R}^{n+1}$, and
$R=Q(x,L)\times[t,t+L_0)\subset\mathbb{R}^{n+1}$ be a rectangle
with $(x,t)\in\mathbb{R}^{n+1}$ and $L,L_0\in(0,\infty)$. Define
$\mathcal{L}_\theta(E,R)$ to be the supremum of all $\ell\in(0,\infty)$ for which
there exist $N\in\mathbb{N}$ and a sequence $\{P_j\}_{j\in\mathbb{N}\cap[1,N]}$ of
rectangles in $\mathcal{D}(R)$ satisfying
\begin{enumerate}
\item[$\mathrm{(i)}$] $\{P_j\}_{j\in\mathbb{N}\cap[1,N]}$ are pairwise disjoint and, 
for any $j\in\mathbb{N}\cap[1,N]$, $P_j\cap E=\emptyset$;

\item[$\mathrm{(ii)}$] for any $j\in\mathbb{N}\cap[1,N]$, $l_x(P_j)\geq\ell$;

\item[$\mathrm{(iii)}$] $\sum_{j=1}^N|P_j|\geq(1-\theta)|R|$.
\end{enumerate}
If no such $\ell$ exists, then $\mathcal{L}_\theta(E,R)=0$.
\end{definition}

The following result reveals the comparability between $\mathcal{L}_\theta(E,R)$ and
medians of distance functions on $R$, where $R\subset\mathbb{R}^{n+1}$ is a
rectangle such that $R\cap E\neq\emptyset$. In the Euclidean setting, this result was
established in \cite[Proposition 7.2]{pu(2507.21020)}. The proof here is similar.
Nevertheless, for completeness and convenience, we provide a proof here.

\begin{lemma}\label{lem:20261118.1644}
Let $0<\theta<\Theta<1$, $\Lambda\in[1,\infty)$, $E\subset\mathbb{R}^{n+1}$ be 
nonempty, and $R=Q(x,L)\times[t,t+L_0)\subset\mathbb{R}^{n+1}$ be a rectangle
with $(x,t)\in\mathbb{R}^{n+1}$, $L\in(0,\infty)$, and
$L_0\in[\frac{L^p}{\Lambda},\Lambda L^p]$. Then 
\begin{align*}
\mathcal{L}_\theta(E,R)\lesssim M_\Theta(d_p(\cdot,E),R)
\quad\text{and}\quad
\mathcal{L}_1(E,R)\lesssim\mathop\mathrm{ess\,sup}_{R}d_p(\cdot,E),
\end{align*}
where the implicit positive constants depend only on $n,p,\gamma,\theta,\Theta$,
and $\Lambda$. Conversely, if $R\cap E\neq\emptyset$, then
\begin{align*}
M_\theta(d_p(\cdot,E),R)\lesssim\mathcal{L}_\theta(E,R)
\quad\text{and}\quad
\mathop\mathrm{ess\,sup}_{R}d_p(\cdot,E)\lesssim\mathcal{L}_1(E,R),
\end{align*}
where the implicit positive constants also depend only on $n,p,\gamma,\theta$,
and $\Lambda$.
\end{lemma}

\begin{proof}
Suppose that $R\cap E\neq\emptyset$. Let $\widetilde{\mathcal{P}}$ be the collection 
of all subrectangles $P$ in $\mathcal{D}(R)$ such that $P\cap E=\emptyset$ and let 
$\mathcal{P}$ be the collection of all maximal rectangles in 
$\widetilde{\mathcal{P}}$. Then elements in $\mathcal{P}$ are pairwise
disjoint [which can be deduced from \ref{D3}] and
\begin{align}\label{20261123.1727}
\bigl\{(x,t)\in R:d_p((x,t),E)\in(0,\infty)\bigr\}\subset\bigcup_{P\in\mathcal{P}}P
\end{align}
[which follows from \ref{D5}]. In addition, by maximality, we find that,
for any $P\in\mathcal{P}$, $\pi P\cap E\neq\emptyset$. This, together with \ref{D4}  
and the assumption that $L_0\leq\Lambda L^p$, further implies that,
for any $(x,t)\in\bigcup_{P\in\mathcal{P}}P$,
\begin{align}\label{20261123.1715}
d_p((x,t),E)\leq\max\bigl\{2l_x(\pi P),\,l_t(\pi P)^\frac1p\bigr\}
\leq4(1+\Lambda)l_x(P).
\end{align}

If $M_\theta(d_p(\cdot,E),R)=0$, then obviously 
$M_\theta(d_p(\cdot,E),R)\leq\mathcal{L}_\theta(E,R)$. Otherwise, using
\eqref{20261123.1727} and \eqref{20261123.1715}, we obtain
\begin{align*}
R\cap\bigl\{d_p(\cdot,E)\geq M_\theta(d_p(\cdot,E),R)\bigr\}\subset
\bigcup\left\{ P:P\in\mathcal{P},\,l_x(P)\geq
\frac{M_\theta(d_p(\cdot,E),R)}{4(1+\Lambda)}\right\}.
\end{align*}
Furthermore, note that there are only finitely many $P$ in $\mathcal{P}$ satisfying
\[
l_x(P)\geq\frac{M_\theta(d_p(\cdot,E),R)}{4(1+\Lambda)}. 
\]
These, together with Lemma 
\ref{median basic property}(i), further implies that
\begin{align*}
\sum\left\{|P|:P\in\mathcal{P},\,l_x(P)\geq
\frac{M_\theta(d_p(\cdot,E),R)}{4(1+\Lambda)}\right\}
\geq(1-\theta)|R|.
\end{align*}
From this, we deduce that $M_\theta(d_p(\cdot,E),R)\leq
4(1+\Lambda)\mathcal{L}_\theta(E,R)$.

Next, observe that, for any $P\in\mathcal{P}$, 
\[
l_x(P)\leq\mathcal{L}_1(E,R)
=\sup\bigl\{l_x(U):U\in\mathcal{D}(R)
\mbox{\ and\ }
U\cap E=\emptyset\bigr\},
\]
with the convention that $\sup\emptyset=0$. From this and \eqref{20261123.1715},
we deduce that, for any $(x,t)\in\bigcup_{P\in\mathcal{P}}P$,
\begin{align*}
d_p((x,t),E)\leq4(1+\Lambda)\mathcal{L}_1(E,R).
\end{align*}
On the other hand, \eqref{20261123.1727} yields that, for any $(x,t)\in R\setminus
\bigcup_{P\in\mathcal{P}}P$, $d_p((x,t),E)=0$. Therefore, 
\[
\mathrm{ess\,sup}_{R}d_p(\cdot,E)\lesssim\mathcal{L}_1(E,R).
\]

We then show the converse two inequalities and we do not need to assume that
$R\cap E\neq\emptyset$. Choose $\sigma\in(0,1)$ such that
$(1-\sigma)^{n+1}(1-\theta)>1-\Theta$ and let 
\[
P=Q(x_P,l_x(P))\times[t_P,t_P+l_t(P))\in\mathcal{D}(R)
\] 
be such that 
$P\cap E=\emptyset$, where $(x_P,t_P)\in\mathbb{R}^{n+1}$. Let
\begin{align*}
P_\sigma=Q\left(x_P,(1-\sigma)l_x(P)\right)\times\left[t_P+\frac{\sigma}{2}l_t(P),
t_P+\left(1-\frac{\sigma}{2}\right)l_t(P)\right).
\end{align*}
Then $P_\sigma\subset P$ and $|P_\sigma|=(1-\sigma)^{n+1}|P|$. 
Moreover, by \ref{D4} and the assumption that
$L_0\geq\frac{L^p}{\Lambda}$, we find that, for any $(x,t)\in P_\sigma$,
\begin{align}\label{20261123.1755}
d_p((x,t),E)\geq\min\left\{\sigma l_x(P),\,
\left[\frac{\sigma}{2}l_t(P)\right]^\frac1p\right\}
\geq\min\left\{\sigma,\,\left(\frac{\sigma}{4\Lambda}\right)^\frac1p\right\}l_x(P).
\end{align}

Let $\ell\in[0,\infty)$ be such that (i)--(iii) of Definition \ref{L theta(E,R)} 
all hold, and let $N\in\mathbb{N}$ and $\{P_j\}_{j\in\mathbb{N}\cap[1,N]}$ be the 
same as in Definition \ref{L theta(E,R)}. From \eqref{20261123.1755} and the 
assumption that $(1-\sigma)^{n+1}(1-\theta)>1-\Theta$, we infer that
\begin{align*}
&\left|R\cap\left\{d_p(\cdot,E)\geq\min\left\{\sigma,\,
\left(\frac{\sigma}{4\Lambda}\right)^\frac1p\right\}\ell\right\}\right|
\geq\sum_{j=1}^N \bigl|\bigl(P_j\bigr)_\sigma\bigr|\\
&\quad\geq(1-\sigma)^{n+1}(1-\theta)|R|>(1-\Theta)|R|,
\end{align*}
and hence 
\[
\left|R\cap\left\{d_p(\cdot,E)<\min\left\{\sigma,\,(\frac{\sigma}{4\Lambda})^\frac1p\right\}
\ell\right\}\right|\leq\Theta|R|.
\] 
Taking the supremum over all $\ell\in[0,\infty)$ for which 
(i)--(iii) of Definition \ref{L theta(E,R)} all hold, we conclude that 
\begin{align*}
\min\left\{\sigma,\,\left(\frac{\sigma}{4\Lambda}\right)^\frac1p\right\}
\mathcal{L}_\theta(E,R)\leq M_\Theta(d_p(\cdot,E),R).
\end{align*}

Finally, from \eqref{20261123.1755} with $\sigma=\frac12$ therein, we infer that
\begin{align*}
\mathop\mathrm{ess\,sup}_Rd_p(\cdot,E)\geq\mathop\mathrm{ess\,sup}_{P_\frac12}
d_p(\cdot,E)\geq\min\left\{\frac12,\,\left(\frac{1}{8\Lambda}\right)
^\frac1p\right\}l_x(P).
\end{align*}
Taking the supremum over all $P\in\mathcal{P}$ and applying the fact that
\begin{align*}
\mathcal{L}_1(E,R)
=\sup\{l_x(U):U\in\mathcal{D}(R)\mbox{\ and\ } U\cap E=\emptyset\}
=\sup\{l_x(P):P\in\mathcal{P}\},
\end{align*}
with the convention that $\sup\emptyset=0$, we obtain 
\begin{align*}
\min\left\{\frac12,\,\left(\frac{1}{8\Lambda}\right)^\frac1p\right\}\mathcal{L}_1(E,R)
\leq\mathop\mathrm{ess\,sup}_Rd_p(\cdot,E),
\end{align*}
thereby completing the proof of Lemma \ref{lem:20261118.1644}.
\end{proof}

Using the concept of $\mathcal{L}_\theta(E,R)$, we introduce the
$\gamma$-forward-in-time/$\gamma$-back-in-time parabolic median/weak porosity
as follows.

\begin{definition}\label{parbolic median porosity}
Let $\gamma\in[0,1)$ and $E\subset\mathbb{R}^{n+1}$. $E$ is said to be
\emph{$\gamma$-forward-in-time parabolic median porous} if there exist
$0<\theta<\Theta\leq1$ and $\delta\in(0,1)$ such that, for any $R\in\mathcal{R}$,
there exist $N\in\mathbb{N}$ and a sequence $\{P_j\}_{j\in\mathbb{N}\cap[1,N]}$ of
rectangles in $\mathcal{D}(R^-(\gamma))$ satisfying
\begin{enumerate}
\item[$\mathrm{(i)}$] $\{P_j\}_{j\in\mathbb{N}\cap[1,N]}$ are pairwise disjoint and, 
for any $j\in\mathbb{N}\cap[1,N]$, $P_j\cap E=\emptyset$;

\item[$\mathrm{(ii)}$] for any $j\in\mathbb{N}\cap[1,N]$, $l_x(P_j)\geq\delta
\mathcal{L}_\Theta\bigl(E,R^+(\gamma)\bigr)$;

\item[$\mathrm{(iii)}$] $\sum_{j=1}^N|P_j|\geq(1-\theta)|R^-(\gamma)|$.
\end{enumerate}
In particular, if $\Theta=1$, then $E$ is said to be \emph{$\gamma$-forward-in-time
parabolic weakly porous}.
\end{definition}

If we reverse the time axis, then we obtain the definitions of $\gamma$-back-in-time
parabolic median/weak porosity.

\begin{remark}\label{remark on parbolic median porosity}
Let all the notation be as in Definition \ref{parbolic median porosity}. We first
point out that the last three authors of this article have already introduced a
definition of parabolic weakly porous sets in \cite[Definition
5.21]{kyy(2602.09741)}, which is obviously equivalent to Definition
\ref{parbolic median porosity}. Moreover, an equivalent definition of parabolic
weakly porous sets was also given by Lahdelma, Myyryl\"ainen and V\"ah\"akangas
\cite[Definition 3.3]{lmv(2604.12561)} (for a discussion of their equivalences,
see \cite[p.\,11, Remark]{lmv(2604.12561)}).

It is also worth noting that $E$ is $\gamma$-forward-in-time parabolic median porous 
if and only if $|\overline{E}|=0$ and there exist $0<\theta<\Theta\leq1$ and 
$\delta\in(0,1)$ such that, for any $R\in\mathcal{R}$,
\begin{align*}
\mathcal{L}_\theta\left(E,R^-(\gamma)\right)\geq
\delta\mathcal{L}_\Theta\left(E,R^+(\gamma)\right).
\end{align*}
In particular, $E$ is $\gamma$-forward-in-time parabolic weakly porous 
if and only if $|\overline{E}|=0$ and there exist $\theta,\delta\in(0,1)$ such that, 
for any $R\in\mathcal{R}$, we have 
\[
\mathcal{L}_\theta(E,R^-(\gamma))
\geq\delta\mathcal{L}_1(E,R^+(\gamma)).
\] 
\end{remark}

We then show the following observation, which presents a bound concerning the maximal 
median of a positive function to the maximal median of its negative logarithm.

\begin{lemma}\label{lem:20261123.2222}
Let $0<\theta<\Theta<1$, $E\subset\mathbb{R}^{n+1}$ be nonempty, $R$ be the same 
as in Lemma \ref{lem:20261118.1644}, and $g$ be a nonnegative measurable function on 
$\mathbb{R}^{n+1}$ which is positive almost everywhere. Then
\begin{align*}
M_{1-\Theta}(-\ln g,R)\leq-\ln M_\theta(g,R)\leq M_{1-\theta}(-\ln g,R).
\end{align*}
\end{lemma}

\begin{proof}
From the assumption that $g$ is positive almost everywhere and (ii) and (iii) of Lemma 
\ref{median basic property}, it follows that 
$M_\theta(g,R)\in(0,\infty)$. On the one hand, by Lemma 
\ref{median basic property}(i), we obtain
\begin{align*}
\left|R\cap\{-\ln g<-\ln M_\theta(g,R)\}\right|=|R\cap\{g>M_\theta(g,R)\}|
\leq(1-\theta)|R|.
\end{align*}
Therefore, $-\ln M_\theta(g,R)\leq M_{1-\theta}(-\ln g,R)$. On the other hand,
for any $\lambda\in(-\ln M_\theta(g,R),\infty)$,
\begin{align*}
R\cap\{g\geq M_\theta(g,R)\}\subset R\cap\{-\ln g<\lambda\},
\end{align*}
which, together with Lemma \ref{median basic property}(i), further implies that
\begin{align*}
|R\cap\{-\ln g<\lambda\}|\geq|R\cap\{g\geq M_\theta(g,R)\}|
\geq(1-\theta)|R|>(1-\Theta)|R|.
\end{align*}
Thus, $M_{1-\Theta}(-\ln g,R)\leq-\ln M_\theta(g,R)$. This completes the proof of
Lemma \ref{lem:20261123.2222}.
\end{proof}

Before proving Theorem \ref{Aq+ and median porous}, we also need to recall the
relationship between the parabolic BMO and BLO space and parabolic
Muckenhoupt classes with time lag. The following Lemma \ref{BMO+ and Aq+}(i)
can be obtained by combining \cite[Theorem 1.2]{kyy(arXiv:2608.13307)} and 
\cite[Lemma 7.4]{ks(apde-2016)} directly, and the following Lemma 
\ref{BMO+ and Aq+}(ii) can be deduced from Lemma \ref{lem:20261110.2043} and 
\cite[Theorem 5.3]{kyy(2602.09741)}. We omit their details here.

\begin{lemma}\label{BMO+ and Aq+}
Let $\gamma\in(0,1)$ and $q\in(1,\infty]$. Then the following assertions hold.
\begin{enumerate}
\item[$\mathrm{(i)}$] $\mathrm{BMO}^+(\gamma)=\{\lambda\ln w:\lambda\in[0,\infty)
\mbox{\ and\ } w\in A_q^+(\gamma)\}$.

\item[$\mathrm{(ii)}$] $\mathrm{BLO}^+(\gamma)=\{\lambda\ln w:\lambda\in[0,\infty)
\mbox{\ and\ } w\in A_1^+(\gamma)\}$.
\end{enumerate}
\end{lemma}

Applying Theorem \ref{median BMO+}(i), we are ready to prove Theorem
\ref{Aq+ and median porous}.

\begin{proof}[Proof of Theorem \ref{Aq+ and median porous}]
The equivalence (i)$\iff$(ii) is trivial and the equivalence (ii)$\iff$(iii)
follows from Lemma \ref{BMO+ and Aq+}(i). We then show the implication
(ii)$\implies$(iv). Suppose that $-\ln d_p(\cdot,E)\in\mathrm{BMO}^+(\gamma)$.
Then $-\ln d_p(\cdot,E)\in L_\mathrm{loc}^1$, and hence $|\overline{E}|=0$ and
$d_p(\cdot,E)$ is positive almost everywhere. Furthermore, by Theorem 
\ref{median BMO+}(i), we find that there exists a positive constant $K=
K(n,p,\gamma,\|f\|_{\mathrm{BMO}^+(\gamma)})$ such that, for any $R\in\mathcal{R}$,
\begin{align*}
M_\frac34\bigl(-\ln d_p(\cdot,E),R^-(\gamma)\bigr)\leq 
M_\frac18\bigl(-\ln d_p(\cdot,E),R^+(\gamma)\bigr)+K.
\end{align*}
Combining this and Lemma \ref{lem:20261123.2222}, we conclude that, 
for any $R\in\mathcal{R}$,
\begin{align*}
-\ln M_\frac14\bigl(d_p(\cdot,E),R^-(\gamma)\bigr)
&\leq M_\frac34\bigl(-\ln d_p(\cdot,E),R^-(\gamma)\bigr)\\
&\leq M_\frac18\bigl(-\ln d_p(\cdot,E),R^+(\gamma)\bigr)+K\\
&\leq-\ln M_\frac34\bigl(d_p(\cdot,E),R^+(\gamma)\bigr)+K,
\end{align*}
and hence 
\begin{align}\label{20261123.2311}
M_\frac34\bigl(d_p(\cdot,E),R^+(\gamma)\bigr)\leq 
e^KM_\frac14\bigl(d_p(\cdot,E),R^-(\gamma)\bigr).
\end{align}
To proceed, Let $R\in\mathcal{R}$. If $R^-(\gamma)\cap E=\emptyset$, then
\[
\mathcal{L}_\frac14\bigl(E,R^-(\gamma)\bigr)=l(R)\geq\mathcal{L}_\frac12\bigl(E,R^+(\gamma)\bigr).
\]
Otherwise, $R^-(\gamma)\cap E\neq\emptyset$. In this case, from Lemma 
\ref{lem:20261118.1644} and \eqref{20261123.2311}, we deduce that
\begin{align*}
\mathcal{L}_\frac12\bigl(E,R^+(\gamma)\bigr)&\lesssim
M_\frac34\bigl(d_p(\cdot,E),R^+(\gamma)\bigr)\leq 
e^KM_\frac14\bigl(d_p(\cdot,E),R^-(\gamma)\bigr)\\
&\lesssim e^K\mathcal{L}_\frac14\bigl(E,R^-(\gamma)\bigr).
\end{align*}
In conclusion, 
\[
\mathcal{L}_\frac12\bigl(E,R^+(\gamma)\bigr)\lesssim
\mathcal{L}_\frac14\bigl(E,R^-(\gamma)\bigr),
\] 
which, together with the proven 
conclusion that $|\overline{E}|=0$ and Remark
\ref{remark on parbolic median porosity}, further implies that (iv) holds.

Finally, we show the implication (iv)$\implies$(ii). Let $E$ be 
$\gamma$-forward-in-time parabolic median porous. By Remark 
\ref{remark on parbolic median porosity}, we find that there exist 
$0<\theta<\Theta\leq1$ and $\delta\in(0,1)$ such that, for any $R\in\mathcal{R}$,
$\mathcal{L}_\theta(E,R^-(\gamma))\geq\delta\mathcal{L}_\Theta(E,R^+(\gamma))$.
Choose $\sigma,\tau\in(0,1)$ satisfying $\theta<\sigma<\tau<\Theta$. We prove that
there exists a positive constant $C=C(n,p,\gamma,\theta,\Theta,\delta)$ such that,
for any $R\in\mathcal{R}$,
\begin{align}\label{20261124.2029}
M_\tau\bigl(d_p(\cdot,E),R^+(\gamma)\bigr)
\leq CM_\sigma\bigl(d_p(\cdot,E),R^-(\gamma)\bigr).
\end{align}
To this end, we consider the following two cases for $R$.

\emph{Case 1}: $R^+(\gamma)\cap E=\emptyset$. In this case, 
$\mathcal{L}_\Theta\bigl(E,R^+(\gamma)\bigr)=l(R)$, which, together with the fact that
$\mathcal{L}_\theta\bigl(E,R^-(\gamma)\bigr)\geq\delta\mathcal{L}_\Theta\bigl(E,R^+(\gamma)\bigr)$ and
Lemma \ref{lem:20261118.1644}, further implies that 
\begin{align}\label{20261124.2050}
l(R)=\mathcal{L}_\Theta\bigl(E,R^+(\gamma)\bigr)\leq\frac{1}{\delta}
\mathcal{L}_\theta\bigl(E,R^-(\gamma)\bigr)\lesssim 
M_\sigma\bigl(d_p(\cdot,E),R^-(\gamma)\bigr).
\end{align}
On the other hand, from Lemma \ref{median basic property}(i), it follows that
\[
|R^-(\gamma)\cap\bigl\{d_p(\cdot,E)\leq M_\sigma\bigl(d_p(\cdot,E),R^-(\gamma)\bigl)\bigl\}
\geq\sigma|R^-(\gamma)|,
\] 
and hence the set $R^-(\gamma)\cap\bigl\{d_p(\cdot,E)
\leq M_\sigma\bigl(d_p(\cdot,E),R^-(\gamma)\bigr)\bigr\}$ has positive measure. 
This further implies that
\begin{align}\label{20261124.2103}
\mathop\mathrm{ess\,sup}_{R^+(\gamma)}d_p(\cdot,E)\leq 
M_\sigma\bigl(d_p(\cdot,E),R^-(\gamma)\bigr)+2l(R).
\end{align}
Furthermore, observe that 
\[
M_\tau\bigl(d_p(\cdot,E),R^+(\gamma)\bigr)\leq
\mathrm{ess\,sup}_{R^+(\gamma)}d_p(\cdot,E).
\] 
Combining this, \eqref{20261124.2103},
and \eqref{20261124.2050}, we conclude that
\begin{align*}
M_\tau\bigl(d_p(\cdot,E),R^+(\gamma)\bigr)
&\leq\mathop\mathrm{ess\,sup}_{R^+(\gamma)}d_p(\cdot,E)\leq 
M_\sigma\bigl(d_p(\cdot,E),R^-(\gamma)\bigr)+2l(R)\\
&\lesssim M_\sigma\bigl(d_p(\cdot,E),R^-(\gamma)\bigr),
\end{align*}
and hence \eqref{20261124.2029} holds in this case.

\emph{Case 2}: $R^+(\gamma)\cap E\neq\emptyset$. In this case, from Lemma
\ref{lem:20261118.1644} and the fact that $\mathcal{L}_\theta\bigl(E,R^-(\gamma)\bigr)
\geq\delta\mathcal{L}_\Theta\bigl(E,R^+(\gamma)\bigr)$, we deduce that
\begin{align*}
M_\tau\bigl(d_p(\cdot,E),R^+(\gamma)\bigr)&\lesssim
\mathcal{L}_\tau\bigl(E,R^+(\gamma)\bigr)\leq
\mathcal{L}_\Theta\bigl(E,R^+(\gamma)\bigr)\\
&\leq\frac{1}{\delta}\mathcal{L}_\theta\bigl(E,R^-(\gamma)\bigr)\lesssim 
M_\sigma\bigl(d_p(\cdot,E),R^-(\gamma)\bigl),
\end{align*}
and hence \eqref{20261124.2029} also holds.

In conclusion, \eqref{20261124.2029} holds. Applying Lemma \ref{lem:20261123.2222} 
and \eqref{20261124.2029}, we obtain
\begin{align*}
M_{1-\frac{\sigma+\tau}{2}}\bigl(-\ln d_p(\cdot,E),R^-(\gamma)\bigr)&\leq
-\ln M_\sigma\bigl(d_p(\cdot,E),R^-(\gamma)\bigr)\\
&\leq\ln C
-\ln M_\tau\bigl(d_p(\cdot,E),R^+(\gamma)\bigr)\\
&\leq\ln C+M_{1-\tau}\bigl(-\ln d_p(\cdot,E),R^+(\gamma)\bigr).
\end{align*}
Taking the supremum over all $R\in\mathcal{R}$ and using Theorem 
\ref{median BMO+}(i), we conclude that $-\ln d_p(\cdot,E)\in\mathrm{BMO}^+(\gamma)$,
and hence (ii) holds. This completes the proof of 
Theorem \ref{Aq+ and median porous}.
\end{proof}

Using Theorem \ref{median BMO+}(ii), we can provide an alternative proof of
Theorem \ref{A1+ and weakly porous}. This proof follows a procedure completely 
analogous to that of the proof of Theorem \ref{Aq+ and median porous}. For 
convenience and completeness, we present the details here.

\begin{proof}[An Alternative Proof of Theorem \ref{A1+ and weakly porous}]
The equivalence (i)$\iff$(ii) follows from Lemma \ref{BMO+ and Aq+}(ii). 
We then show the implication (i)$\implies$(iii). 
Suppose that $-\ln d_p(\cdot,E)\in\mathrm{BLO}^+(\gamma)$.
Then $-\ln d_p(\cdot,E)\in L_\mathrm{loc}^1$, and hence $|\overline{E}|=0$ and
$d_p(\cdot,E)$ is positive almost everywhere. In addition, from Theorem 
\ref{median BMO+}(ii), we infer that there exists a positive constant $K=
K(n,p,\gamma,\|f\|_{\mathrm{BLO}^+(\gamma)})$ such that, for any $R\in\mathcal{R}$,
\begin{align*}
M_\frac12\bigl(-\ln d_p(\cdot,E),R^-(\gamma)\bigr)\leq 
\mathop\mathrm{ess\,inf}_{R^+(\gamma)}\bigl[-\ln d_p(\cdot,E)\bigr]+K.
\end{align*}
This, together with Lemma \ref{lem:20261123.2222}, further implies that,
for any $R\in\mathcal{R}$,
\begin{align*}
-\ln M_\frac12\bigl(d_p(\cdot,E),R^-(\gamma)\bigr)
&\leq M_\frac12\bigl(-\ln d_p(\cdot,E),R^-(\gamma)\bigr)\\
&\leq-\ln\bigl[\mathop\mathrm{ess\,sup}_{R^+(\gamma)}d_p(\cdot,E)\bigr]+K,
\end{align*}
and hence
\begin{align}\label{20261125.1710}
\mathop\mathrm{ess\,sup}_{R^+(\gamma)}d_p(\cdot,E)\leq 
e^KM_\frac12\bigl(d_p(\cdot,E),R^-(\gamma)\bigr).
\end{align}
To continue, let $R\in\mathcal{R}$. If $R^-(\gamma)\cap E=\emptyset$, then
\[
\mathcal{L}_\frac12\bigl(E,R^-(\gamma)\bigr)=l(R)\geq\mathcal{L}_1\bigl(E,R^+(\gamma)\bigr).
\] 
Otherwise,
$R^-(\gamma)\cap E\neq\emptyset$. In this case, from Lemma \ref{lem:20261118.1644}
and \eqref{20261125.1710}, it follows that
\begin{align*}
\mathcal{L}_1\left(E,R^+(\gamma)\right)\lesssim
\mathop\mathrm{ess\,sup}_{R^+(\gamma)}d_p(\cdot,E)\leq 
e^KM_\frac12\bigl(d_p(\cdot,E),R^-(\gamma)\bigr)\lesssim 
e^K\mathcal{L}_\frac12\bigl(E,R^-(\gamma)\bigr).
\end{align*}
In conclusion, $\mathcal{L}_1(E,R^+(\gamma))\lesssim
\mathcal{L}_\frac12(E,R^-(\gamma)$. This, together with the proven conclusion that
$|\overline{E}|=0$, further implies that $E$ is $\gamma$-forward-in-time parabolic
weakly porous, and hence (iii) holds.

Next we prove the implication (iii)$\implies$(i). Assume that $E$ is
$\gamma$-forward-in-time parabolic weakly porous. By Remark 
\ref{remark on parbolic median porosity}, we find that $|\overline{E}|=0$ and there 
exist $\theta,\delta\in(0,1)$ such that, for any $R\in\mathcal{R}$, 
$\mathcal{L}_\theta\bigl(E,R^-(\gamma)\bigr)\geq\delta\mathcal{L}_1\bigl(E,R^+(\gamma)\bigr)$. Choose
$\sigma,\tau\in(0,1)$ such that $0<\theta<\sigma<\tau<1$. We shoe that there exists
a positive constant $C=C(n,p,\gamma,\theta,\delta)$ satisfying, 
for any $R\in\mathcal{R}$,
\begin{align}\label{20261125.1813}
\mathop\mathrm{ess\,sup}_{R^+(\gamma)}d_p(\cdot,E)\leq 
CM_\sigma\bigl(d_p(\cdot,E),R^-(\gamma)\bigl).
\end{align}
To do this, we consider the following two cases for $R$.

\emph{Case 1}: $R^+(\gamma)\cap E=\emptyset$. In this case, 
$\mathcal{L}_1(E,R^+(\gamma))=l(R)$. This, together with the fact that 
$\mathcal{L}_\theta\bigl(E,R^-(\gamma)\bigr)\geq\delta\mathcal{L}_1\bigl(E,R^+(\gamma)\bigr)$ and
Lemma \ref{lem:20261118.1644}, further implies that
\begin{align*}
l(R)=\mathcal{L}_1\bigl(E,R^+(\gamma)\bigr)\leq\frac{1}{\delta}
\mathcal{L}_\theta\bigl(E,R^-(\gamma)\bigr)\lesssim 
M_\sigma\bigl(d_p(\cdot,E),R^-(\gamma)\bigr).
\end{align*}
Using this and \eqref{20261124.2103}, we conclude that \eqref{20261125.1813} holds
in this case.

\emph{Case 2}: $R^+(\gamma)\cap E\neq\emptyset$. In this case, from Lemma
\ref{lem:20261118.1644} and the fact that $\mathcal{L}_\theta\bigl(E,R^-(\gamma)\bigr)
\geq\delta\mathcal{L}_1\bigl(E,R^+(\gamma)\bigr)$, we deduce that
\begin{align*}
\mathop\mathrm{ess\,sup}_{R^+(\gamma)}d_p(\cdot,E)\lesssim
\mathcal{L}_1\bigl(E,R^+(\gamma)\bigr)\lesssim\mathcal{L}_\theta\bigl(E,R^-(\gamma)\bigr)
\lesssim M_\sigma\bigl(d_p(\cdot,E),R^-(\gamma)\bigr),
\end{align*}
and hence \eqref{20261125.1813} holds in this case.

In conclusion, \eqref{20261125.1813} holds. By Lemma \ref{lem:20261123.2222} and
\eqref{20261125.1813}, we find that
\begin{align*}
M_{1-\tau}\bigl(-\ln d_p(\cdot,E),R^-(\gamma)\bigr)&\leq
-\ln M_\sigma\bigl(d_p(\cdot,E),R^-(\gamma)\bigr)\\
&\leq \ln C-\ln\mathop\mathrm{ess\,sup}_{R^+(\gamma)}d_p(\cdot,E)\\
&=\ln C+\mathop\mathrm{ess\,inf}_{R^+(\gamma)}\bigl[-\ln d_p(\cdot,E)\bigr].
\end{align*}
Taking the supremum over all $R\in\mathcal{R}$ and applying Theorem 
\ref{median BMO+}(ii), we conclude that $-\ln d_p(\cdot,E)\in\mathrm{BLO}^+(\gamma)$,
and hence (i) holds. This completes the proof of Theorem \ref{A1+ and weakly porous}.
\end{proof}

Next we turn to show that $\gamma$-forward-in-time/$\gamma$-back-in-time parabolic
median/weakly porous sets are independent of the time lag. To do this, we first 
establish the following zero time lag median characterization of 
$\mathrm{BMO}^+(\gamma)$ and $\mathrm{BLO}^+(\gamma)$ with positive time lag $\gamma$.

\begin{lemma}\label{median BMO+ 2}
Let $\gamma\in(0,1)$, $0<\theta<\Theta<1$, and $f$ be a measurable
function on $\mathbb{R}^{n+1}$. Then the following assertions hold.
\begin{enumerate}
\item[$\mathrm{(i)}$] $f\in\mathrm{BMO}^+(\gamma)$ if and only if
\begin{align}\label{20261211.2202}
\sup_{R\in\mathcal{R}}\bigl[M_\Theta\bigl(f,R^-(0)\bigr)
-M_\theta\bigl(f,R^+(0)\bigr)\bigr]<\infty.
\end{align}
Moreover,
\begin{align*}
\|f\|_{\mathrm{BMO}^+(\gamma)}\sim\sup_{R\in\mathcal{R}}
\bigl[M_\Theta\bigl(f,R^-(0)\bigr)-M_\theta\bigl(f,R^+(0)\bigr)\bigr],
\end{align*}
where the positive equivalence constants are independent of $f$.

\item[$\mathrm{(ii)}$] $f\in\mathrm{BLO}^+(\gamma)$ if and only if
\begin{align}\label{20261211.2203}
\sup_{R\in\mathcal{R}}\bigl[M_\Theta\bigl(f,R^-(0)\bigr)
-\mathop\mathrm{ess\,inf}_{R^+(0)}f\bigr]<\infty.
\end{align}
Moreover,
\begin{align*}
\|f\|_{\mathrm{BLO}^+(\gamma)}\sim\sup_{R\in\mathcal{R}}
\bigl[M_\Theta\bigl(f,R^-(0)\bigr)
-\mathop\mathrm{ess\,inf}_{R^+(0)}f\bigl],
\end{align*}
where the positive equivalence constants are independent of $f$.
\end{enumerate}
\end{lemma}

\begin{proof}
We first prove the necessity of (i). Let $f\in\mathrm{BMO}^+(\gamma)$ and 
$\sigma\in(0,\min\{\theta,\,1-\Theta\})$. By the definition of the maximal median 
and Theorem \ref{median BMO+}(i), we find that there exists a positive constant 
$C=C(n,p,\gamma,\theta,\Theta)$, such that, for any $R\in\mathcal{R}$,
\begin{align*}
M_\Theta\bigl(f,R^-(0)\bigr)&\leq M_\frac{\Theta}{1-\sigma}\bigl(f,R^-(\sigma)\bigr)
\leq M_\frac{\theta-\sigma}{1-\sigma}\bigl(f,R^+(\sigma)\bigr)
+C\|f\|_{\mathrm{BMO}^{+}(\gamma)}\\
&\leq M_\theta\bigl(f,R^+(0)\bigr)+C\|f\|_{\mathrm{BMO}^{+}(\gamma)}.
\end{align*}
Taking the supremum over all $R\in\mathcal{R}$, we obtain \eqref{20261211.2202} and
\begin{align*}
\sup_{R\in\mathcal{R}}
\bigl[M_\Theta\bigl(f,R^-(0)\bigr)-M_\theta\bigl(f,R^+(0)\bigr)\bigr]
\lesssim\|f\|_{\mathrm{BMO}^+(\gamma)},
\end{align*}
and hence complete the proof of the necessity of (i).

We then show the sufficiency of (i). Assume that \eqref{20261211.2202} holds and
let $\tau\in(0,\Theta-\theta)$. From the definition of the maximal median and
\eqref{20261211.2202}, it follows that, for any $R\in\mathcal{R}$,
\begin{align*}
M_\frac{\Theta-\tau}{1-\tau}\bigl(f,R^-(\tau)\bigr)
&\leq M_\Theta\bigl(f,R^-(0)\bigr)\\
&\leq M_\theta\bigl(f,R^+(0)\bigr)+
\sup_{P\in\mathcal{R}}\bigl[M_\Theta\bigl(f,P^-(0)\bigr)
-M_\theta\bigl(f,P^+(0)\bigr)\bigr]\\
&\leq M_\frac{\theta}{1-\tau}\bigl(f,R^+(\tau)\bigr)
+\sup_{P\in\mathcal{R}}\bigl[M_\Theta\bigl(f,P^-(0)\bigr)
-M_\theta\bigl(f,P^+(0)\bigr)\bigr].
\end{align*}
Taking the supremum over all $R\in\mathcal{R}$ and applying Theorem 
\ref{median BMO+}(i) and the fact that $\mathrm{BMO}^+(\gamma)$ is independent of the
time lag (see \cite[Corollary 3.6]{kyy(arXiv:2608.13307)}), we conclude that 
$f\in\mathrm{BMO}^+(\gamma)$ and
\begin{align*}
\|f\|_{\mathrm{BMO}^+(\gamma)}\lesssim\sup_{R\in\mathcal{R}}
\bigl[M_\Theta\bigl(f,R^-(0)\bigr)-M_\theta\bigl(f,R^+(0)\bigr)\bigr].
\end{align*}
This completes the proof of the sufficiency of (i).

The proof of the sufficiency of (ii) is entirely to that of (i) and we omit the 
details. Finally, we prove the necessity of (ii). Suppose that 
$f\in\mathrm{BLO}^+(\gamma)$. Fix $\sigma\in(0,1-\Theta)$ and let 
$\tau=\frac{\sigma}{2+\sigma}$. For any $R=R(x,t,L)\in\mathcal{R}$ with 
$(x,t)\in\mathbb{R}^{n+1}$ and $L\in(0,\infty)$, let 
\[
P=R\bigl(x,t-\frac{\sigma}{2}L^p,L(1-\tau)^{-\frac1p}\bigr).
\] 
Then
\[
P^+(\tau)=Q\bigl(x,L(1-\tau)^{-\frac1p}\bigr)\times[t,t+L^p)
\] 
and
\[
P^-(\tau)=Q\bigl(x,L(1-\tau)^{-\frac1p}\bigr)\times[t-(1+\sigma)L^p,t-\sigma L^p),
\]
and hence $R^+(0)\subset P^+(\tau)$ with equivalent measure and 
$|R^-(0)\cap P^-(\tau)|=(1-\sigma)|R^-(0)|$. Moreover, note that
\begin{align*}
\int_{R^-(0)\cap P^-(\tau)}\bigl[f-\mathop\mathrm{ess\,inf}_{R^+(0)}f\bigr]_+
\leq\|f\|_{\mathrm{BLO}^+(\gamma)}|P^-(\tau)|
=\frac{\|f\|_{\mathrm{BLO}^+(\gamma)}|R^-(0)|}{(1-\tau)^\frac{n}{p}}
\end{align*}
This, together with Chebyshev's inequality, further implies that,
for any $\lambda\in(0,\infty)$,
\begin{align*}
&\frac{|R^-(0)\cap\{f>\mathrm{ess\,inf}_{R^+(0)}f+\lambda\}|}{|R^-(0)|}\\
&\quad\leq\frac{|R^-(0)\cap P^-(\tau)\cap\{f>\mathrm{ess\,inf}_{R^+(0)}f+\lambda\}|}
{|R^-(0)|}+\frac{|R^-(0)\setminus P^-(\tau)|}{|R^-(0)|}\\
&\quad\leq\frac{1}{\lambda}\int_{R^-(0)\cap P^-(\tau)}
\bigl[f-\mathop\mathrm{ess\,inf}_{R^+(0)}f\bigr]_++\sigma
\leq\frac{\|f\|_{\mathrm{BLO}^+(\tau)}}{\lambda(1-\tau)^\frac{n}{p}}+\sigma.
\end{align*}
In particular, choose 
\[
\lambda=\frac{2\|f\|_{\mathrm{BLO}^+(\tau)}}
{(1-\tau)^\frac{n}{p}(1-\Theta-\sigma)}.
\] 
Then
\begin{align*}
|R^-(0)\cap\{f>\mathop\mathrm{ess\,inf}_{R^+(0)}f+\lambda\}|
\leq\frac{1-\Theta+\sigma}{2}|R^-(0)|<(1-\Theta)|R^-(0)|,
\end{align*}
and hence $|R^-(0)\cap\{f>\mathrm{ess\,inf}_{R^+(0)}f+\lambda\}|>\Theta|R^-(0)|$. Thus, 
\begin{align}\label{20261212.0152}
M_\Theta\left(f,R^-(0)\right)\leq\mathop\mathrm{ess\,inf}_{R^+(0)}f+
\frac{2\|f\|_{\mathrm{BLO}^+(\tau)}}{(1-\tau)^\frac{n}{p}(1-\Theta-\sigma)}.
\end{align}
For the case $\|f\|_{\mathrm{BLO}^+(\gamma)}=0$, obviously
$M_\Theta(f,R^-(0))\leq\mathrm{ess\,inf}_{R^+(0)}f$, and hence \eqref{20261212.0152}
also holds. From ,\eqref{20261212.0152} and the fact that $\mathrm{BMO}^+(\gamma)$
is independent of the time lag (see \cite[Corollary 3.6]{kyy(arXiv:2608.13307)}), we 
deduce that \eqref{20261211.2203} holds. This completes the proof of
the sufficiency of (ii) and hence Lemma \ref{median BMO+ 2}.
\end{proof}

\begin{corollary}\label{parabolic median porous time lag independent}
Let $\gamma,\alpha\in[0,1)$ and $E\subset\mathbb{R}^{n+1}$. Then $E$ is 
$\gamma$-forward-in-time parabolic median [resp. weakly] porous if and only if $E$ is 
$\alpha$-forward-in-time parabolic median [resp. weakly] porous. 
\end{corollary}

\begin{proof}
Firstly, if $\gamma\in(0,1)$, then $E$ is $\gamma$-forward-in-time parabolic 
median porous if and only if $E$ is $0$-forward-in-time parabolic median porous.
Indeed, by examining the proof of Theorem \ref{Aq+ and median porous}, we find that
$E$ is $0$-forward-in-time parabolic median porous if and only if 
\eqref{20261211.2202} holds. This, together with Lemma \ref{median BMO+ 2}(i)
and Theorem \ref{median BMO+}(i), further implies that
\begin{align*}
&E\mbox{\ is\  $0$-forward-in-time\ parabolic\ median\ porous}\\
&\quad\iff-\ln d_p(\cdot,E)\in\mathrm{BMO}^+(\gamma)\\
&\quad\iff E\mbox{\ is\  $\gamma$-forward-in-time\ parabolic\ median\ porous}.
\end{align*}
Furthermore, from Theorem \ref{median BMO+} and the fact that $\mathrm{BMO}^+(\gamma)$ 
is independent of the time lag (see \cite[Corollary 3.6]{kyy(arXiv:2608.13307)}),
we infer that, if $\gamma,\alpha\in(0,1)$, then $E$ is $\gamma$-forward-in-time 
parabolic median porous if and only if $E$ is $\alpha$-forward-in-time parabolic 
median porous. The proof of the time-lag independence of parabolic weak porosity is 
completely similar and we omit the details. This completes the proof of Corollary
\ref{parabolic median porous time lag independent}.
\end{proof}

Next, we consider the relationship between one-sided parabolic median/weakly porosity
and there two-sided counterparts. In the Euclidean setting, the notion of median 
porosity was introduced by Pasquariello and Uriarte-Tuero 
\cite[p.\,6]{pu(2507.21020)}. Let $E\subset\mathbb{R}^{n+1}$. In the parabolic 
setting, $E$ is said to be \emph{two-sided parabolic median porous} if there 
exist $0<\theta<\Theta\leq1$ and $\delta\in(0,1)$ such that, for any 
$R\in\mathcal{R}$, there exist $N\in\mathbb{N}$ and a sequence 
$\{P_j\}_{j\in\mathbb{N}\cap[1,N]}$ of rectangles in $\mathcal{D}(R)$ satisfying
\begin{enumerate}
\item[$\mathrm{(i)}$] $\{P_j\}_{j\in\mathbb{N}\cap[1,N]}$ are pairwise disjoint and, 
for any $j\in\mathbb{N}\cap[1,N]$, $P_j\cap E=\emptyset$;

\item[$\mathrm{(ii)}$] for any $j\in\mathbb{N}\cap[1,N]$, $l_x(P_j)\geq\delta
\mathcal{L}_\Theta(E,R)$;

\item[$\mathrm{(iii)}$] $\sum_{j=1}^N|P_j|\geq(1-\theta)|R|$.
\end{enumerate}
In particular, if $\Theta=1$, then $E$ is said to be \emph{two-sided parabolic weakly 
porous}. Is is easy to show that $E$ is two-sided parabolic median porous 
if and only if $|\overline{E}|=0$ and there exist $0<\theta<\Theta\leq1$ and 
$\delta\in(0,1)$ such that, for any $R\in\mathcal{R}$,
$\mathcal{L}_\theta(E,R)\geq\delta\mathcal{L}_\Theta(E,R)$.
In particular, $E$ is two-sided parabolic weakly porous 
if and only if $|\overline{E}|=0$ and there exist $\theta,\delta\in(0,1)$ such that, 
for any $R\in\mathcal{R}$, $\mathcal{L}_\theta(E,R)\geq\delta\mathcal{L}_1(E,R)$. 
Subsequently, we prove that $E$ is two-sided parabolic median/weakly porous if 
and if $E$ is $\gamma$-forward-in-time and $\gamma$-back-in-time parabolic 
median/weakly porous simultaneously.

\begin{proposition}\label{one-sided meidan porous and median porous}
Let $\gamma\in[0,1)$ and $E\subset\mathbb{R}^{n+1}$. 
Then the following assertions hold.
\begin{enumerate}
\item[$\mathrm{(i)}$] $E$ is two-sided parabolic median porous if and only if $E$ is 
$\gamma$-forward-in-time and $\gamma$-back-in-time parabolic median porous.

\item[$\mathrm{(ii)}$] $E$ is two-sided parabolic weakly porous if and only if $E$ is 
$\gamma$-forward-in-time and $\gamma$-back-in-time parabolic weakly porous.
\end{enumerate}
\end{proposition}

Let $q\in[1,\infty]$. Recall that the \emph{Muckenhoupt class $A_q$ associated with 
$d_p$} is defined to be the set of all $w$ on $\mathbb{R}^{n+1}$ such that
\begin{align*}
[w]_{A_q}=
\begin{cases}
\displaystyle
\sup_{R\in\mathcal{R}}\fint_Rw\left(\mathop\mathrm{ess\,inf}_Rw\right)^{-1}<\infty,
&\mathrm{if}\ q=1,\\
\displaystyle
\sup_{R\in\mathcal{R}}\fint_Rw\left(\fint_Rw^\frac{1}{1-q}\right)^{q-1}<\infty,
&\mathrm{if}\ q\in(1,\infty),\\
\displaystyle
\sup_{R\in\mathcal{R}}\fint_Rw\exp\left\{\fint_R\ln\frac1w\right\}<\infty,
&\mathrm{if}\ q=\infty.
\end{cases}
\end{align*}
Before showing Proposition \ref{one-sided meidan porous and median porous}, We first 
prove that, for any given $q\in[1,\infty]$, $A_q$ is precisely the intersection of 
$A_q^+(\gamma)$ and $A_q^-(\gamma)$.

\begin{lemma}\label{Aq+ cap Aq-=A_q}
Let $q\in[1,\infty]$ and $\gamma\in[0,1)$. Then $A_q^+(\gamma)\cap A_q^-(\gamma)=A_q$.
\end{lemma}

\begin{proof}
Obviously, if $q\in[1,\infty)$, then $A_q\subset A_q^+(\gamma)\cap A_q^-(\gamma)$.
Let $w\in A_\infty$ and $R\in\mathcal{R}$, and $E\subset R$ be a measurable subset with
positive measure. From the arithmetic-geometric mean inequality that $ax+(1-a)y\geq
x^ay^{1-a}$ for any $a\in(0,1)$ and any given $x,y\in(0,\infty)$, 
and Jensen's inequality, we infer that
\begin{align}\label{20261209.1933}
\fint_Rw\exp\left\{\fint_R\ln\frac1w\right\}
&\geq\left[\fint_Ew\exp\left\{\fint_E\ln\frac1w\right\}\right]^\frac{|E|}{|R|}
\left[\fint_{R\setminus E}w\exp\left\{\fint_{R\setminus E}
\ln\frac1w\right\}\right]^{1-\frac{|E|}{|R|}}\notag\\
&\geq\left[\fint_Ew\exp\left\{\fint_E\ln\frac1w\right\}\right]^\frac{|E|}{|R|}.
\end{align}
Combining this with $E=R-(\gamma)\cup R^+(\gamma)$ and Jensen's inequality, 
we conclude that
\begin{align*}
\fint_{R^-(\gamma)}w\exp\left\{\fint_{R^+(\gamma)}\ln\frac1w\right\}
&\leq\frac{\left[\fint_{R^-(\gamma)}w+\fint_{R^+(\gamma)}w\right]^2}
{\exp\left(\fint_{R^-(\gamma)}\ln w\right)\exp\left(\fint_{R^+(\gamma)}\ln w\right)}\\
&=4\left[\fint_{R^-(\gamma)\cup R^+(\gamma)}w
\exp\left\{\fint_{R^-(\gamma)\cup R^+(\gamma)}\ln\frac1w\right\}\right]^2\\
&\leq4[w]_{A_\infty}^\frac{2}{1-\gamma}.
\end{align*}
Taking the supremum over all $R\in\mathcal{R}$, we find that $w\in A_\infty^-(\gamma)$.
By interchanging $R^-(\gamma)$ and $R^+(\gamma)$, we obtain $w\in A_\infty^+(\gamma)$.
Thus, $w\in A_\infty^+(\gamma)\cap A_\infty^-(\gamma)$, and hence
$A_\infty\subset A_\infty^+(\gamma)\cap A_\infty^-(\gamma)$.

Conversely, let $w\in A_q^+(\gamma)\cap A_q^-(\gamma)$ and
$R=R(x,t,L)\in\mathcal{R}$ with $(x,t)\in\mathbb{R}^{n+1}$ and $L\in(0,\infty)$, and 
let 
\[
P=R\left(x,t+\frac{1+\gamma}{1-\gamma}L^p,(\frac{2}{1-\gamma})^\frac1pL\right).
\] 
Then
$R\subset P^-(\gamma)$ and $|R|\sim|P^-(\gamma)|$. 
We consider the following three cases for $q$.

\emph{Case 1}: $q=1$. In this case,
\begin{align*}
\fint_Rw&\lesssim\fint_{P^-(\gamma)}w\leq
[w]_{A_1^+(\gamma)}\mathop\mathrm{ess\,inf}_{P^+(\gamma)}w
\leq[w]_{A_1^+(\gamma)}\fint_{P^+(\gamma)}w\notag\\
&\leq[w]_{A_1^+(\gamma)}[w]_{A_1^-(\gamma)}
\mathop\mathrm{ess\,inf}_{P^-(\gamma)}w\leq[w]_{A_1^+(\gamma)}[w]_{A_1^-(\gamma)}
\mathop\mathrm{ess\,inf}_Rw.
\end{align*}

\emph{Case 2}: $q\in(1,\infty)$. In this case, by H\"older's inequality, we obtain
\begin{align*}
\fint_{P^+(\gamma)}w\left[\fint_{P^+(\gamma)}w^\frac{1}{1-q}\right]^{q-1}\geq1,
\end{align*}
which further implies that
\begin{align*}
\fint_Rw\left(\fint_Rw^\frac{1}{1-q}\right)^{q-1}&\lesssim
\fint_{P^-(\gamma)}w\left[\fint_{P^-(\gamma)}w^\frac{1}{1-q}\right]^{q-1}\\
&=\frac{\fint_{P^-(\gamma)}w\left[\fint_{P^+(\gamma)}w^\frac{1}{1-q}\right]^{q-1}
\fint_{P^+(\gamma)}w\left[\fint_{P^-(\gamma)}w^\frac{1}{1-q}\right]^{q-1}}
{\fint_{P^+(\gamma)}w\left[\fint_{P^+(\gamma)}w^\frac{1}{1-q}\right]^{q-1}}\\
&\leq[w]_{A_q^+(\gamma)}[w]_{A_q^-(\gamma)}.
\end{align*}

\emph{Case 3}: $q=\infty$. In this case, observe that Jensen's inequality yields
\begin{align*}
\fint_{P^+(\gamma)}w\exp\left\{\fint_{P^+(\gamma)}\ln\frac1w\right\}\geq1,
\end{align*}
which, together with \eqref{20261209.1933}, further implies that
\begin{align*}
\fint_Rw\exp\left\{\fint_R\ln\frac1w\right\}&\leq
\left[\fint_{P^-(\gamma)}w\exp\left\{\fint_{P^-(\gamma)}\ln\frac1w\right\}\right]
^\frac{|P^-(\gamma)|}{|R|}\\
&\leq\left[\fint_{P^-(\gamma)}w\exp\left\{\fint_{P^+(\gamma)}\ln\frac1w\right\}
\fint_{P^+(\gamma)}w\exp\left\{\fint_{P^-(\gamma)}\ln\frac1w\right\}\right]
^\frac{|P^-(\gamma)|}{|R|}\\
&\leq\left\{[w]_{A_\infty^+(\gamma)}[w]_{A_\infty^-(\gamma)}\right\}
^{(\frac{1+\gamma}{1-\gamma})^n}.
\end{align*}

Finally, combining Cases 1--3 and taking the supremum over all $R\in\mathcal{R}$,
we conclude that $w\in A_q$, and hence $A_q^+(\gamma)\cap A_q^-(\gamma)=A_q$.
This completes the proof of Lemma \ref{Aq+ cap Aq-=A_q}.
\end{proof}

Recall that the \emph{two-sided parabolic $\mathrm{BMO}$ space $\mathrm{PBMO}$} is 
defined to be the set of all $f\in L_\mathrm{loc}^1$ such that
\begin{align*}
\|f\|_\mathrm{PBMO}=\sup_{R\in\mathcal{R}}\fint_R|f-f_R|<\infty.
\end{align*}
Also recall that the \emph{two-sided parabolic $\mathrm{BLO}$ space $\mathrm{PBLO}$} 
is defined to be the set of all $f\in L_\mathrm{loc}^1$ such that
\begin{align*}
\|f\|_\mathrm{PBLO}=\sup_{R\in\mathcal{R}}\fint_R
|f-\mathop\mathrm{ess\,inf}_Rf|<\infty.
\end{align*}
We show that PBMO [resp. PBLO] is exactly the intersection of $\mathrm{BMO}^+(\gamma)$ 
and $\mathrm{BMO}^-(\gamma)$ [resp. $\mathrm{BLO}^+(\gamma)$ and 
$\mathrm{BLO}^-(\gamma)$].

\begin{lemma}\label{BMO+ cap BMO-=PBMO}
Let $\gamma\in[0,1)$. Then the following statements hold.
\begin{enumerate}
\item[$\mathrm{(i)}$] $\mathrm{PBMO}=\mathrm{BMO}^+(\gamma)\cap\mathrm{BMO}^-(\gamma)$.
Moreover, for any $f\in L_\mathrm{loc}^1$, we have
\begin{align*}
\|f\|_\mathrm{PBMO}\sim\|f\|_{\mathrm{BMO}^+(\gamma)}+\|f\|_{\mathrm{BMO}^-(\gamma)}.
\end{align*}

\item[$\mathrm{(ii)}$] $\mathrm{PBLO}=\mathrm{BLO}^+(\gamma)\cap\mathrm{BLO}^-(\gamma)$.
Moreover, for any $f\in L_\mathrm{loc}^1$, we have
\begin{align*}
\|f\|_\mathrm{PBLO}\sim\|f\|_{\mathrm{BLO}^+(\gamma)}+\|f\|_{\mathrm{BLO}^-(\gamma)}.
\end{align*}
\end{enumerate}
\end{lemma}

\begin{proof}
The proof of (i) follows from \cite[Corollary 4.17(ii)]{kyyz(cvpde-2025)} and
\cite[Theorem 1.2(i)]{kyy(arXiv:2608.13307)}. We then show (ii). Obviously
$\mathrm{PBLO}\subset\mathrm{BLO}^+(\gamma)\cap\mathrm{BLO}^-(\gamma)$ and, for any
$f\in\mathrm{PBLO}$, 
\begin{align*}
\|f\|_{\mathrm{BLO}^+(\gamma)}+\|f\|_{\mathrm{BLO}^-(\gamma)}\lesssim\|f\|_\mathrm{PBLO}.
\end{align*}
Conversely, let $f\in\mathrm{BLO}^+(\gamma)\cap\mathrm{BLO}^-(\gamma)$. For any 
$R=R(x,t,L)\in\mathcal{R}$ with $(x,t)\in\mathbb{R}^{n+1}$ and $L\in(0,\infty)$, let
$P=R(x,t+\frac{1+\gamma}{1-\gamma}L^p,(\frac{2}{1-\gamma})^\frac1pL)$. 
Then $R\subset P^-(\gamma)$ and $|R|\sim|P^-(\gamma)|$. Furthermore,
\begin{align*}
\fint_{P^-(\gamma)}f&\leq\|f\|_{\mathrm{BLO}^+(\gamma)}
+\mathop\mathrm{ess\,inf}_{P^+(\gamma)}f\leq\|f\|_{\mathrm{BLO}^+(\gamma)}
+\fint_{P^+(\gamma)}f\\
&\leq\|f\|_{\mathrm{BLO}^+(\gamma)}+\|f\|_{\mathrm{BLO}^-(\gamma)}
+\mathop\mathrm{ess\,inf}_{P^-(\gamma)}f,
\end{align*}
which further implies that 
\begin{align*}
\fint_R|f-\mathop\mathrm{ess\,inf}_Rf|\lesssim
\fint_{P^-(\gamma)}|f-\mathop\mathrm{ess\,inf}_{P^-(\gamma)}f|
\leq\|f\|_{\mathrm{BLO}^+(\gamma)}+\|f\|_{\mathrm{BLO}^-(\gamma)}.
\end{align*}
Taking the supremum over all $R\in\mathcal{R}$, we obtain 
$f\in\mathrm{PBLO}$ and
\begin{align*}
\|f\|_\mathrm{PBLO}\lesssim\|f\|_{\mathrm{BLO}^+(\gamma)}+\|f\|_{\mathrm{BLO}^-(\gamma)}.
\end{align*}
This completes the proof of (ii) and hence Lemma \ref{BMO+ cap BMO-=PBMO}.
\end{proof}

Analogous to Theorem \ref{median BMO+} and the corresponding result 
\cite[Theorem 1.2]{pu(2507.21020)} in the Euclidean setting, we give the following median 
characterization of PBMO and PBLO.

\begin{lemma}\label{median PBMO}
Let $0<\theta<\Theta<1$ and $f$ be a measurable function on $\mathbb{R}^{n+1}$. 
Then the following assertions hold.
\begin{enumerate}
\item[$\mathrm{(i)}$] $f\in\mathrm{PBMO}$ if and only if
\begin{align}\label{20261210.1045}
\sup_{R\in\mathcal{R}}\left[M_\Theta(f,R)-M_\theta(f,R)\right]<\infty.
\end{align}
Moreover,
\begin{align*}
\|f\|_\mathrm{PBMO}\sim\sup_{R\in\mathcal{R}}\left[M_\Theta(f,R)-M_\theta(f,R)\right],
\end{align*}
where the positive equivalence constants are independent of $f$.

\item[$\mathrm{(ii)}$] $f\in\mathrm{PBLO}$ if and only if
\begin{align}\label{20261210.1046}
\sup_{R\in\mathcal{R}}\bigl[M_\Theta(f,R)-\mathop\mathrm{ess\,inf}_Rf\bigr]<\infty.
\end{align}
Moreover,
\begin{align*}
\|f\|_\mathrm{PBLO}\sim\sup_{R\in\mathcal{R}}
\bigl[M_\Theta(f,R)-\mathop\mathrm{ess\,inf}_Rf\bigr],
\end{align*}
where the positive equivalence constants are independent of $f$.
\end{enumerate}
\end{lemma}

\begin{proof}
We only prove (i) because the proof of (ii) is entirely similar. We first show the 
necessity of (i). Let $f\in\mathrm{PBMO}$. By an argument similar to that used in
\eqref{20261118.2316}, we find that
\begin{align*}
|M_\theta(f,R)-f_R|\leq
\max\left\{\frac{1}{2(1-\theta)},\,\frac{1}{2\theta}\right\}\fint_R|f-f_R|,
\end{align*}
which further implies that
\begin{align*}
M_\Theta(f,R)-M_\theta(f,R)
&\leq|M_\theta(f,R)-f_R|+
|M_\Theta(f,R)-f_R|\\
&\lesssim\fint_R|f-f_R|\leq\|f\|_\mathrm{PBMO}.
\end{align*}
Taking the supremum over all $R\in\mathcal{R}$, we obtain \eqref{20261210.1045},
and hence complete the proof of the necessity of (i).

Next, we prove the sufficiency of (i). Assume that \eqref{20261210.1045} holds. 
For any $(x,t)\in\mathbb{R}^{n+1}$, let $g(x,t)=f(x,4t)$, and fix 
$N\in\mathbb{N}\cap(\frac{3}{\Theta-\theta},\infty)$. For any $R=R(x,t,L)\in\mathcal{R}$
with $(x,t)\in\mathbb{R}^{n+1}$ and $L\in(0,\infty)$ and any $j\in\mathbb{Z}_+\cap[0,N]$,
let $R_j=R(x,4t-3L^p+\frac{6jL^p}{N},L)$. By Lemma \ref{median basic property}(i),
we find that, for any $j\in\mathbb{Z}_+\cap[0,N-1]$,
\begin{align*}
|R_j\cap\{f\geq M_\theta(f,R_j)\}|
\geq(1-\theta)|R_j|
\quad\text{and}\quad
|R_{j+1}\cap\{f\leq M_\Theta(f,R_{j+1})\}|
\geq\Theta|R_{j+1}|,
\end{align*}
and hence
\begin{align*}
&|R_j\cap\{f\geq M_\theta(f,R_j)\}\cap R_{j+1}\{f\leq M_\Theta(f,R_{j+1})\}|\\
&\quad\geq|R_j\cap\{f\geq M_\theta(f,R_j)\}|
+|R_{j+1}\cap\{f\leq M_\Theta(f,R_{j+1})\}|
-|R_j\cup R_{j+1}|\\
&\quad\geq(1-\theta+\Theta)|R_j|
-\left(1+\frac3N\right)|R_j|>0.
\end{align*}
Therefore, 
\[
R_j\cap\{f\geq M_\theta(f,R_j)\}\cap R_{j+1}
\cap\{f\leq M_\Theta(f,R_{j+1})\}\neq\emptyset,
\] 
which, together with
\eqref{20261210.1045}, further implies that
\begin{align*}
M_\theta(f,R_j)\leq M_\Theta(f,R_{j+1})
\leq M_\theta(f,R_{j+1})+
\sup_{R\in\mathcal{R}}\bigl[M_\Theta(f,R)-M_\theta(f,R)\bigr].
\end{align*}
By symmetry, we have
\begin{align*}
|M_\theta(f,R_j)-M_\theta(f,R_{j+1})|
\leq\sup_{R\in\mathcal{R}}\bigl[M_\Theta(f,R)-M_\theta(f,R)\bigr].
\end{align*}
Summing over all $j\in\mathbb{Z}_+\cap[0,N-1]$ and using
\eqref{20261210.1045}, we conclude that
\begin{align*}
&\max\bigl\{M_\Theta(f,R_0)-M_\theta(f,R_N),\,
M_\Theta(f,R_N)-M_\theta(f,R_0\bigr)\}\\
&\quad \leq(N+1)\sup_{R\in\mathcal{R}}\left[M_\Theta(f,R)-M_\theta(f,R)\right].
\end{align*}
This is equivalent to
\begin{align*}
&\max\left\{M_\Theta\left(g,R^-\left(\tfrac12\right)\right)
-M_\theta\left(f,R^+\left(\tfrac12\right)\right),\,
M_\Theta\left(g,R^+\left(\tfrac12\right)\right)
-M_\theta\left(f,R^-\left(\tfrac12\right)\right)\right\}\\
&\quad\leq(N+1)\sup_{R\in\mathcal{R}}\left[M_\Theta(f,R)-M_\theta(f,R)\right],
\end{align*}
which, together with Theorem \ref{median BMO+}(i) and Lemma 
\ref{BMO+ cap BMO-=PBMO}(i), further implies that $g\in\mathrm{PBMO}$ and
\begin{align*}
\|g\|_\mathrm{PBMO}\sim\|g\|_{\mathrm{BMO}^+(\frac12)}+\|g\|_{\mathrm{BMO}^-(\frac12)}
\lesssim\sup_{R\in\mathcal{R}}\left[M_\Theta(f,R)-M_\theta(f,R)\right].
\end{align*}
Thus, $f\in\mathrm{PBMO}$ and
\begin{align*}
\|f\|_\mathrm{PBMO}\sim\|g\|_\mathrm{PBMO}
\lesssim\sup_{R\in\mathcal{R}}\left[M_\Theta(f,R)-M_\theta(f,R)\right].
\end{align*}
This completes the proof of the sufficiency of (i) and hence Lemma \ref{median PBMO}.
\end{proof}

Also analogous to Theorems \ref{Aq+ and median porous} and Theorem \ref{A1+ and weakly porous}
and the corresponding result \cite[Theorems 1.4 and 1.5]{pu(2507.21020)} in the Euclidean 
setting, we apply Lemma \ref{median PBMO} to present the following complete characterization 
of the Muckenhoupt $A_q$ distance weights  associated with $d_p$, where $q\in[1,\infty]$.

\begin{proposition}\label{Aq and median porous}
Let $q\in(1,\infty]$ and $E\subset\mathbb{R}^{n+1}$ be nonempty. 
Then the following statements are mutually equivalent.
\begin{enumerate}
\item[$\mathrm{(i)}$] $\ln d_p(\cdot,E)\in\mathrm{PBMO}$.

\item[$\mathrm{(ii)}$] There exists $\alpha\in(0,\infty)$ such that 
$d_p(\cdot,E)^{-\alpha}\in A_q$.

\item[$\mathrm{(iii)}$] $E$ is two-sided parabolic median porous.
\end{enumerate}
Similarly, the following assertions are mutually equivalent.
\begin{enumerate}
\item[$\mathrm{(iv)}$] $-\ln d_p(\cdot,E)\in\mathrm{PBLO}$.

\item[$\mathrm{(v)}$] There exists $\alpha\in(0,\infty)$ such that 
$d_p(\cdot,E)^{-\alpha}\in A_1$.

\item[$\mathrm{(vi)}$] $E$ is two-sided parabolic weakly porous.
\end{enumerate}
\end{proposition}

\begin{proof}
We only prove the equivalence between (i)--(iii) because that of (iv)--(vi) is 
completely similar. We first show the equivalence (i)$\iff$(ii). Indeed, by
Lemmas \ref{BMO+ cap BMO-=PBMO}(i), \ref{BMO+ and Aq+}, and \ref{Aq+ cap Aq-=A_q},
we obtain
\begin{align*}
\ln d_p(\cdot,E)\in\mathrm{PBMO}&\iff
\ln d_p(\cdot,E)\in\mathrm{BMO}^+\left(\tfrac12\right)
\cap\mathrm{BMO}^-\left(\tfrac12\right)\\
&\iff\mbox{there\ exists\ }\alpha\in(0,\infty)\mbox{\ such\ that\ }
d_p(\cdot,E)^{-\alpha}\in A_q^+\left(\tfrac12\right)\cap A_q^-\left(\tfrac12\right)\\
&\iff\mbox{there\ exists\ }\alpha\in(0,\infty)\mbox{\ such\ that\ }
d_p(\cdot,E)^{-\alpha}\in A_q.
\end{align*}
This completes the proof of the equivalence (i)$\iff$(ii). 

We then show the implication (i)$\implies$(iii). Let $\ln d_p(\cdot,E)\in
\mathrm{PBMO}$. Then $\ln d_p(\cdot,E)\in L_\mathrm{loc}^1$, and hence 
$|\overline{E}|=0$ and $d_p(\cdot,E)$ is positive almost everywhere. Moreover, fix 
$0<\theta<\sigma<\Theta<1$. Applying Lemmas \ref{median PBMO}(i) and 
\ref{median basic property}(v), we find that there exists a positive constant 
$K=K(n,p,\theta,\Theta,\|\ln d_p(\cdot,E)\|_\mathrm{PBMO})$, such that, 
for any $R\in\mathcal{R}$, 
\begin{align*}
\ln M_\Theta(d_p(\cdot,E),R)
&=M_\Theta(\ln d_p(\cdot,E),R)
\leq M_\theta(\ln d_p(\cdot,E),R)+K\\
&=\ln M_\theta(d_p(\cdot,E),R)+K,
\end{align*}
and hence
\begin{align}\label{20261211.1522}
M_\Theta(d_p(\cdot,E),R)\lesssim M_\theta(d_p(\cdot,E),R).
\end{align}
To proceed, if $R\cap E\neq\emptyset$, then Lemma \ref{lem:20261118.1644} together with
\eqref{20261211.1522} yields
\begin{align*}
\mathcal{L}_\sigma(E,R)\lesssim M_\Theta(d_p(\cdot,E),R)
\lesssim M_\theta(d_p(\cdot,E),R)\lesssim\mathcal{L}_\theta(E,R).
\end{align*}
Otherwise, $R\cap E=\emptyset$. In this case, 
$\mathcal{L}_\sigma(E,R)=\mathcal{L}_\theta(E,R)=l(R)$. In conclusion, 
$\mathcal{L}_\sigma(E,R)\lesssim\mathcal{L}_\theta(E,R)$. From this and the proven
conclusion that $|\overline{E}|=0$, we deduce that $E$ is two-sided parabolic median 
porous, and hence (iii) holds.

Finally, we prove the implication (iii)$\implies$(i). Suppose that $E$ is two-sided 
parabolic median porous. Then $|\overline{E}|=0$, and hence $\ln d_p(\cdot,E)\in
L_\mathrm{loc}^1$. Moreover, there exist $0<\theta<\Theta\leq1$ and $\delta\in(0,1)$
such that, for any $R\in\mathcal{R}$, 
$\mathcal{L}_\theta(E,R)\geq\delta\mathcal{L}_\Theta(E,R)$. Fix $\sigma,\tau\in(0,1)$
satisfying $\theta<\sigma<\tau<\Theta$. If $R\cap E\neq\emptyset$, then, by Lemma
\ref{lem:20261118.1644}, we find that
\begin{equation}\label{20261211.1546}
\begin{split}
M_\tau(d_p(\cdot,E),R)
&\lesssim\mathcal{L}_\tau(E,R)
\leq\mathcal{L}_\Theta(E,R)\\
&\leq\frac{1}{\delta}\mathcal{L}_\theta(E,R)
\lesssim M_\sigma(d_p(\cdot,E),R),
\end{split}
\end{equation}
Otherwise, $R\cap E=\emptyset$. In this case, Lemma \ref{lem:20261118.1644} yields 
$l(R)=\mathcal{L}_\frac{\theta}{2}(E,R)\lesssim M_\theta(d_p(\cdot,E),R)$.
Furthermore, from Lemma \ref{median basic property}(i), it follows that
\[
|R\cap\{d_p(\cdot,E)\leq M_\theta(d_p(\cdot,E),R)\}|\geq\theta|R|,
\] 
and hence the
set $R\cap\{d_p(\cdot,E)\leq M_\theta(d_p(\cdot,E),R)\}$ has positive measure.
These, together with the fact that $M_\tau(d_p(\cdot,E),R)\leq
\mathrm{ess\,sup}_Rd_p(\cdot,E)$, further imply that
\begin{align*}
M_\tau(d_p(\cdot,E),R)\leq\mathop\mathrm{ess\,sup}_Rd_p(\cdot,E)
\leq M_\theta(d_p(\cdot,E),R)+2l(R)
\lesssim M_\theta(d_p(\cdot,E),R).
\end{align*}
Combining this, \eqref{20261211.1546}, and Lemmas \ref{median basic property}(v)
and \ref{median PBMO}(i), we conclude that $\ln d_p(\cdot,E)\in\mathrm{PBMO}$, 
and hence (i) holds. This completes the proof of 
Proposition \ref{Aq and median porous}.
\end{proof}

Using Corollary \ref{parabolic median porous time lag independent},
Lemma \ref{BMO+ cap BMO-=PBMO}, and Theorem \ref{median BMO+}, we are ready to show 
Proposition \ref{one-sided meidan porous and median porous}.

\begin{proof}[Proof of Proposition \ref{one-sided meidan porous and median porous}]
If $E=\emptyset$, then both (i) and (ii) obviously hold. We may assume that 
$E\neq\emptyset$ without loss of generality. By Corollary 
\ref{parabolic median porous time lag independent}, we may assume that 
$\gamma\in(0,1)$. From Proposition \ref{Aq and median porous}, 
Lemma \ref{BMO+ cap BMO-=PBMO}(i), and Theorem \ref{Aq+ and median porous}, 
we deduce that
\begin{align*}
&E\mbox{\ is\ two-sided\ parabolic\ median\ porous}\\
&\quad\iff-\ln d_p(\cdot,E)\in\mathrm{PBMO}\\
&\quad\iff-\ln d_p(\cdot,E)\in\mathrm{BMO}^+(\gamma)\cap\mathrm{BMO}^-(\gamma)\\
&\quad\iff E\mbox{\ is\ $\gamma$-forward-in-time\ and\ $\gamma$-back-in-time\ 
parabolic\ median porous}.
\end{align*}
Similarly, by Proposition \ref{Aq and median porous}, 
Lemma \ref{BMO+ cap BMO-=PBMO}(ii), and Theorem \ref{A1+ and weakly porous}, 
we find that
\begin{align*}
&E\mbox{\ is\ two-sided\ parabolic\ weakly\ porous}\\
&\quad\iff-\ln d_p(\cdot,E)\in\mathrm{PBLO}\\
&\quad\iff-\ln d_p(\cdot,E)\in\mathrm{BLO}^+(\gamma)\cap\mathrm{BLO}^-(\gamma)\\
&\quad\iff E\mbox{\ is\ $\gamma$-forward-in-time\ and\ $\gamma$-back-in-time\ 
parabolic\ weakly porous}.
\end{align*}
This completes the proof of 
Proposition \ref{one-sided meidan porous and median porous}.
\end{proof}

We summarize the relationship between one-sided parabolic median/weakly porosity and 
their two-sided counterparts (see Figure \ref{fig:20261126.0937}).

\begin{figure}[H]
\centering
\resizebox{0.96\linewidth}{!}{%
\begin{tikzpicture}[
>=stealth,
statement/.style={
align=center,
text width=4.7cm,
inner sep=3pt,
font=\small
},
reason/.style={
align=center,
font=\footnotesize,
inner sep=3pt
},
equivalence/.style={<->,semithick}
]

\node[statement] (M1) at (-4,0) {$E$ is two-sided\\parabolic median porous};

\node[statement] (M2) at (4,0) {There exists $\alpha>0$ such that\\
$d_p(\cdot,E)^{-\alpha}\in A_q$};

\node[statement] (M3) at (-4,-3) {$E$ is both\\$\gamma$-forward-in-time and\\
$\gamma$-back-in-time\\parabolic median porous};

\node[statement] (M4) at (4,-3) {There exists $\alpha>0$ such that\\[2pt]
$d_p(\cdot,E)^{-\alpha}\in A_q^+(\gamma)\cap A_q^-(\gamma)$};

\draw[equivalence] (M1.east) -- (M2.west) node[midway,above,reason]
{Proposition \ref{Aq and median porous}};

\draw[equivalence] (M1.south) -- (M3.north) node[midway,right,reason]
{Proposition\\ \ref{one-sided meidan porous and median porous}(i)};

\draw[equivalence] (M2.south) -- (M4.north) node[midway,left,reason]
{Lemma \ref{Aq+ cap Aq-=A_q}};

\draw[equivalence] (M3.east) -- (M4.west) node[midway,above,reason]
{Theorem \ref{Aq+ and median porous}\\$\gamma\in(0,1)$};

\end{tikzpicture}%
}
\par\medskip
{\textbf{(a) Parabolic median porosity: $\boldsymbol{q\in(1,\infty]}$.}
\par}

\vspace{1cm}

\resizebox{0.96\linewidth}{!}{%
\begin{tikzpicture}[
>=stealth,
statement/.style={
align=center,
text width=4.7cm,
inner sep=3pt,
font=\small
},
reason/.style={
align=center,
font=\footnotesize,
inner sep=3pt
},
equivalence/.style={<->,semithick}
]

\node[statement] (M1) at (-4,0) {$E$ is two-sided\\parabolic weakly porous};

\node[statement] (M2) at (4,0) {There exists $\alpha>0$ such that\\
$d_p(\cdot,E)^{-\alpha}\in A_1$};

\node[statement] (M3) at (-4,-3) {$E$ is both\\$\gamma$-forward-in-time and\\
$\gamma$-back-in-time\\parabolic weakly porous};

\node[statement] (M4) at (4,-3) {There exists $\alpha>0$ such that\\[2pt]
$d_p(\cdot,E)^{-\alpha}\in A_1^+(\gamma)\cap A_1^-(\gamma)$};

\draw[equivalence] (M1.east) -- (M2.west) node[midway,above,reason]
{Proposition \ref{Aq and median porous}};

\draw[equivalence] (M1.south) -- (M3.north) node[midway,right,reason]
{Proposition\\ \ref{one-sided meidan porous and median porous}(ii)};

\draw[equivalence] (M2.south) -- (M4.north) node[midway,left,reason]
{Lemma \ref{Aq+ cap Aq-=A_q}};

\draw[equivalence] (M3.east) -- (M4.west) node[midway,above,reason]
{Theorem \ref{A1+ and weakly porous}\\$\gamma\in(0,1)$};

\end{tikzpicture}%
}
\par\medskip
{\textbf{(b) Parabolic weak porosity: $\boldsymbol{q=1}$.}
\par}
\caption{Schematic diagram of the relationship between two-sided parabolic median/weak
porosity and $\gamma$-forward-in-time and $\gamma$-back-in-time parabolic 
median/weak porosity.}
\label{fig:20261126.0937}
\end{figure}

At the end of this section, we construct three examples. Before that, we first recall 
the concepts of one-dimensional one-sided Muckenhoupt classes and one-sided 
median/weak porosity. Let $q\in[1,\infty]$. Recall that the \emph{one-sided Mucenhoupt 
class $A_q^+(\mathbb{R})$} on $\mathbb{R}$ is defined to be the set of all nonnegative 
locally integrable functions $w$ on $\mathbb{R}$ which are positive almost everywhere 
and satisfy
\begin{align}\label{20261127.1418}
[w]_{A_q^+(\mathbb{R})}=
\begin{cases}
\displaystyle
\sup_{I\in\mathcal{I}}\frac{1}{|I^-|}\int_{I^-}w
\left[\mathop\mathrm{ess\,inf}_{I^+}w\right]^{-1}<\infty,&\mathrm{if}\ q=1,\\
\displaystyle
\sup_{I\in\mathcal{I}}\frac{1}{|I^-|}\int_{I^-}w
\left[\frac{1}{|I^+|}\int_{I^+}w^\frac{1}{1-q}\right]^{q-1}<\infty,
&\mathrm{if}\ q\in(1,\infty),\\
\displaystyle
\sup_{I\in\mathcal{I}}\frac{1}{|I^-|}\int_{I^-}w
\exp\left\{\frac{1}{|I^+|}\int_{I^+}\ln\frac1w\right\}<\infty, &\mathrm{if}\ q=\infty.
\end{cases}
\end{align}
Here, and thereafter, let $\mathcal{I}$ denote the set of all bounded half-open
intervals in $\mathbb{R}$ and, for any $I=[a,b)\in\mathcal{I}$, let
$I^-=[a,\frac{a+b}{2})$ and $I^+=[\frac{a+b}{2},b)$. If condition 
\eqref{20261127.1418} holds with $I^-$ and $I^+$ interchanged, 
then $w\in A_q^-(\mathbb{R})$ (the other \emph{one-sided Muckenhoupt class} on 
$\mathbb{R}$). To recall the one-dimensional porosity, we begin by recalling 
the one-dimensional counterpart of Definition \ref{L theta(E,R)}. Let 
$\theta\in(0,1]$, $F\subset\mathbb{R}$, and $I\in\mathcal{I}$. Define
$\Lambda_\theta(F,I)$ to be the supremum of all $\ell\in(0,\infty)$ for which
there exist $N\in\mathbb{N}$ and a sequence $\{I_j\}_{j\in\mathbb{N}\cap[1,N]}$ of
half-open subintervals of $I$ satisfying
\begin{enumerate}
\item[$\mathrm{(i)}$] $\{I_j\}_{j\in\mathbb{N}\cap[1,N]}$ are pairwise disjoint and, 
for any $j\in\mathbb{N}\cap[1,N]$, $I_j\cap F=\emptyset$;

\item[$\mathrm{(ii)}$] for any $j\in\mathbb{N}\cap[1,N]$, $|I_j|\geq\ell$;

\item[$\mathrm{(iii)}$] $\sum_{j=1}^N|I_j|\geq(1-\theta)|I|$.
\end{enumerate}
If no such $\ell$ exists, then $\Lambda_\theta(F,I)=0$. Using the notation 
$\Lambda_\theta(F,I)$, we recall the notions of one-dimensional one-sided median/weak 
porosity introduced by Goksan and Uriarte-Tuero \cite[Definition 
2.9]{gu(arXiv:2607.01167)} as follows. A subset $F\subset\mathbb{R}$ said to be
\emph{right median porous} if there exist $0<\theta<\Theta\leq1$ and $\delta\in(0,1)$ 
such that, for any $I\in\mathcal{I}$, there exist $N\in\mathbb{N}$ and a sequence 
$\{I_j\}_{j\in\mathbb{N}\cap[1,N]}$ of half-open subintervals of $I^-$ satisfying
\begin{enumerate}
\item[$\mathrm{(a)}$] $\{I_j\}_{j\in\mathbb{N}\cap[1,N]}$ are pairwise disjoint and, 
for any $j\in\mathbb{N}\cap[1,N]$, $I_j\cap F=\emptyset$;

\item[$\mathrm{(b)}$] for any $j\in\mathbb{N}\cap[1,N]$, 
$|I_j|\geq\delta\Lambda_\theta(F,I^+)$;

\item[$\mathrm{(c)}$] $\sum_{j=1}^N|I_j|\geq(1-\theta)|I^-|$.
\end{enumerate}
In particular, if $\Theta=1$, then $F$ is said to be \emph{right weakly porous}. 
If (a)--(c) hold with $I^-$ and $I^+$ interchanged, then we obtain the definitions 
of left median/weak porosity. From \cite[Lemma 2.10]{gu(arXiv:2607.01167)}, we deduce
that a subset $F\subset\mathbb{R}$ is right median porous if and only if 
$|\overline{F}|=0$ and there exist $0<\theta<\Theta\leq1$ and $\delta\in(0,1)$ such 
that, for any $I\in\mathcal{I}$, $\Lambda_\theta(F,I^-)\geq
\delta\Lambda_\Theta(F,I^+)$. Particularly, $F$ is right weakly porous 
if and only if $|\overline{F}|=0$ and there exist $\theta,\delta\in(0,1)$ such that, 
for any $I\in\mathcal{I}$, $\Lambda_\theta(F,I^-)\geq\delta\Lambda_1(F,I^+))$. It was 
shown by Aimar, G\'omez, G\'omez Vargas, and Mart\'in-Reyes 
\cite[Theorem 4.5]{aggm(jfa-2025)} that a nonempty subset $F\subset\mathbb{R}$ is
right weakly porous if and only if $\mathrm{dist}(\cdot,F)^{-\alpha}\in 
A_1^+(\mathbb{R})$ for some $\alpha\in(0,\infty)$. Furthermore, it was proved by Goksan 
and Uriarte-Tuero \cite[Theorem  1.4]{gu(arXiv:2607.01167)} that, for any given 
$q\in(1,\infty]$, $F$ is right median porous if and only if 
$\mathrm{dist}(\cdot,F)^{-\alpha}\in A_q^+(\mathbb{R})$ for some $\alpha\in(0,\infty)$.

The right [resp. left] median/weak porosity can be regarded as the one-dimensional 
counterpart of the $\gamma$-forward-in-time [resp. $\gamma$-back-in-time] parabolic 
median/weak porosity, and we have the following relationship between them. 

\begin{lemma}\label{one-sided porous and parabolic porous}
Let $\gamma\in[0,1)$, $F\subset\mathbb{R}$, and $E=\mathbb{R}^n\times F
\subset\mathbb{R}^{n+1}$. Then $F$ is right [resp. left] median porous if and
only if $E$ is $\gamma$-forward-in-time [resp. $\gamma$-back-in-time] parabolic 
median porous. Moreover, $F$ is right [resp. left] weakly porous if and only if $E$ is 
$\gamma$-forward-in-time [resp. $\gamma$-back-in-time] parabolic weakly porous.
\end{lemma}

\begin{proof}
By Corollary \ref{parabolic median porous time lag independent}, we may assume that 
$\gamma\in(0,1)$. Observe that, for any $(x,t)\in\mathbb{R}^{n+1}$, 
\begin{align*}
d_p((x,t),E)=\mathrm{dist}(t,F)^\frac1p.
\end{align*}
This, together with \cite[Theorem 1.4]{gu(arXiv:2607.01167)} and Theorem 
\ref{Aq+ and median porous}, further implies that
\begin{align*}
\mbox{F\ is\ right\ median\ porous}&\iff\mbox{\ there\ exists\ }
\alpha\in(0,\infty)\mbox{\ such\ that\ }\mathrm{dist}(t,F)^{-\frac{\alpha}{p}}\in
A_2^+(\mathbb{R})\\
&\iff\mbox{\ there\ exists\ }\alpha\in(0,\infty)\mbox{\ such\ that\ }
d_p((x,t),E)^{-\alpha}\in A_2^+(\gamma)\\
&\iff\mbox{E\ is\ $\gamma$-forward-in-time parabolic median\ porous}.
\end{align*}
Using a similar argument with \cite[Theorem 1.4]{gu(arXiv:2607.01167)} and Theorem 
\ref{Aq+ and median porous} be replaced, respectively, by \cite[Theorem 
1.3]{gu(arXiv:2607.01167)} and Theorem \ref{A1+ and weakly porous}, we find that
$F$ is right weakly porous if and only if $E$ is $\gamma$-forward-in-time parabolic 
weakly porous. This completes the proof of 
Lemma \ref{one-sided porous and parabolic porous}.
\end{proof}

Next we present the above-mentioned three examples. The first example concerns a 
set that is $\gamma$-forward-in-time parabolic weakly porous but not
$\gamma$-back-in-time parabolic median porous, the second concerns a set that is
two-sided parabolic median porous but not $\gamma$-forward-in-time parabolic weakly 
porous, and the third concerns a set that is $\gamma$-forward-in-time parabolic median 
porous but not $\gamma$-forward-in-time parabolic weakly porous.

\begin{figure}[H]
\centering
\begin{tikzpicture}[x=1cm,y=0.62cm,>=stealth,font=\small,scale=1.5]
\draw[->] (-0.2,0)--(5.5,0) node[right] {$x$};
\draw[->] (0,-0.2)--(0,4) node[above] {$t$};
\foreach \k in {0,1,2,3}{\draw (-0.1,\k)--(0.1,\k);
\node[left] at (-0.2,\k) {$\k$};}
\foreach \k in {0,...,3}{\draw[blue,thick] (0.2,\k)--(5,\k);}
\node[blue,align=left,anchor=west] at (6,1.5) 
{$E=\mathbb R^n\times\mathbb{Z}_+$};
\node at (2.6,3.5) {$\vdots$};
\end{tikzpicture}
\caption{Schematic diagram of $E=\mathbb{R}^n\times\mathbb{Z}_+$.}
\label{fig:20261126.1822}
\end{figure}
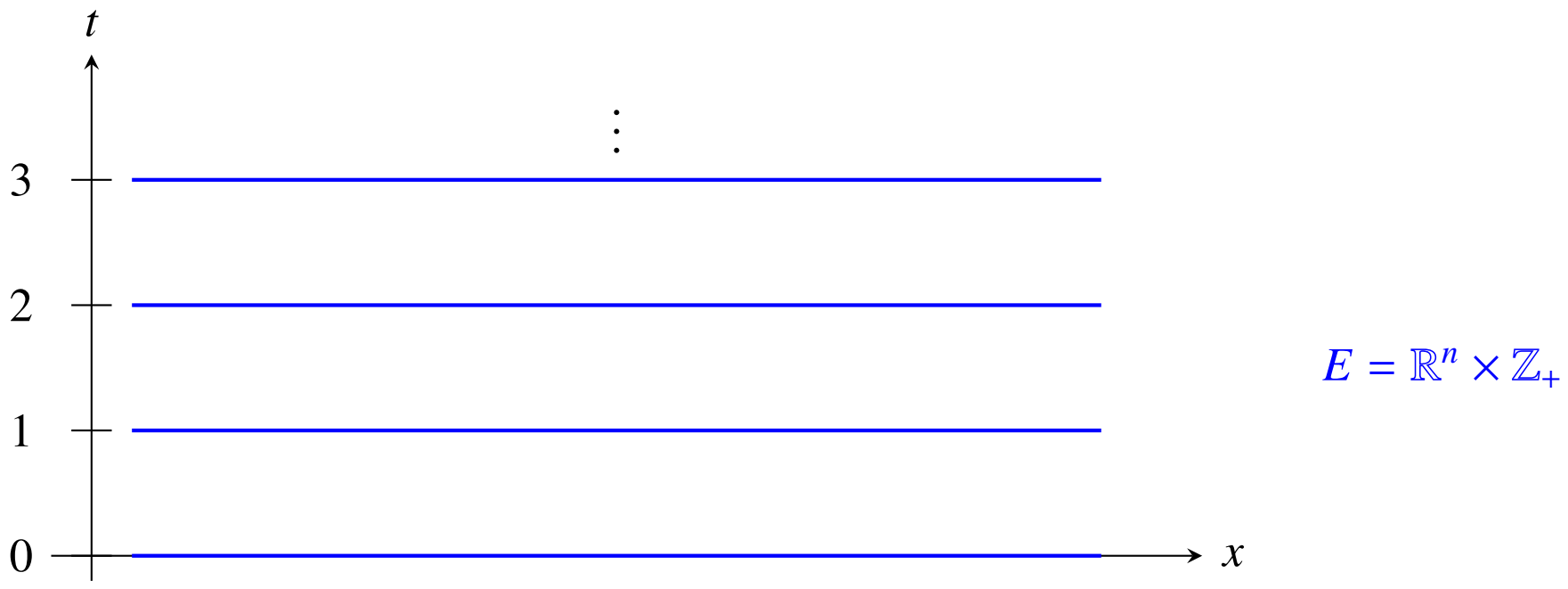

\begin{example}\label{porous example 1}
Let $E=\mathbb{R}^n\times\mathbb{Z}_+$ (see Figure \ref{fig:20261126.1822}). From
\cite[Example 5.5]{gu(arXiv:2607.01167)} and Lemma 
\ref{one-sided porous and parabolic porous}, we infer that, for any $\gamma\in[0,1)$, 
$E$ is $\gamma$-forward-in-time weakly porous but not 
$\gamma$-back-in-time weakly porous.
\end{example}

\begin{figure}[H]
\centering
\begin{tikzpicture}[x=1cm,y=0.62cm,>=stealth,font=\small,scale=1.2]
\draw[->] (-0.2,0)--(5.5,0) node[right] {$x$};
\draw[->] (0,-3.5)--(0,3.5) node[above] {$t$};
\draw[blue,thick] (0.2,0)--(5,0);
\foreach \k in {1,...,9}{\pgfmathsetmacro{\lev}{sqrt(\k)}\draw[blue,thick] 
(0.2,\lev)--(5,\lev); \draw[blue,thick] (0.2,-\lev)--(5,-\lev);}
\foreach \k in {-3,-2,-1,0,1,2,3}{\draw (-0.1,\k)--(0.1,\k);
\node[left] at (-0.2,\k) {$\k$};}
\node[blue,align=left,anchor=west] at (6,0) 
{$E=\mathbb R^n\times(\{\pm k^\eta:k\in\mathbb{N}\}\cup\{0\})$};
\node at (2.6,3.6) {$\vdots$};
\node at (2.6,-3.3) {$\vdots$};
\end{tikzpicture}
\caption{Schematic diagram of $E=\mathbb{R}^n\times
(\{\pm k^\eta:k\in\mathbb{N}\}\cup\{0\})$.}
\label{fig:20261127.2150}
\end{figure}
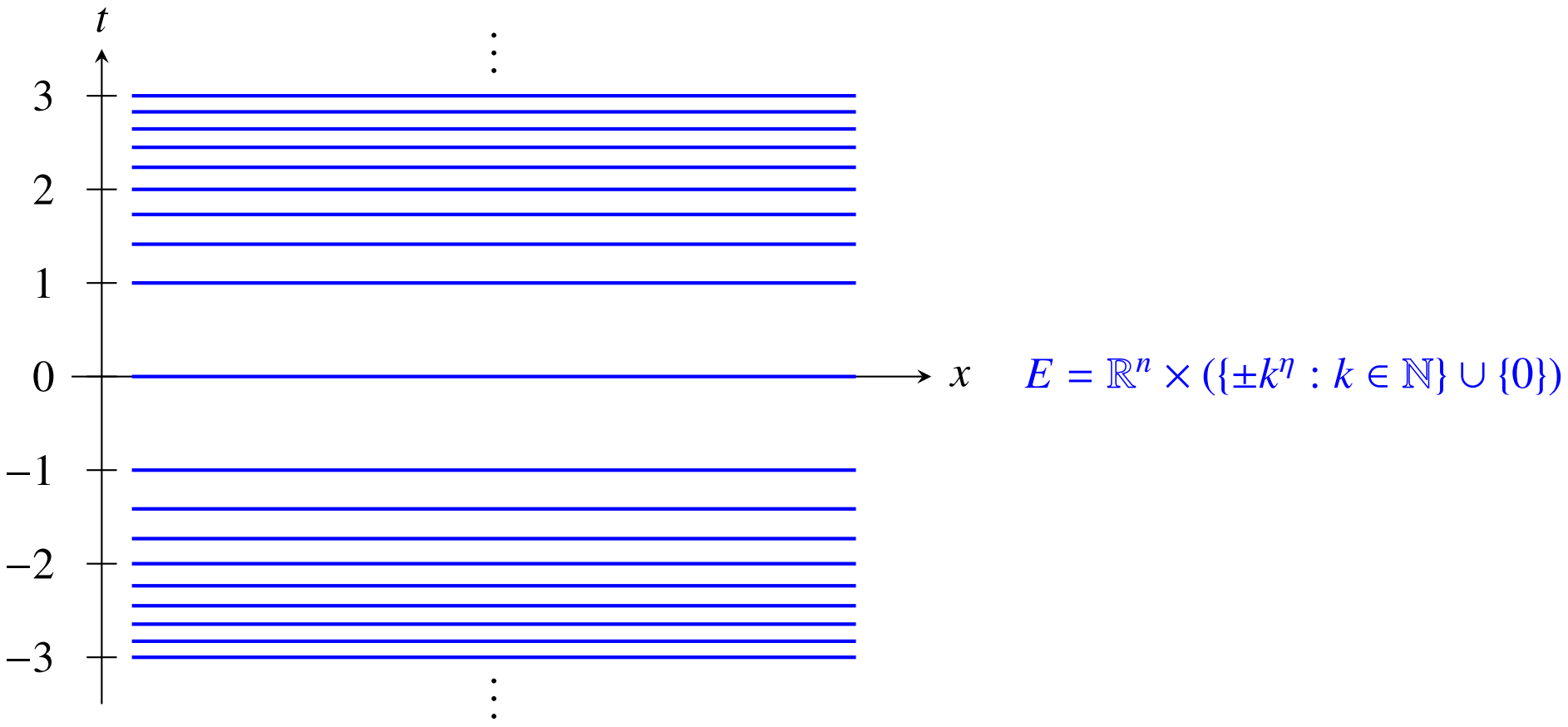

\begin{example}\label{porous example 2}
Let $\eta\in(0,1)$ and $E=\mathbb{R}^n\times(\{\pm k^\eta:k\in\mathbb{N}\}\cup\{0\})$ 
(see Figure \ref{fig:20261127.2150}). Applying \cite[Example 
5.6]{gu(arXiv:2607.01167)} and Lemma \ref{one-sided porous and parabolic porous},
we find that $E$ is parabolic median porous but not parabolic weakly porous. This, 
together with Proposition \ref{one-sided meidan porous and median porous} and the fact
that $E$ is symmetric with respect to the temporal variable, further implies that $E$ 
is two-sided parabolic median porous but neither $\gamma$-forward-in-time nor
$\gamma$-back-in-time parabolic weakly porous for any $\gamma\in[0,1)$.
\end{example}

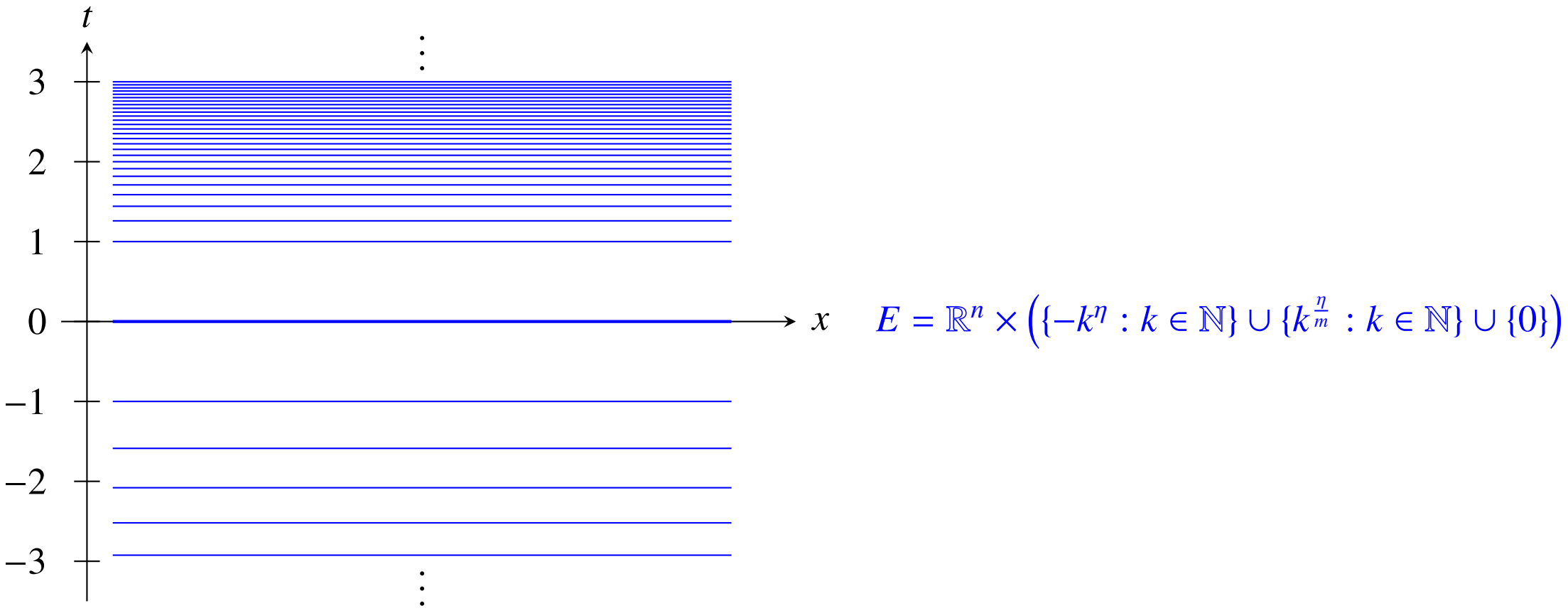
\begin{figure}[H]
\centering
\begin{tikzpicture}[x=1cm,y=0.62cm,>=stealth,font=\small,scale=1.2]
\draw[->] (-0.2,0)--(5.5,0) node[right] {$x$};
\draw[->] (0,-3.5)--(0,3.5) node[above] {$t$};
\draw[blue,thick] (0.2,0)--(5,0);
\foreach \k in {1,...,27}{\pgfmathsetmacro{\lev}{pow(\k,1/3)}
\draw[blue] (0.2,\lev)--(5,\lev);}
\foreach \k in {1,...,5}{\pgfmathsetmacro{\lev}{pow(\k,2/3)}
\draw[blue] (0.2,-\lev)--(5,-\lev);}
\foreach \k in {-3,-2,-1,0,1,2,3}{\draw (-0.1,\k)--(0.1,\k);
\node[left] at (-0.2,\k) {$\k$};}
\node[align=left,anchor=west,blue] at (6,0) 
{$E=\mathbb{R}^n\times\left(\{-k^\eta:k\in\mathbb{N}\}\cup
\{k^\frac{\eta}{m}:k\in\mathbb{N}\}\cup\{0\}\right)$};
\node at (2.6,3.5) {$\vdots$};
\node at (2.6,-3.2) {$\vdots$};
\end{tikzpicture}
\caption{Schematic diagram of $E=\mathbb{R}^n\times(\{-k^\eta:k\in\mathbb{N}\}\cup
\{k^\frac{\eta}{m}:k\in\mathbb{N}\}\cup\{0\})$ .}
\label{fig:20261127.2226}
\end{figure}

\begin{example}\label{porous example 3}
Let $\eta\in(0,1)$, $m\in\mathbb{N}\cap[2,\infty)$, and 
$E=\mathbb{R}^n\times(\{-k^\eta:k\in\mathbb{N}\}\cup
\{k^\frac{\eta}{m}:k\in\mathbb{N}\}\cup\{0\})$ (see Figure \ref{fig:20261127.2226}). 
From \cite[Example 5.7]{gu(arXiv:2607.01167)} and Lemma 
\ref{one-sided porous and parabolic porous}, it follows that, for any 
$\gamma\in[0,1)$, $E$ is $\gamma$-forward-in-time parabolic median porous but neither 
$\gamma$-forward-in-time parabolic weakly porous nor $\gamma$-back-in-time parabolic
median porous.
\end{example}

\section{Parabolic Muckenhoupt Exponents and Proof of Theorem \ref{A_q sharp parabolic M exponent}}
\label{section4}

In this section, we first introduce the parabolic Muckenhoupt exponent 
$\mathrm{Mu}_q^{\gamma\pm}(E)$ with time lag. Then we prove Theorem 
\ref{A_q sharp parabolic M exponent}. 
In what follows, for any nonempty subset $E\subset\mathbb{R}^{n+1}$ and for any 
$\delta\in(0,\infty)$, denote the \emph{parabolic $\delta$-neighborhood 
$E_\delta$ of $E$} by setting
\begin{align*}
E_\delta=\bigl\{(x,t)\in\mathbb{R}^{n+1}:d_p((x,t),E)<\delta\bigr\}.
\end{align*}

\begin{definition}\label{parabolic M exponent}
Let $\gamma\in[0,1)$, $q\in(1,\infty)$,
and $E\subset\mathbb{R}^{n+1}$ be a nonempty set.
\begin{enumerate}
\item[$\mathrm{(i)}$] The \emph{parabolic $1$-Muckenhoupt exponent
$\mathrm{Mu}_1^{\gamma+}(E)$ with time lag $\gamma$ of $E$}
is defined to be the supremum of all $\alpha\in[0,\infty)$ such that there exists a
positive constant $C$, which may depend on $\alpha$, satisfying,
for any $R\in\mathcal{R}$ and $\delta\in(0,\mathcal{L}_1(E,R^+(\gamma)))$,
\begin{align*}
\frac{|R^-(\gamma)\cap E_\delta|}{|R^-(\gamma)|}\leq
C\left[\frac{\delta}{\mathcal{L}_1\bigl(E,R^+(\gamma)\bigr)}\right]^\alpha.
\end{align*}
If $\mathcal{L}_1(E,R^+(\gamma))=0$ for some $R\in\mathcal{R}$, then
$\mathrm{Mu}_1^{\gamma+}(E)=0$.

\item[$\mathrm{(ii)}$] The \emph{parabolic $q$-Muckenhoupt exponent
$\mathrm{Mu}_q^{\gamma+}(E)$ with time lag $\gamma$ of $E$}
is defined to be the supremum of all $\alpha\in[0,\infty)$ such that there exist
a positive constant $C$ and $\theta\in(0,1)$, which may depend on $\alpha$,
satisfying, for any $R\in\mathcal{R}$,
\begin{align}\label{20261117.1833}
\frac{|R^-(\gamma)\cap E_\delta|}{|R^-(\gamma)|}\leq
C\left[\frac{\delta}{\mathcal{L}_\theta\bigl(E,R^+(\gamma)\bigr)}\right]^\alpha\mbox{\ for\
any\ }\delta\in\left(0,\mathcal{L}_\theta\bigl(E,R^+(\gamma)\bigr)\right)
\end{align}
and
\begin{align}\label{20261117.1839}
\frac{|R^{++}(\gamma)\setminus E_\delta|}{|R^{++}(\gamma)|}\leq
C\left[\frac{\mathcal{L}_\theta\bigl(E,R^+(\gamma)\bigr)}{\delta}\right]^\frac{\alpha}{q-1}
\mbox{\ for\ any\ }
\delta\in\left(\mathcal{L}_\theta\left(E,R^+(\gamma)\right),l(R)\right).
\end{align}
If $\mathcal{L}_\theta(E,R^+(\gamma))=0$ for some $R\in\mathcal{R}$ and
$\theta\in(0,1)$, then $\mathrm{Mu}_q^{\gamma+}(E)=0$.

\item[$\mathrm{(iii)}$] The \emph{parabolic $\infty$-Muckenhoupt exponent
$\mathrm{Mu}_\infty^{\gamma+}(E)$ with time lag $\gamma$ of $E$}
is defined to be the supremum of all $\alpha\in[0,\infty)$ such that there exist
a positive constant $C$ and $\theta\in(0,1)$, which may depend on $\alpha$,
satisfying, for any $R\in\mathcal{R}$, \eqref{20261117.1833} holds. If
$\mathcal{L}_\theta(E,R^+(\gamma))=0$ for some $R\in\mathcal{R}$ and
$\theta\in(0,1)$, then $\mathrm{Mu}_\infty^{\gamma+}(E)=0$.
\end{enumerate}
\end{definition}

If we reverse the time axis in Definition \ref{parabolic M exponent}, then we 
correspondingly obtain the definitions of the \emph{parabolic Muckenhoupt exponent}
$\mathrm{Mu}_1^{\gamma-}(E)$, $\mathrm{Mu}_q^{\gamma-}(E)$, and
$\mathrm{Mu}_\infty^{\gamma-}(E)$ \emph{with time lag $\gamma$}, where 
$q\in(1,\infty)$. Moreover, in analogy with the classical Muckenhoupt exponent 
introduced by Anderson et al. \cite[Definition 6.1]{almv(jfa-2024)} and Pasquariello 
and Uriarte-Tuero \cite[Definition 8.6]{pu(2507.21020)} in the Euclidean setting, if 
we replace each $R^-(\gamma),R^+(\gamma)$, and $R^{++}(\gamma)$ by $R$, then we 
correspondingly obtain the definitions of the \emph{two-sided parabolic Muckenhoupt 
exponent} $\mathrm{Mu}_1(E)$, $\mathrm{Mu}_q(E)$, and $\mathrm{Mu}_\infty(E)$,
where $q\in(1,\infty)$.

Before proving Theorem \ref{A_q sharp parabolic M exponent}, we first give the 
following characterization of $\mathrm{Mu}_q^{\gamma+}(E)$.

\begin{lemma}\label{lem:20261213.1626}
Let $\gamma\in(0,1)$ and $q\in[1,\infty]$, and $E\subset\mathbb{R}^{n+1}$ be a 
nonempty set. Then
\begin{align*}
\mathrm{Mu}_q^{\gamma+}(E)=\sup\bigl\{\alpha\in[0,\infty):
d_p(\cdot,E)^{-\alpha}\in A_q^+(\gamma)\bigr\}.
\end{align*}
\end{lemma}

\begin{proof}
Suppose that $\alpha\in(0,\infty)$ such that $d_p(\cdot,E)^{-\alpha}\in A_q^+(\gamma)$.
To show that $\alpha\leq\mathrm{Mu}_q^{\gamma+}(E)$, 
we consider the following three cases for $q$.

\emph{Case 1}: $q=1$. In this case, applying Lemma \ref{lem:20261118.1644},
we find that, for any $R\in\mathcal{R}$ and 
$\delta\in(0,\mathcal{L}_1(E,R^+(\gamma)))$,
\begin{align*}
\frac{|R^-(\gamma)\cap E_\delta|}{|R^-(\gamma)|}&\leq\delta^\alpha
\fint_{R^-(\gamma)}d_p(\cdot,E)^{-\alpha}\leq
\left[d_p(\cdot,E)^{-\alpha}\right]_{A_1^+(\gamma)}\delta^\alpha
\mathop\mathrm{ess\,sup}_{R^+(\gamma)}d_p(\cdot,E)^{-\alpha}\\
&\lesssim\left[\frac{\delta}{\mathcal{L}_1\bigl(E,R^+(\gamma)\bigr)}\right]^\alpha,
\end{align*}
where the implicit positive constant is independent of $R$. Therefore,
$\alpha\leq\mathrm{Mu}_\infty^{\gamma+}(E)$.

\emph{Case 2}: $q\in(1,\infty)$. In this case, choose $0<\theta<\Theta<1$. From Lemmas
\ref{median basic property}(i) and \ref{lem:20261118.1644}, we infer that,
for any $a\in(0,\infty)$ and $R\in\mathcal{R}$,
\begin{align*}
\fint_{R^+(\gamma)}d_p(\cdot,E)^a
&\geq\frac{|R^+(\gamma)\cap
\{d_p(\cdot,E)\geq M_\Theta\bigl(d_p(\cdot,E),R^+(\gamma)\bigr)\}|}{|R^+(\gamma)|}
M_\Theta\bigl(d_p(\cdot,E),R^+(\gamma)\bigr)^a\\
&\gtrsim\mathcal{L}_\theta\bigl(E,R^+(\gamma)\bigr)^a,
\end{align*}
where the implicit positive constant is independent of $R$.
This further implies that, for any $R\in\mathcal{R}$,
\begin{align*}
\fint_{R^-(\gamma)}d_p(\cdot,E)^{-\alpha}\leq
\left[d_p(\cdot,E)^{-\alpha}\right]_{A_q^+(\gamma)}
\left[\fint_{R^+(\gamma)}d_p(\cdot,E)^\frac{\alpha}{q-1}\right]^{1-q}
\lesssim\mathcal{L}_\theta\bigl(E,R^+(\gamma)\bigr)^{-\alpha}.
\end{align*}
Therefore, for any $R\in\mathcal{R}$ 
and $\delta\in(0,\mathcal{L}_\theta(E,R^+(\gamma)))$,
\begin{align}\label{20261213.2139}
\frac{|R^-(\gamma)\cap E_\delta|}{|R^-(\gamma)|}\leq
\delta^\alpha\fint_{R^-(\gamma)}d_p(\cdot,E)^{-\alpha}
\lesssim\left[\frac{\mathcal{L}_\theta\bigl(E,R^+(\gamma)\bigr)}{\delta}\right]^\alpha,
\end{align}
where the implicit positive constant is independent of $R$. Moreover, 
if $\mathcal{L}_\theta(E,R^+(\gamma))<l(R)$, then $R^+(\gamma)\cap E\neq\emptyset$.
In this case, by Lemmas \ref{median basic property}(i) and \ref{lem:20261118.1644}, we 
obtain, for any $a\in(0,\infty)$ and $R\in\mathcal{R}$,
\begin{align*}
\fint_{R^+(\gamma)}d_p(\cdot,E)^{-a}&\geq\frac{|R^+(\gamma)\cap
\{d_p(\cdot,E)\leq M_\theta(d_p(\cdot,E),R^+(\gamma))\}|}{|R^+(\gamma)|}
M_\theta\bigl(d_p(\cdot,E),R^+(\gamma)\bigr)^{-a}\\
&\gtrsim\mathcal{L}_\theta\left(E,R^+(\gamma)\right)^{-a},
\end{align*}
where the implicit positive constant is independent of $R$.
This further implies that, for any $R\in\mathcal{R}$,
\begin{align*}
\fint_{R^{++}(\gamma)}d_p(\cdot,E)^\frac{\alpha}{q-1}\leq
\left[d_p(\cdot,E)^{-\alpha}\right]_{A_q^+(\gamma)}^\frac{1}{q-1}
\left[\fint_{R^+(\gamma)}d_p(\cdot,E)^{-\alpha}\right]^\frac{1}{1-q}
\lesssim\mathcal{L}_\theta\bigl(E,R^+(\gamma)\bigr)^\frac{\alpha}{q-1}.
\end{align*}
Thus, for any $R\in\mathcal{R}$ and 
$\delta\in(\mathcal{L}_\theta(E,R^+(\gamma)),l(R))$,
\begin{align*}
\frac{|R^{++}(\gamma)\setminus E_\delta|}{|R^{++}(\gamma)|}
\leq\frac{1}{\delta^\frac{\alpha}{q-1}}
\fint_{R^{++}(\gamma)}d_p(\cdot,E)^\frac{\alpha}{q-1}
\lesssim\left[\frac{\mathcal{L}_\theta\bigl(E.R^+(\gamma)\bigr)}{\delta}\right]
^\frac{\alpha}{q-1}.
\end{align*}
Combining this and \eqref{20261213.2139}, we conclude that 
$\alpha\leq\mathrm{Mu}_q^{\gamma+}(E)$. 

\emph{Case 3}: $q=\infty$. In this case, note that 
$A_\infty^+(\gamma)=\bigcup_{r\in[1,\infty)}A_r^+(\gamma)$
(see \cite[Theorem 1.2 (ii)]{kyy(arXiv:2608.13307)}). Thus, there exists
$r\in(1,\infty)$ such that $d_p(\cdot,E)^{-\alpha}\in A_r^+(\gamma)$. By this and
\eqref{20261213.2139}, we obtain $\alpha\leq\mathrm{Mu}_\infty^{\gamma+}(E)$.

In conclusion, $\alpha\leq\mathrm{Mu}_\infty^{\gamma+}(E)$. Taking the supremum over 
all $\alpha$, we find that
\begin{align*}
\sup\left\{\alpha\in[0,\infty):
d_p(\cdot,E)^{-\alpha}\in A_q^+(\gamma)\right\}\leq\mathrm{Mu}_q^{\gamma+}(E).
\end{align*}
Conversely, if $\mathrm{Mu}_q^{\gamma+}(E)=0$, then obviously
\begin{align}\label{20261213.2155}
\mathrm{Mu}_q^{\gamma+}(E)\leq\sup\left\{\alpha\in[0,\infty):
d_p(\cdot,E)^{-\alpha}\in A_q^+(\gamma)\right\}.
\end{align}
Otherwise, $\mathrm{Mu}_q^{\gamma+}(E)\in(0,\infty)$. Let $\alpha\in(0,\infty)$ satisfy
the corresponding condition in Definition \ref{parabolic M exponent} and let
$\beta\in(0,\alpha)$ and $R\in\mathcal{R}$. We first assume that 
$d_p(E,R^-(\gamma))\leq 8l(R)$, which further implies that, for 
any $(x,t)\in R^-(\gamma)\cup R^+(\gamma)\cup R^{++}(\gamma)$, 
$d_p((x,t),E)\leq12l(R)$. To proceed, we consider the following three cases for $q$.

\emph{Case 1}: $q=1$. In this case, if $R\cap E\neq\emptyset$, then, from
Lemma \ref{lem:20261118.1644}, it follows that 
\begin{align}\label{20261213.2322}
\mathop\mathrm{ess\,sup}_{R^+(\gamma)}d_p(\cdot,E)\lesssim
\mathcal{L}_1\bigl(E,R^+(\gamma)\bigr).
\end{align}
Otherwise, $R\cap E=\emptyset$, and hence $\mathcal{L}_1(E,R^+(\gamma))=l(R)$. This,
together with the assumption that $d_p(\cdot,R^+(\gamma))\leq12l(R)$ on $R^+(\gamma)$,
further implies that \eqref{20261213.2322} also holds. From Cavalieri's principle and
\eqref{20261213.2322}, we deduce that
\begin{equation}\label{20261213.2330}
\begin{split}
\fint_{R^-(\gamma)}d_p(\cdot,E)^{-\beta}&\leq
\mathcal{L}_1\bigl(E,R^+(\gamma)\bigr)^{-\beta}+
\beta\int_0^{\mathcal{L}_1(E,R^+(\gamma))}\delta^{-\beta-1}
\frac{|R^-(\gamma)\cap E_\delta|}{|R^-(\gamma)|}\,d\delta\\
&\lesssim\mathcal{L}_1\bigl(E,R^+(\gamma)\bigr)^{-\beta}
\lesssim\Bigl[\mathop\mathrm{ess\,sup}_{R^+(\gamma)}d_p(\cdot,E)\Bigr]^{-\beta}
=\mathop\mathrm{ess\,inf}_{R^+(\gamma)}d_p(\cdot,E)^{-\beta}.
\end{split}
\end{equation}

\emph{Case 2}: $q\in(1,\infty)$. In this case, we claim that
\begin{align}\label{20261213.2337}
\fint_{R^-(\gamma)}d_p(\cdot,E)^\frac{\beta}{q-1}\lesssim
\mathcal{L}_\theta\bigl(E,R^+(\gamma)\bigr)^\frac{\beta}{q-1},
\end{align}
where $\theta\in(0,1)$ is the same as in Definition \ref{parabolic M exponent}(ii).
Indeed, if $\mathcal{L}_\theta(E,R^+(\gamma))=l(R)$, then, the assumption that
$d_p(\cdot,E)\leq12l(R)$ on $R^+(\gamma)$ yields \eqref{20261213.2337}. Otherwise,
$\mathcal{L}_\theta(E,R^+(\gamma))<l(R)$. In this case, for any 
$\delta\in[l(R),12l(R)]$, 
\begin{equation}\label{20261214.0012}
\begin{split}
\frac{|R^{++}(\gamma)\setminus E_\delta|}{|R^{++}(\gamma)|}
&\leq\frac{|R^{++}(\gamma)\setminus 
E_{(\mathcal{L}_\theta(E,R^+(\gamma))+l(R))/2|}|}{|R^{++}(\gamma)|}
\lesssim\left[\frac{2\mathcal{L}_\theta\bigl(E,R^+(\gamma)\bigr)}
{\mathcal{L}_\theta\bigl(E,R^+(\gamma)\bigr)+l(R)}\right]^\frac{\alpha}{q-1}\\
&\lesssim\left[\frac{\mathcal{L}_\theta\bigl(E,R^+(\gamma)\bigr)}{\delta}\right]
^\frac{\alpha}{q-1}.
\end{split}
\end{equation}
Moreover, observe that, for any $\delta\in(12l(R),\infty)$, 
$R^{++}(\gamma)\cap E_\delta=\emptyset$. This, together with Cavalieri's principle and 
\eqref{20261214.0012}, further implies that
\begin{align*}
\fint_{R^{++}(\gamma)}d_p(\cdot,E)^\frac{\beta}{q-1}
&=\mathcal{L}_\theta\bigl(E,R^+(\gamma)\bigr)^\frac{\beta}{q-1}+\beta
\int_{\mathcal{L}_\theta(E,R^+(\gamma))}^\infty\delta^{\frac{\beta}{q-1}-1}
\frac{|R^{++}(\gamma)\setminus E_\delta|}{|R^{++}(\gamma)|}\,d\delta\\
&\lesssim\mathcal{L}_\theta\bigl(E,R^+(\gamma)\bigr)^\frac{\beta}{q-1}
\end{align*}
On the other hand, by Cavalieri's principle again, we obtain
\begin{align*}
\fint_{R^-(\gamma)}d_p(\cdot,E)^{-\beta}&\leq
\mathcal{L}_\theta\bigl(E,R^+(\gamma)\bigr)^{-\beta}+
\beta\int_0^{\mathcal{L}_\theta\bigl(E,R^+(\gamma)\bigr)}\delta^{-\beta-1}
\frac{|R^-(\gamma)\cap E_\delta|}{|R^-(\gamma)|}\,d\delta\\
&\lesssim\mathcal{L}_\theta\bigl(E,R^+(\gamma)\bigr)^{-\beta}.
\end{align*}
Therefore,
\begin{align}\label{20261214.0048}
\fint_{R^-(\gamma)}d_p(\cdot,E)^{-\beta}
\left[\fint_{R^{++}(\gamma)}d_p(\cdot,E)^\frac{\beta}{q-1}\right]^{q-1}\lesssim1.
\end{align}

\emph{Case 3}: $q=\infty$. In this case, if $R^+(\gamma)\cap E\neq\emptyset$, then,
from Lemmas \ref{median basic property}(i) and \ref{lem:20261118.1644}, we infer that 
there exists a positive constant $K$, independent of $R$, such that
\begin{align*}
|R^+(\gamma)\cap\{d_p(\cdot,E)\leq 
K\mathcal{L}_\theta\bigl(E,R^+(\gamma)\bigr)\}|
\geq\theta|R^+(\gamma)|,
\end{align*}
which further implies that 
\begin{align}\label{20261214.0105}
M_{1-\theta}\bigl(d_p(\cdot,E)^{-\beta},R^+(\gamma)\bigr)\geq
[K\mathcal{L}_\theta\bigl(E,R^+(\gamma)\bigr)]^{-\beta}
\end{align}
Otherwise, $R^+(\gamma)\cap E=\emptyset$, and hence 
$\mathcal{L}_\theta(E,R^+(\gamma))=l(R)$. By this and the assumption that
$d_p(\cdot,E)\leq12l(R)$ on $R^+(\gamma)$, we find that \eqref{20261214.0105} also
holds. From Cavalieri's principle and \eqref{20261214.0105}, it follows that
\begin{align}\label{20261214.0111}
\fint_{R^-(\gamma)}d_p(\cdot,E)^{-\beta}\leq
\mathcal{L}_\theta\bigl(E,R^+(\gamma)\bigr)^{-\beta}
\lesssim M_{1-\theta}\bigl(d_p(\cdot,E)^{-\beta},R^+(\gamma)\bigr).
\end{align}

We then consider the case if $d_p(E,R^-(\gamma))>8l(R)$, then, 
for any $(x,t)\in R^-(\gamma)\cup R^+(\gamma)\cup R^{++}(\gamma)$,
\begin{align*}
\frac{d_p(E,R^-(\gamma))}{2}\leq d_p((x,t),E)\leq\frac{3d_p(E,R^-(\gamma))}{2}.
\end{align*}
This further implies that, if $q=1$, then \eqref{20261213.2330} holds; if 
$q\in(1,\infty)$, then \eqref{20261214.0048} holds; and if $q=\infty$, then
\eqref{20261214.0111} holds. Finally, if $q=1$, then \eqref{20261213.2330} yields
$d_p(\cdot,E)^{-\beta}\in A_1^+(\gamma)$. If $q\in(1,\infty)$, then, by 
\eqref{20261214.0048} and the fact that $A_q^+(\gamma)$ is independent of the distance
between the two rectangles (see \cite[Theorem 3.1]{km(am-2024)}), we obtain
$d_p(\cdot,E)^{-\beta}\in A_q^+(\gamma)$. If $q=\infty$, then, from 
\eqref{20261214.0111} and Theorem \ref{median Aq+}, we infer that 
$d_p(\cdot,E)^{-\beta}\in A_\infty^+(\gamma)$. Taking the supremum over all 
$\beta$ firstly and then over all $\alpha$, we conclude that \eqref{20261213.2155}
holds. This completes the proof of Lemma \ref{lem:20261213.1626}.
\end{proof}

To show Theorem \ref{A_q sharp parabolic M exponent}, we still need the following
self-improving property of $A_q^+(\gamma)$.

\begin{lemma}\label{self improving Aq+}
Let $\gamma\in(0,1)$, $q\in[1,\infty]$, and $w\in A_q^+(\gamma)$. Then there exists
$\varepsilon_0\in(1,\infty)$, depending only on $n,p,\gamma,q$, and 
$[w]_{A_q^+(\gamma)}$, such that, for any $\varepsilon\in[1,\varepsilon_0]$, 
$w^\varepsilon\in A_q^+(\gamma)$.
\end{lemma}

\begin{proof}
If $q=1$, then, by the self-improving property of weights in $A_1^+(\gamma)$
(see \cite[Corollary 5.3]{km(am-2024)}), we find that there exists
$\varepsilon_0=\varepsilon_0(n,p,\gamma,q,[w]_{A_1^+(\gamma)})\in(1,\infty)$
such that, for any $\varepsilon\in[1,\varepsilon_0]$ and $R\in\mathcal{R}$,
\begin{align*}
\left[\fint_{R^-(\gamma)}w^\varepsilon\right]^\frac{1}{\varepsilon}
&\lesssim\fint_{R^-(\gamma)+(\mathbf{0},\gamma l(R)^p/2)}w
\lesssim\fint_{R^-(\frac{\gamma}{2})}w\lesssim
\mathop\mathrm{ess\,inf}_{R^(\frac{\gamma}{2})}w\lesssim
\mathop\mathrm{ess\,inf}_{R^+(\gamma)}w.
\end{align*}
Taking the supremum over all $R\in\mathcal{R}$, we conclude that $w^\varepsilon\in
A_1^+(\gamma)$. If $q\in(1,\infty)$, then the conclusion follows from 
\cite[Lemma 3.7]{ckyyz(2611)} directly. If $q=\infty$, then the conclusion can be 
deduced from \cite[Lemma 3.7]{ckyyz(2611)} and the fact that 
$A_\infty^+(\gamma)=\bigcup_{r\in[1,\infty)}A_r^+(\gamma)$ 
(see \cite[Theorem 1.2(ii)]{kyy(arXiv:2608.13307)}).
\end{proof}

Next we present the proof of Theorem \ref{A_q sharp parabolic M exponent}.

\begin{proof}[Proof of Theorem \ref{A_q sharp parabolic M exponent}]
Assume that $\mathrm{Mu}_q^{\gamma+}(E)$ without loss of generality. By Lemmas 
\ref{lem:20261213.1626} and \ref{self improving Aq+}, we find that, for any
given $\alpha\in(0,\infty)$, 
\begin{align}\label{20261214.1359}
d_p(\cdot,E)^{-\alpha}\in A_q^+(\gamma)\iff
\alpha\in\bigl(0,\mathrm{Mu}_q^{\gamma+}(E)\bigr).
\end{align}
We first show (i). If $\alpha\in(-\infty,0)$, then, choose $R\in\mathcal{R}$ such that 
$R^+(\gamma)\cap E\neq\emptyset$. Therefore, $\mathrm{ess\,inf}_{R^+(\gamma)}
d_p(\cdot,E)^{-\alpha}=0$, and hence $d_p(\cdot,E)\notin A_1^+(\gamma)$. This,
together with \eqref{20261214.1359}, further implies that (i) holds. We then prove 
(ii). From the duality property of $A_q^+(\gamma)$ weights, we deduce that 
$d_p(\cdot,E)^{-\alpha}\in A_q^+(\gamma)$ if and only if
$d_p(\cdot,E)^\frac{\alpha}{q-1}\in A_{q'}^-(\gamma)$. If $\alpha\in(-\infty,0)$,
then, \eqref{20261214.1359} yields $d_p(\cdot,E)\in A_q^+(\gamma)$ if and only if
$\alpha\in(-(q-1)\mathrm{Mu}_{q'}^{\gamma-}(E),0)$. Combining this and
\eqref{20261214.1359}, we conclude that (ii) holds. Finally, (iii) follows from
(ii) and the fact that $A_\infty^+(\gamma)=\bigcup_{r\in[1,\infty)}A_r^+(\gamma)$
(see \cite[Theorem 1.2(ii)]{kyy(arXiv:2608.13307)}).
This completes the proof of Theorem \ref{A_q sharp parabolic M exponent}.
\end{proof}

\bigskip

\noindent\textbf{Acknowledgements}\quad The main mathematical ideas and approaches
in this article originated from the authors. Generative AI tools were used as
supplementary aids during the exploratory and manuscript-preparation
stages, particularly in refining the presentation and examining
technical details. All mathematical arguments and proofs in the
final manuscript were independently verified and finalized by
the authors, who take full responsibility for their correctness.

\bigskip

\noindent Juha Kinnunen

\medskip

\noindent  Department of Mathematics, Aalto University, P.O. BOX 11100,
00076 Aalto, Finland

\noindent{\it E-mails:} \texttt{juha.k.kinnunen@aalto.fi} (J. Kinnunen)

\bigskip

\noindent Weiyi Kong, Dachun Yang and Wen Yuan

\medskip

\noindent Laboratory of Mathematics
and Complex Systems (Ministry of Education of China),
School of Mathematical Sciences, Institute for Advanced Study,
Beijing Normal University,
Beijing 100875,
The People's Republic of China

\smallskip

\noindent{\it E-mails:} \texttt{weiyikong@mail.bnu.edu.cn} (W. Kong)

\noindent\phantom{{\it E-mails:} }\texttt{dcyang@bnu.edu.cn} (D. Yang)

\noindent\phantom{{\it E-mails:} }\texttt{wenyuan@bnu.edu.cn} (W. Yuan)


\begin{thebibliography}{99}
\bibitem{a(tams-1988)}
H. Aimar, Elliptic and parabolic BMO and Harnack's inequality, Trans. Amer.
Math. Soc. 306 (1988), 265--276.

\vspace{-0.3cm}

\bibitem{agg(2406.14369)}
H. Aimar, I. G\'omez and I. G\'omez Vargas, Weakly porous sets and
$A_1$ Muckenhoupt weights in space of homogeneous type, J. Geom. Anal. 37 (2027), 
Paper No. 11. 

\vspace{-0.3cm}

\bibitem{aggm(jfa-2025)}
H. Aimar, I. G\'omez, I. G\'omez Vargas and F. J. Mart\'in-Reyes,
One-sided Muckenhoupt weights and one-sided weakly porous sets in
$\mathbb{R}$, J. Funct. Anal. 289 (2025), Paper No. 111110, 18 pp.

\vspace{-0.3cm}

\bibitem{almv(jfa-2024)}
T. C. Anderson, J. Lehrb\"ack, C. Mudarra and A. V. V\"ah\"akangas,
Weakly porous sets and Muckenhoupt $A_p$ distance functions, J. Funct.
Anal. 287 (2024), Paper No. 110558, 34 pp.

\vspace{-0.3cm}

\bibitem{ckyyz(jga-2026)}
M. Cao, W. Kong, D. Yang, W. Yuan and C. Zhu, Parabolic extrapolation and its
applications to characterizing parabolic BMO spaces via parabolic fractional
commutators, J. Geom. Anal. 36 (2026), Paper No. 65, 37 pp.

\vspace{-0.3cm}

\bibitem{ckyyz(2611)}
M. Cao, W. Kong, D. Yang, W. Yuan and C. Zhu, Parabolic extrapolation of compactness 
with applications to characterizations of the parabolic CMO space via parabolic 
fractional commutators, arXiv:2611.05933.

\vspace{-0.3cm}

\bibitem{cm(rmc-2026)}
D. Cruz-Uribe and K. Myyryl\"ainen, Two-weight norm inequalities for parabolic
fractional maximal functions, Rev. Mat. Complut. 39 (2026), 431--460.

\vspace{-0.3cm}

\bibitem{diltv(pa-2019)}
B. Dyda, L. Ihnatsyeva, J. Lehrb\"ack, H. Tuominen, and A. V.
V\"ah\"akangas, Muckenhoupt $A_p$-properties of distance functions and
applications to Hardy--Sobolev–type inequalities, Potential Anal. 50
(2019), 83--105.

\vspace{-0.3cm}

\bibitem{g(2507.18805)}
I. G\'omez Vargas, New characterizations of Muckenhoupt $A_p$ distance
weights for $p>1$, J. Math. Anal. Appl. 556 (2026), Paper No. 130091, 27 pp.

\vspace{-0.3cm}

\bibitem{fg(pams-1985)}
E. B. Fabes and N. Garofalo, Parabolic B.M.O. and Harnack's
inequality, Proc. Amer. Math. Soc. 95 (1985), 63--69.

\vspace{-0.3cm}

\bibitem{gu(arXiv:2607.01167)}
A. C. Goksan and I. Uriarte-Tuero, One-sided median porous sets and one-sided
Muckenhoupt distance functions, arXiv:2607.01167.

\vspace{-0.3cm}

\bibitem{kk(ma-2007)}
J. Kinnunen and T. Kuusi, Local behaviour of solutions to doubly nonlinear
parabolic equations, Math. Ann. 337 (2007), 705--728.

\vspace{-0.3cm}

\bibitem{km(am-2024)}
J. Kinnunen and K. Myyryl\"ainen, Characterizations of parabolic Muckenhoupt
classes, Adv. Math. 444 (2024), Paper No. 109612, 57 pp.

\vspace{-0.3cm}

\bibitem{km(jam-2025)}
J. Kinnunen and K. Myyryl\"ainen, Characterizations of parabolic reverse
H\"older classes, J. Anal. Math. 155 (2025), 609--656.

\vspace{-0.3cm}

\bibitem{kmy(ma-2023)}
J. Kinnunen, K. Myyryl\"ainen and D. Yang, John--Nirenberg inequalities for
parabolic BMO, Math. Ann. 387 (2023), 1125--1162.

\vspace{-0.3cm}

\bibitem{kmyz(pa-2023)}
J. Kinnunen, K. Myyryl\"ainen, D. Yang and C. Zhu, Parabolic Muckenhoupt
weights with time lag on spaces of homogeneous type with monotone
geodesic property, Potential Anal. 60 (2024), 1513--1569.

\vspace{-0.3cm}

\bibitem{ks(na-2016)}
J. Kinnunen and O. Saari, On weights satisfying parabolic Muckenhoupt
conditions, Nonlinear Anal. 131 (2016), 289--299.

\vspace{-0.3cm}

\bibitem{ks(apde-2016)}
J. Kinnunen and O. Saari, Parabolic weighted norm inequalities and partial
differential equations, Anal. PDE 9 (2016), 1711--1736.

\vspace{-0.3cm}

\bibitem{kyy(2602.09741)}
W. Kong, D. Yang and W. Yuan, One-sided and parabolic BLO spaces with time lag
and their applications to Muckenhoupt $A_1$ weights and doubly nonlinear
parabolic equations, arXiv:2602.09741.

\vspace{-0.3cm}

\bibitem{kyy(arXiv:2608.13307)}
W. Kong, D. Yang and W. Yuan, Parabolic BMO Spaces, Muckenhoupt Weights, and
Reverse H\"older Classes with Time Lag: Equivalence and Characterizations,
Adv. Math. 507 (2026), part A, Paper No. 111375.

\vspace{-0.3cm}

\bibitem{kyyz(cvpde-2025)}
W. Kong, D. Yang, W. Yuan and C. Zhu, Optimal real-variable characterizations
of parabolic Campanato spaces with time lag related to almost increasing
functions, Calc. Var. Partial Differential Equations 64 (2025), no. 7, Paper
No. 228, 30 pp.

\vspace{-0.3cm}

\bibitem{kyyz(cjm-2025)}
W. Kong, D. Yang, W. Yuan and C. Zhu, Parabolic Muckenhoupt weights
characterized by parabolic fractional maximal and integral operators with time
lag, Canad. J. Math. 78 (2026), 1959--2012.

\vspace{-0.3cm}

\bibitem{lmv(2604.12561)}
H. Lahdelma, K. Myyryl\"ainen and A. V. V\"ah\"akangas, Parabolic weak porosity
and parabolic Muckenhoupt distance functions, arXiv: 2604.12561.

\vspace{-0.3cm}

\bibitem{lv2026}
H. Lahdelma and A. V. V\"ah\"akangas, Parabolic reverse median inequalities, Muckenhoupt classes and BMO, 
arXiv: 2612.31194.

\vspace{-0.3cm}

\bibitem{mhy(fm-2023)}
J. Ma, Q. He and D. Yan, Weighted characterization of parabolic fractional
maximal operator, Front. Math. 18 (2023), 185--196.

\vspace{-0.3cm}

\bibitem{m(arXiv:2607.23686)}
D. Maldonado, Weak porosity in spaces of homogeneous type, arXiv:2607.23686.

\vspace{-0.3cm}

\bibitem{ms(arXiv:2607.03769)}
D. Maldonado and J. Soria, Weighted estimates for fractional integrals with distances
to bounded median porous sets and applications to Hardy--Sobolev inequalities,
arXiv:2607.03769.

\vspace{-0.3cm}

\bibitem{m(cpam-1964)}
J. Moser, A Harnack inequality for parabolic differential
equations, Comm. Pure Appl. Math. 17 (1964), 101--134.

\vspace{-0.3cm}

\bibitem{m(cpam-1964)2}
J. Moser, Correction to: ``A Harnack inequality for parabolic
differential equations", Comm. Pure Appl. Math. 20 (1967),
231--236.

\vspace{-0.3cm}

\bibitem{m(2306.11419)}
C. Mudarra, Weak porosity on metric measure spaces, Proc. Roy. Soc.
Edinburgh Sect. A (2025), https://doi.org/10.1017/prm.2025.10087.

\vspace{-0.3cm}

\bibitem{mos(2509.24486)}
K. Myyryl\"ainen, T. Oikari and O. Saari, Domains with globally exponentially
integrable parabolic forward-in-time BMO, arXiv:2509.24486.

\vspace{-0.3cm}

\bibitem{my(mz-2024)}
K. Myyryl\"ainen and D. Yang, Parabolic John--Nirenberg spaces with time lag,
Math. Z. 306 (2024), Paper No. 46, 20 pp.

\vspace{-0.3cm}

\bibitem{pu(2507.21020)}
M. Pasquariello and I. Uriarte-Tuero, Medians, oscillations, and distance
functions, arXiv: 2507.21020.

\vspace{-0.3cm}

\bibitem{pt(sm-2012)}
J. Poelhuis, and A. Torchinsky, Medians, continuity, and vanishing
oscillation, Studia Math. 213 (2012), 227--242.

\vspace{-0.3cm}

\bibitem{s(rmi-2016)}
O. Saari, Parabolic BMO and global integrability of supersolutions to doubly
nonlinear parabolic equations, Rev. Mat. Iberoam. 32 (2016), 1001--1018.

\vspace{-0.3cm}

\bibitem{s(ampa-2018)}
O. Saari, Parabolic BMO and the forward-in-time maximal operator, Ann. Mat.
Pura Appl. (4) 197 (2018), 1477--1497.

\vspace{-0.3cm}

\bibitem{t(cpam-1968)}
N. S. Trudinger, Pointwise estimates and quasilinear parabolic equations, Comm.
Pure Appl. Math. 21 (1968), 205--226.

\vspace{-0.3cm}

\bibitem{v(jms-2005)}
A. V. Vasin, The limit set of a Fuchsian group and the Dyn'kin lemma,
Zap. Nauchn. Sem. S.-Peterburg. Otdel. Mat. Inst. Steklov. (POMI) 303
(2003), Issled. po Line$\breve{\text{\i}}$n. Oper. i Teor. Funkts.
31, 89--101, 322; translation in J. Math. Sci. (N.Y.) 129 (2005), 3977--3984.

\vspace{-0.3cm}

\bibitem{v(jam-2025)}
A. V. Vasin, On characterization of weakly porous sets via dyadic coverings,
J. Anal. Math. 157 (2025), 789--802.


\end{thebibliography}
\end{document}